\documentclass[11pt,a4paper,reqno]{amsart}
\usepackage[T1]{fontenc}
\IfFileExists{cm-super-t1.map}{}{\usepackage{lmodern}}
\usepackage{mathtools,amsthm,amssymb,booktabs}
\usepackage[textwidth=6.4in,hcentering,vmargin=1.05in]{geometry}

\usepackage{microtype,xcolor}
\usepackage{url}
\definecolor{paperlink}{RGB}{0,0,114}
\usepackage{tikz}
\usepackage{float}
\definecolor{ink}{RGB}{28,55,81}
\definecolor{pair}{RGB}{0,108,101}
\definecolor{sep}{RGB}{159,66,21}
\tikzset{gv/.style={circle,draw=ink,fill=white,inner sep=0pt,minimum size=14pt,
  line width=.75pt,font=\small,text=ink},
  mv/.style={circle,draw=ink,fill=white,inner sep=0pt,minimum size=13pt,
  line width=.6pt,font=\footnotesize,text=ink},
  mainv/.style={mv,fill=ink,text=white,minimum size=14pt},
  single/.style={draw=ink,line width=.8pt},
  paired/.style={draw=pair,line width=1.1pt},
  bridge/.style={draw=sep,dash pattern=on 3pt off 1.3pt,line width=1pt},
  linkedge/.style={draw=ink,line width=.65pt},
  selected/.style={draw=sep,line width=1.5pt}}
\newcommand{\gcell}[2]{\begin{tabular}{@{}c@{}}#2\\[-1pt]{\small #1}\end{tabular}}
\DeclareRobustCommand{\gref}[2]{\hyperref[#1]{\ensuremath{#2}}}
\usepackage{hyperref}
\hypersetup{colorlinks=true,linkcolor=paperlink,citecolor=paperlink,urlcolor=paperlink,pdfstartview=Fit}
\numberwithin{equation}{section}
\newtheorem{theorem}{Theorem}[section]
\newtheorem{proposition}[theorem]{Proposition}
\newtheorem{lemma}[theorem]{Lemma}
\newcommand{\C}{\mathbb C}
\newcommand{\Q}{\mathbb Q}
\newcommand{\Z}{\mathbb Z}
\newcommand{\PP}{\mathbb P}
\newcommand{\OO}{\mathcal O}

\DeclareMathOperator{\ord}{ord}
\DeclareMathOperator{\Disc}{Disc}
\DeclareMathOperator{\Aut}{Aut}
\DeclareMathOperator{\lcm}{lcm}

\newcommand{\M}{\overline{\mathcal M}}
\newcommand{\HH}{\overline{\mathcal H}}
\DeclareMathOperator{\Proj}{Proj}
\title[Modular invariants in genus three]{Sharp lower bounds for modular invariants\\
of fibrations of genus three}
\author{Xiao-Lei Liu}
\author{Jia-Yao Wang}
\date{}
\hypersetup{pdfauthor={Xiao-Lei Liu, Jia-Yao Wang},pdftitle={[Modular invariants of genus three}}
\begin{document}
\begin{abstract}
We determine the sharp lower bounds for the modular invariants of non-isotrivial fibrations of genus three over smooth projective curves.
\end{abstract}
\maketitle

\section{Introduction}
We work over $\C$. Let $f\colon S\to B$ be a relatively minimal
non-isotrivial fibration of genus $g\ge 2$ from a smooth projective
surface onto a smooth projective curve. By stable reduction, the
moduli map of the smooth fibers extends to a morphism
$J_f\colon B\to\overline M_g$, where $\overline M_g$ is the moduli
space of stable curves of genus $g$. For a rational divisor class
$\gamma$ on $\overline M_g$, we define
\begin{equation}\label{eq:intro-definitions}
 \gamma(f)=\deg J_f^*\gamma.
\end{equation}
We consider the modular invariants associated with the Hodge class
$\lambda$, the boundary class $\delta$, and $\kappa=12\lambda-\delta$.
We omit $f$ when no confusion arises.

In genus two, Liu and Tan \cite[Theorems~1.1 and~1.2]{LiuTan}
proved the sharp bounds
\[
 \lambda\ge\frac1{60},\quad \delta\ge\frac1{12},\quad
 \kappa\ge\frac1{15}.
\]
In genus three, they proved in \cite[Theorem~1.4]{LiuTan} that
$\delta>0$ implies
\[
 \lambda\ge\frac1{105},\quad \delta\ge\frac1{30},\quad
 \kappa\ge\frac8{315}.
\]
They conjectured that a hyperelliptic fibration attains
$\lambda=1/105$ \cite[Conjecture~1.6]{LiuTan}. It is shown that $\kappa(f)\geq 1/15$ for any hyperelliptic fibration $f$ in \cite{LZ26}, which is independent of the genus $g$ of $f$. Furthermore, it is also shown that if the equality holds then $f$ is of genus two.

We show that the minimum of $\lambda$ in genus three is again
$1/60$. Only fibrations whose general fiber is not hyperelliptic can attain it.


\begin{theorem}\label{thm:main-nh}
	Every relatively minimal non-isotrivial fibration $f$ of genus three
	over a smooth projective complex curve satisfies
	\begin{equation}\label{eq:main}
		\lambda(f)\ge\frac1{60},\quad
		\delta(f)\ge0,\quad
		\kappa(f)\ge\frac3{20}.
	\end{equation}
	All three bounds are sharp. The bounds for $\lambda$ and $\kappa$
	are attained simultaneously by a fibration $f_Q$ over $\PP^1$
	whose general fiber is a smooth plane quartic, with
	$\delta(f_Q)=1/20$.
\end{theorem}

We now turn to the hyperelliptic case.

\begin{theorem}\label{thm:main-hyp}
Let $f\colon S\to B$ be a relatively minimal, non-isotrivial
hyperelliptic fibration of genus three over a smooth projective complex
curve. Then
\begin{equation}\label{eq:main-hyp}
\lambda(f)\ge\frac1{42},\quad
\delta(f)\ge\frac1{12},\quad
\kappa(f)\ge\frac{19}{120}.
\end{equation}

All three bounds are sharp. Over $\PP^1$ there is a fibration $f_H$
attaining the first two bounds simultaneously and a fibration $f_D$
attaining the third.
\end{theorem}

Up to an isomorphism of the base, every fibration attaining
$\lambda=1/42$ in Theorem~\ref{thm:main-hyp} is a quadratic twist
of $f_H$ (Proposition~\ref{prop:unique-H}). The analogous statement
holds in genus two for $\lambda=1/60$ and the example attaining this
bound in~\cite{LiuTan}.

\newpage
Theorem~\ref{thm:main-hyp} disproves \cite[Conjecture~1.6]{LiuTan}
and excludes the seven configurations of \cite[Theorem~1.5]{LiuTan}.
As in genus two, the three hyperelliptic minima cannot occur together.
Indeed, $\delta=1/12$ forces all nodes to be separating
by~\eqref{eq:general-local}, whence $\lambda=1/42$ and
$\kappa=17/84>19/120$ by~\eqref{eq:hyp-relations}.

\begin{center}
\begin{tabular}{@{}llccc@{}}
\toprule
Family & General fiber & $\lambda$ & $\delta$ & $\kappa$\\
\midrule
\hyperref[prop:attain-H]{$f_H$} & Hyperelliptic & $1/42$ & $1/12$ & $17/84$\\
\hyperref[prop:attain-D]{$f_D$} & Hyperelliptic & $1/30$ & $29/120$ & $19/120$\\
\hyperref[prop:nonhyp-attainment]{$f_Q$} & Plane quartic & $1/60$ & $1/20$ & $3/20$\\
\bottomrule
\end{tabular}
\end{center}

\paragraph{\textbf{AI Declaration.}}
We developed the overall proof strategy. Generative AI proposed the
use of invariant theory for binary octavics and ternary quartics and
supplied the corresponding calculations. We used AI to assist with
drafting and editing the manuscript.
We take full responsibility for the content of the paper.

\section{Stable reduction and modular invariants}\label{sec:foundations}

\subsection{Stable models and local monodromy}\label{sec:local-twists}
From now on $g=3$. Choose a finite Galois cover $\pi\colon\widetilde B\to B$ of degree
$d$ over which $f$ admits a stable model
$\widetilde f\colon\widetilde S\to\widetilde B$ \cite{DM}.
Let $F_p=f^{-1}(p)$ and let $Y$ be its stable reduction.
Write $\mathbb E=\widetilde f_*\omega_{\widetilde S/\widetilde B}$
for the Hodge bundle and $L=\det\mathbb E$ for its determinant.
Since $J_{\widetilde f}=J_f\circ\pi$, we have
$\gamma(\widetilde f)=d\gamma(f)$ by~\eqref{eq:intro-definitions}.
In particular, $\deg L=d\lambda(f)$.
The fiber of the Hodge bundle at $Y$ consists of differentials on
its normalization with at most simple poles and opposite residues
at the two branches of each node.

Let $\phi_{F_p}$ be the local monodromy, $\mathcal C$ its admissible
cut system and $B_v$ the components of the cut surface. Pinching
$\mathcal C$ gives $Y$ topologically \cite[Lemma~4.2]{AI02}.
In the weighted graph $G_{\mathcal C}$ of \cite[Section~2.3]{LiuTan}
each loop is absorbed into the genus weight. We retain the loops
in the dual graph $\Gamma$ and label each vertex by the genus of
the corresponding normalization component $Y_v$.

We use precise stable reduction \cite[Section~3.1, pp.~29--30]{Ash26}.
On the local cover $t=s^e$ of degree equal to the pseudoperiod,
the cyclic action on $Y$ is faithful. Indeed, a power acting trivially
on $Y$ fixes the branches and acts trivially on the capped $B_v$
with their marked points. Its restriction off the twisting annuli
is therefore isotopic to the identity, so its exponent is divisible
by the pseudoperiod. In particular, $\mathcal C=\varnothing$
exactly for periodic monodromy, when $Y$ is smooth.

Write $m_\gamma$ for the orbit length of a cut curve $\gamma$ and
$\mathcal C_0,\mathcal C_1$ for the nonseparating and separating
cut curves, respectively. For $N>0$ sufficiently divisible,
write $\phi_{F_p}^N=\prod_{\gamma\in\mathcal C}T_\gamma^{a_\gamma}$,
where $T_\gamma$ is the positive Dehn twist along $\gamma$.
The fractional Dehn twist coefficient is
$c(\phi_{F_p},\gamma)=a_\gamma/N$ \cite[Section~1]{LiuFDT}.
At a node $uv=s^{\ell_\gamma}$, the absolute twist exponent of
$\phi_{F_p}^e$ is $\ell_\gamma$. Liu's formula by node type
\cite[Theorem~1.2]{LiuFDT} gives
\begin{equation}\label{eq:twist}
 \delta_i(F_p)=\sum_{\gamma\in\mathcal C_i}\ell_\gamma/e
 =\sum_{\gamma\in\mathcal C_i}|c(\phi_{F_p},\gamma)|,\quad
 \delta_i(f)=\sum_p\delta_i(F_p)
\end{equation}
with each member of an orbit counted separately.
The local bounds of \cite[Theorem~3.7 and proof of Corollary~3.11]{LiuTan}
give
\begin{equation}\label{eq:general-local}
 \delta_0(F_p)>0\ \Longrightarrow\ \delta_0(F_p)\ge1/6,\quad
 \delta_1(F_p)>0\ \Longrightarrow\ \delta_1(F_p)\ge1/30.
\end{equation}

For a loop we use $|c(\phi_F,\gamma)|\ge1/5$
\cite[Lemma~3.9]{LiuTan}. In a graph without loops or bridges,
each edge contributes at least $1/6$ unless the graph consists of two
elliptic vertices joined twice \cite[Remark~3.12]{LiuTan}.

For a stable fiber $Y$ with dual graph $\Gamma$ we have
\begin{equation}\label{eq:graph-genus}
 3=b_1(\Gamma)+\sum_v g(Y_v),\quad 2g(Y_v)-2+\deg(v)>0 .
\end{equation}
A bridge of $\Gamma$ represents a separating cut curve. We use
$\delta=\delta_0+\delta_1$ throughout.
\subsection{Vanishing orders and degrees of ratios}

Let $P=\det f_*\omega_{S/B}$ on $B$. We use the local Chern
number $\chi_F$ of \cite[Definition~1.1]{Tan2010}. By
\cite[Theorem~1.10]{Tan2010}, or \cite[(4.6)]{LiuTan},
\begin{equation}\label{eq:local-chi}
 \chi_f=\deg P=\lambda(f)+\sum_{p\in B}\chi_{F_p}.
\end{equation}
A rational section $\Phi$ of $P^k$ induces a rational section on the
stable cover in $L^k$ by identification over the smooth locus.
Write $v_p(\Phi)$ for its order on a local stable cover divided by
the cover degree. Equivalently this is the sum of its orders above
$p$ on $\widetilde B$ divided by $d$. Orders and ramification indices scale
together on a common refinement.

\begin{lemma}\label{lem:forced}
For a nonzero rational section $\Phi$ as above,
\begin{equation}\label{eq:local-order}
 v_p(\Phi)=\ord_p(\Phi;P^k)-k\chi_{F_p},\quad
 \sum_p v_p(\Phi)=k\lambda.
\end{equation}
In particular, a section regular on the stable cover vanishes
identically if the lower bounds for its normalized orders at finitely
many points sum to more than $k\lambda$.
\end{lemma}
\begin{proof}
The sum follows by taking degrees on $\widetilde B$. Choose a
cover $T\to B$ of degree $e$ that is totally ramified at $p$ and unramified at the other
critical values, by taking an $e$th root of a rational function
with a simple zero at $p$ and no zero or pole at the other critical values.
The relatively minimal pullback $f_T$ is semistable over $p$.
By \cite[(1.1)]{Tan2010}, $\chi_{f_T}-e\chi_f=-e\chi_{F_p}$.
By smooth or unramified base change the Hodge determinant of $f_T$
agrees with the pullback of $P$ off the point above $p$.
Comparing the orders of $\Phi$ there gives
$e(v_p(\Phi)-\ord_p(\Phi;P^k))=k(\chi_{f_T}-e\chi_f)$.
\end{proof}

For the local numbers in Tables~\ref{tab:local} and~\ref{tab:quartic}, take the lift
$g$ of $s\mapsto\zeta_e s$, where $\zeta_e=\exp(2\pi i/e)$.
If the eigenvalues of $g^*$ on $H^0(Y,\omega_Y)$ are
$\zeta_e^{j_i}$ with $0\le j_i<e$, then
\begin{equation}\label{eq:weights}
 \chi_{F_p}=\sum_{i=1}^3 j_i/e .
\end{equation}
Indeed, lift an eigenbasis to a relative frame $\eta_i$ by averaging.
The stable surface has only rational double points at the nodes.
Its cyclic quotient has rational singularities, so canonical forms
on a resolution are precisely the invariant canonical forms upstairs.
Equivalently, one may resolve equivariantly and use the cyclic
quotient charts. Over $\C[[t]]$ these forms have basis
$s^{e-1-j_i}ds\wedge\eta_i$, since invariance requires the exponent
of $s$ to be $-1-j_i$ modulo $e$. Dividing by $dt=e s^{e-1}ds$
gives the relative frame $s^{-j_i}\eta_i/e$ downstairs after pullback.
Taking determinants and applying~\eqref{eq:local-order} proves
\eqref{eq:weights}. In particular $e\chi_{F_p}\in\Z$ and
\begin{equation}\label{eq:character}
 \det(g^*|H^0(Y,\omega_Y))=\exp(2\pi i\chi_{F_p}),\quad
 v_p(\Phi)\equiv-k\chi_{F_p}\pmod{\Z}.
\end{equation}
A positive normalized order with zero residue is at least one.

In particular, if $\Phi$ is regular upstairs and
$\sum_p\{-k\chi_{F_p}\}>k\lambda$, then $\Phi$ vanishes identically.
Braces denote fractional parts. We write $[a]_e$ for the least
nonnegative residue of $a$ modulo $e$.

For a node $uv=s^m$ in an orbit of length $r$, the smoothing
character of $g^r$ is $\zeta_e^{rm}$, the product of its two
branch multipliers, also when the branches are interchanged.

\begin{lemma}\label{lem:quotient}
Let $M$ be a line bundle on $\widetilde B$ of degree $d\mu$. Suppose $R$ is a nonzero rational function on $B$ and $\pi^*R^n=s_1/s_2$, where $s_1,s_2$ are nonzero regular sections of $M^k$ and $n$ is a positive integer. Then
\begin{equation}\label{eq:quotient-degree}
n\deg R\le k\mu.
\end{equation}
In particular, $R$ is constant if $k\mu<n$.
\end{lemma}
\begin{proof}
The pole divisor of $s_1/s_2$ is bounded by the divisor of $s_2$, of degree $kd\mu$. The pole divisor of $\pi^*R^n$ has degree $dn\deg R$. If $R$ is nonconstant, $\deg R$ is a positive integer.
\end{proof}
\subsection{Binary forms and their invariants}\label{sec:forms}

Let $F(x_1,x_2)=\sum_{i=0}^n a_i x_1^{n-i}x_2^i$ be a binary form.
For $x=\varphi\bar x$ with $\varphi\in\mathrm{GL}_2(\C)$, write
$\bar a$ for the coefficient vector of $\bar F(\bar x)=F(\varphi\bar x)$.
We use the convention
\begin{equation}\label{eq:covariant}
 I(\bar a;\bar x)=(\det\varphi)^p I(a;x)
\end{equation}
for a covariant of degree $q$ in the coefficients and order $m$ in
the variables. We denote its type by $(n,m,p,q)$. Scalar substitution
gives $nq=m+2p$ \cite[\S21, pp.~37--38]{Dickson}. In particular,
an invariant has $m=0$ and $p=nq/2$.

Let $\mathcal E$ be a vector bundle of rank two on a curve $T$ and
$\mathcal L$ a line bundle. Write $S^n$ for the $n$th symmetric power.
For $s\in H^0(T,S^n\mathcal E\otimes\mathcal L)$, write $s=F(x)e$
in local frames $x_1,x_2$ of $\mathcal E$ and $e$ of $\mathcal L$.
Under $x=\varphi\bar x$ and $e=\ell\bar e$ the polynomial becomes
$\ell F(\varphi\bar x)$. By homogeneity and~\eqref{eq:covariant},
the expressions $I(a;x)(x_1\wedge x_2)^p e^q$ therefore glue to a section
\begin{equation}\label{eq:bundle-covariant}
 I(s)\in H^0\bigl(T,S^m\mathcal E\otimes
             (\det\mathcal E)^p\otimes\mathcal L^q\bigr).
\end{equation}
In particular, for $n$ even an invariant of degree $q$ gives a section
of $\bigl((\det\mathcal E)^{n/2}\otimes\mathcal L\bigr)^q$.
Two such invariants of the same degree give an \emph{absolute
invariant} by division wherever the denominator is nonzero.

The nullcone consists of the forms on which every invariant of
positive degree vanishes. By Hilbert's criterion \cite{Hilbert},
a nonzero binary form belongs to the nullcone if and only if it
has a root of multiplicity strictly greater than $n/2$.

\section{Hyperelliptic fibrations and binary octavics}\label{sec:invariants}
In this section and Section~\ref{sec:hyper-delta} the general fiber
is hyperelliptic. We describe stable limits by means of admissible double covers.
\subsection{Boundary relations in genus three}

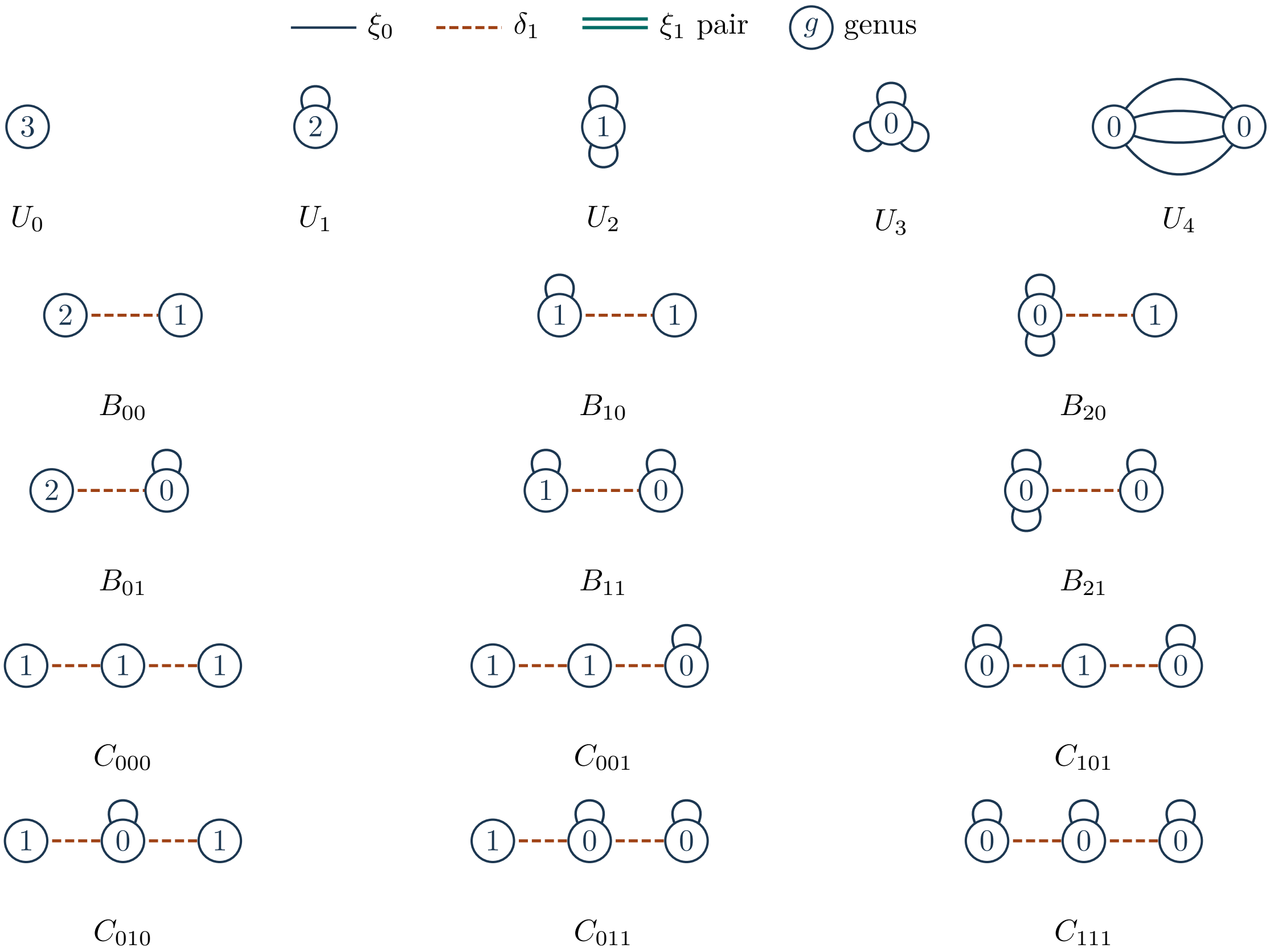
\begin{figure}[!t]\centering
\pdfbookmark[2]{Stable graphs without a paired cut}{graphunpaired}
{\small
 \tikz[baseline=-2pt]{\draw[single] (0,0)--(.76,0);} $\xi_0$
 \quad \tikz[baseline=-2pt]{\draw[bridge] (0,0)--(.76,0);} $\delta_1$
 \quad \tikz[baseline=-2pt]{\draw[paired] (0,0)--(.76,0);\draw[paired] (0,.10)--(.76,.10);} $\xi_1$ pair
 \quad \tikz[baseline=-2pt]{\node[gv] at (0,0) {$g$};} genus
 }\par\smallskip
\begin{tabular*}{\linewidth}{@{\extracolsep{\fill}}ccccc@{}}
\makebox[82pt][c]{\gcell{$U_0$}{%
\begin{tikzpicture}[x=1pt,y=1pt]
\path (-1,-21) rectangle (1,21);
\node[gv] at (0,0) {3};
\end{tikzpicture}}} & \makebox[82pt][c]{\gcell{$U_1$}{%
\begin{tikzpicture}[x=1pt,y=1pt]
\path (-1,-21) rectangle (1,21);
\draw[single] (0,0) .. controls (16.06,17.84) and (-16.06,17.84) .. (0,0);
\node[gv] at (0,0) {2};
\end{tikzpicture}}} & \makebox[82pt][c]{\gcell{$U_2$}{%
\begin{tikzpicture}[x=1pt,y=1pt]
\path (-1,-21) rectangle (1,21);
\draw[single] (0,0) .. controls (16.06,17.84) and (-16.06,17.84) .. (0,0);
\draw[single] (0,0) .. controls (-16.06,-17.84) and (16.06,-17.84) .. (0,0);
\node[gv] at (0,0) {1};
\end{tikzpicture}}} & \makebox[82pt][c]{\gcell{$U_3$}{%
\begin{tikzpicture}[x=1pt,y=1pt]
\path (-1,-21) rectangle (1,21);
\draw[single] (0,0) .. controls (16.06,17.84) and (-16.06,17.84) .. (0,0);
\draw[single] (0,0) .. controls (-23.48,4.99) and (-7.42,-22.83) .. (0,0);
\draw[single] (0,0) .. controls (7.42,-22.83) and (23.48,4.99) .. (0,0);
\node[gv] at (0,0) {0};
\end{tikzpicture}}} & \makebox[82pt][c]{\gcell{$U_4$}{%
\begin{tikzpicture}[x=1pt,y=1pt]
\path (-1,-21) rectangle (1,21);
\draw[single] (0,0) .. controls (11.18,-21) and (31.82,-21) .. (43,0);
\draw[single] (0,0) .. controls (11.18,-7) and (31.82,-7) .. (43,0);
\draw[single] (0,0) .. controls (11.18,7) and (31.82,7) .. (43,0);
\draw[single] (0,0) .. controls (11.18,21) and (31.82,21) .. (43,0);
\node[gv] at (0,0) {0};
\node[gv] at (43,0) {0};
\end{tikzpicture}}}
\end{tabular*}
\par\smallskip
\begin{tabular*}{\linewidth}{@{\extracolsep{\fill}}ccc@{}}
\makebox[145pt][c]{\gcell{$B_{00}$}{%
\begin{tikzpicture}[x=1pt,y=1pt]
\path (-1,-21) rectangle (1,21);
\draw[bridge] (0,0) -- (38,0);
\node[gv] at (0,0) {2};
\node[gv] at (38,0) {1};
\end{tikzpicture}}} & \makebox[145pt][c]{\gcell{$B_{10}$}{%
\begin{tikzpicture}[x=1pt,y=1pt]
\path (-1,-21) rectangle (1,21);
\draw[bridge] (0,0) -- (38,0);
\draw[single] (0,0) .. controls (16.06,17.84) and (-16.06,17.84) .. (0,0);
\node[gv] at (0,0) {1};
\node[gv] at (38,0) {1};
\end{tikzpicture}}} & \makebox[145pt][c]{\gcell{$B_{20}$}{%
\begin{tikzpicture}[x=1pt,y=1pt]
\path (-1,-21) rectangle (1,21);
\draw[bridge] (0,0) -- (38,0);
\draw[single] (0,0) .. controls (16.06,17.84) and (-16.06,17.84) .. (0,0);
\draw[single] (0,0) .. controls (-16.06,-17.84) and (16.06,-17.84) .. (0,0);
\node[gv] at (0,0) {0};
\node[gv] at (38,0) {1};
\end{tikzpicture}}}\\[7pt]
\makebox[145pt][c]{\gcell{$B_{01}$}{%
\begin{tikzpicture}[x=1pt,y=1pt]
\path (-1,-21) rectangle (1,21);
\draw[bridge] (0,0) -- (38,0);
\draw[single] (38,0) .. controls (54.06,17.84) and (21.94,17.84) .. (38,0);
\node[gv] at (0,0) {2};
\node[gv] at (38,0) {0};
\end{tikzpicture}}} & \makebox[145pt][c]{\gcell{$B_{11}$}{%
\begin{tikzpicture}[x=1pt,y=1pt]
\path (-1,-21) rectangle (1,21);
\draw[bridge] (0,0) -- (38,0);
\draw[single] (0,0) .. controls (16.06,17.84) and (-16.06,17.84) .. (0,0);
\draw[single] (38,0) .. controls (54.06,17.84) and (21.94,17.84) .. (38,0);
\node[gv] at (0,0) {1};
\node[gv] at (38,0) {0};
\end{tikzpicture}}} & \makebox[145pt][c]{\gcell{$B_{21}$}{%
\begin{tikzpicture}[x=1pt,y=1pt]
\path (-1,-21) rectangle (1,21);
\draw[bridge] (0,0) -- (38,0);
\draw[single] (0,0) .. controls (16.06,17.84) and (-16.06,17.84) .. (0,0);
\draw[single] (0,0) .. controls (-16.06,-17.84) and (16.06,-17.84) .. (0,0);
\draw[single] (38,0) .. controls (54.06,17.84) and (21.94,17.84) .. (38,0);
\node[gv] at (0,0) {0};
\node[gv] at (38,0) {0};
\end{tikzpicture}}}\\[7pt]
\makebox[145pt][c]{\gcell{$C_{000}$}{%
\begin{tikzpicture}[x=1pt,y=1pt]
\path (-1,-21) rectangle (1,21);
\draw[bridge] (0,0) -- (32,0);
\draw[bridge] (32,0) -- (64,0);
\node[gv] at (0,0) {1};
\node[gv] at (32,0) {1};
\node[gv] at (64,0) {1};
\end{tikzpicture}}} & \makebox[145pt][c]{\gcell{$C_{001}$}{%
\begin{tikzpicture}[x=1pt,y=1pt]
\path (-1,-21) rectangle (1,21);
\draw[bridge] (0,0) -- (32,0);
\draw[bridge] (32,0) -- (64,0);
\draw[single] (64,0) .. controls (80.06,17.84) and (47.94,17.84) .. (64,0);
\node[gv] at (0,0) {1};
\node[gv] at (32,0) {1};
\node[gv] at (64,0) {0};
\end{tikzpicture}}} & \makebox[145pt][c]{\gcell{$C_{101}$}{%
\begin{tikzpicture}[x=1pt,y=1pt]
\path (-1,-21) rectangle (1,21);
\draw[bridge] (0,0) -- (32,0);
\draw[bridge] (32,0) -- (64,0);
\draw[single] (0,0) .. controls (16.06,17.84) and (-16.06,17.84) .. (0,0);
\draw[single] (64,0) .. controls (80.06,17.84) and (47.94,17.84) .. (64,0);
\node[gv] at (0,0) {0};
\node[gv] at (32,0) {1};
\node[gv] at (64,0) {0};
\end{tikzpicture}}}\\[7pt]
\makebox[145pt][c]{\gcell{$C_{010}$}{%
\begin{tikzpicture}[x=1pt,y=1pt]
\path (-1,-21) rectangle (1,21);
\draw[bridge] (0,0) -- (32,0);
\draw[bridge] (32,0) -- (64,0);
\draw[single] (32,0) .. controls (48.06,17.84) and (15.94,17.84) .. (32,0);
\node[gv] at (0,0) {1};
\node[gv] at (32,0) {0};
\node[gv] at (64,0) {1};
\end{tikzpicture}}} & \makebox[145pt][c]{\gcell{$C_{011}$}{%
\begin{tikzpicture}[x=1pt,y=1pt]
\path (-1,-21) rectangle (1,21);
\draw[bridge] (0,0) -- (32,0);
\draw[bridge] (32,0) -- (64,0);
\draw[single] (32,0) .. controls (48.06,17.84) and (15.94,17.84) .. (32,0);
\draw[single] (64,0) .. controls (80.06,17.84) and (47.94,17.84) .. (64,0);
\node[gv] at (0,0) {1};
\node[gv] at (32,0) {0};
\node[gv] at (64,0) {0};
\end{tikzpicture}}} & \makebox[145pt][c]{\gcell{$C_{111}$}{%
\begin{tikzpicture}[x=1pt,y=1pt]
\path (-1,-21) rectangle (1,21);
\draw[bridge] (0,0) -- (32,0);
\draw[bridge] (32,0) -- (64,0);
\draw[single] (0,0) .. controls (16.06,17.84) and (-16.06,17.84) .. (0,0);
\draw[single] (32,0) .. controls (48.06,17.84) and (15.94,17.84) .. (32,0);
\draw[single] (64,0) .. controls (80.06,17.84) and (47.94,17.84) .. (64,0);
\node[gv] at (0,0) {0};
\node[gv] at (32,0) {0};
\node[gv] at (64,0) {0};
\end{tikzpicture}}}
\end{tabular*}
\caption{\small Dual graphs of stable fibers without a $\xi_1$ pair. The letters $U,B,C$
indicate zero, one and two separating edges. The subscript counts
contracted tails with two markings, from left to right. Reversal of a chain
does not change its graph. In $U_4$ all four nodes join distinct
components.}\label{fig:unpaired}
\end{figure}

\begin{figure}[!t]\centering
\pdfbookmark[2]{Stable graphs with a paired cut}{graphpaired}
{\small
 \tikz[baseline=-2pt]{\draw[single] (0,0)--(.76,0);} $\xi_0$
 \quad \tikz[baseline=-2pt]{\draw[bridge] (0,0)--(.76,0);} $\delta_1$
 \quad \tikz[baseline=-2pt]{\draw[paired] (0,0)--(.76,0);\draw[paired] (0,.10)--(.76,.10);} $\xi_1$ pair
 \quad \tikz[baseline=-2pt]{\node[gv] at (0,0) {$g$};} genus
 }\par\smallskip
\begin{tabular*}{\linewidth}{@{\extracolsep{\fill}}ccc@{}}
\makebox[145pt][c]{\gcell{$P_{00}$}{%
\begin{tikzpicture}[x=1pt,y=1pt]
\path (-1,-21) rectangle (1,21);
\draw[paired] (-19,0) .. controls (-9.12,12) and (9.12,12) .. (19,0);
\draw[paired] (-19,0) .. controls (-9.12,-12) and (9.12,-12) .. (19,0);
\node[gv] at (-19,0) {1};
\node[gv] at (19,0) {1};
\end{tikzpicture}}} & \makebox[145pt][c]{\gcell{$P_{01}$}{%
\begin{tikzpicture}[x=1pt,y=1pt]
\path (-1,-21) rectangle (1,21);
\draw[paired] (-19,0) .. controls (-9.12,12) and (9.12,12) .. (19,0);
\draw[paired] (-19,0) .. controls (-9.12,-12) and (9.12,-12) .. (19,0);
\draw[single] (19,0) .. controls (35.06,17.84) and (2.94,17.84) .. (19,0);
\node[gv] at (-19,0) {1};
\node[gv] at (19,0) {0};
\end{tikzpicture}}} & \makebox[145pt][c]{\gcell{$P_{02}$}{%
\begin{tikzpicture}[x=1pt,y=1pt]
\path (-1,-21) rectangle (1,21);
\draw[single] (19,16) .. controls (4,9.6) and (4,-9.6) .. (19,-16);
\draw[single] (19,16) .. controls (34,9.6) and (34,-9.6) .. (19,-16);
\draw[paired] (-19,0) .. controls (-9.12,16.16) and (9.12,23.84) .. (19,16);
\draw[paired] (-19,0) .. controls (-9.12,-16.16) and (9.12,-23.84) .. (19,-16);
\node[gv] at (-19,0) {1};
\node[gv] at (19,16) {0};
\node[gv] at (19,-16) {0};
\end{tikzpicture}}}\\[7pt]
\makebox[145pt][c]{\gcell{$P_{11}$}{%
\begin{tikzpicture}[x=1pt,y=1pt]
\path (-1,-21) rectangle (1,21);
\draw[paired] (-19,0) .. controls (-9.12,12) and (9.12,12) .. (19,0);
\draw[paired] (-19,0) .. controls (-9.12,-12) and (9.12,-12) .. (19,0);
\draw[single] (-19,0) .. controls (-2.94,17.84) and (-35.06,17.84) .. (-19,0);
\draw[single] (19,0) .. controls (35.06,17.84) and (2.94,17.84) .. (19,0);
\node[gv] at (-19,0) {0};
\node[gv] at (19,0) {0};
\end{tikzpicture}}} & \makebox[145pt][c]{\gcell{$P_{12}$}{%
\begin{tikzpicture}[x=1pt,y=1pt]
\path (-1,-21) rectangle (1,21);
\draw[single] (19,16) .. controls (4,9.6) and (4,-9.6) .. (19,-16);
\draw[single] (19,16) .. controls (34,9.6) and (34,-9.6) .. (19,-16);
\draw[paired] (-19,0) .. controls (-9.12,16.16) and (9.12,23.84) .. (19,16);
\draw[paired] (-19,0) .. controls (-9.12,-16.16) and (9.12,-23.84) .. (19,-16);
\draw[single] (-19,0) .. controls (-2.94,17.84) and (-35.06,17.84) .. (-19,0);
\node[gv] at (-19,0) {0};
\node[gv] at (19,16) {0};
\node[gv] at (19,-16) {0};
\end{tikzpicture}}} & \makebox[145pt][c]{\gcell{$P_{22}$}{%
\begin{tikzpicture}[x=1pt,y=1pt]
\path (-1,-21) rectangle (1,21);
\draw[single] (-19,16) .. controls (-34,9.6) and (-34,-9.6) .. (-19,-16);
\draw[single] (-19,16) .. controls (-4,9.6) and (-4,-9.6) .. (-19,-16);
\draw[single] (19,16) .. controls (4,9.6) and (4,-9.6) .. (19,-16);
\draw[single] (19,16) .. controls (34,9.6) and (34,-9.6) .. (19,-16);
\draw[paired] (-19,16) -- (19,16);
\draw[paired] (-19,-16) -- (19,-16);
\node[gv] at (-19,16) {0};
\node[gv] at (-19,-16) {0};
\node[gv] at (19,16) {0};
\node[gv] at (19,-16) {0};
\end{tikzpicture}}}\\[7pt]
\makebox[145pt][c]{\gcell{$P_{03}$}{%
\begin{tikzpicture}[x=1pt,y=1pt]
\path (-1,-21) rectangle (1,21);
\draw[bridge] (19,0) -- (48,0);
\draw[paired] (-19,0) .. controls (-9.12,12) and (9.12,12) .. (19,0);
\draw[paired] (-19,0) .. controls (-9.12,-12) and (9.12,-12) .. (19,0);
\node[gv] at (-19,0) {1};
\node[gv] at (19,0) {0};
\node[gv] at (48,0) {1};
\end{tikzpicture}}} & \makebox[145pt][c]{\gcell{$P_{04}$}{%
\begin{tikzpicture}[x=1pt,y=1pt]
\path (-1,-21) rectangle (1,21);
\draw[bridge] (19,0) -- (48,0);
\draw[paired] (-19,0) .. controls (-9.12,12) and (9.12,12) .. (19,0);
\draw[paired] (-19,0) .. controls (-9.12,-12) and (9.12,-12) .. (19,0);
\draw[single] (48,0) .. controls (64.06,17.84) and (31.94,17.84) .. (48,0);
\node[gv] at (-19,0) {1};
\node[gv] at (19,0) {0};
\node[gv] at (48,0) {0};
\end{tikzpicture}}} & \makebox[145pt][c]{\gcell{$P_{13}$}{%
\begin{tikzpicture}[x=1pt,y=1pt]
\path (-1,-21) rectangle (1,21);
\draw[bridge] (19,0) -- (48,0);
\draw[paired] (-19,0) .. controls (-9.12,12) and (9.12,12) .. (19,0);
\draw[paired] (-19,0) .. controls (-9.12,-12) and (9.12,-12) .. (19,0);
\draw[single] (-19,0) .. controls (-2.94,17.84) and (-35.06,17.84) .. (-19,0);
\node[gv] at (-19,0) {0};
\node[gv] at (19,0) {0};
\node[gv] at (48,0) {1};
\end{tikzpicture}}}\\[7pt]
\makebox[145pt][c]{\gcell{$P_{14}$}{%
\begin{tikzpicture}[x=1pt,y=1pt]
\path (-1,-21) rectangle (1,21);
\draw[bridge] (19,0) -- (48,0);
\draw[paired] (-19,0) .. controls (-9.12,12) and (9.12,12) .. (19,0);
\draw[paired] (-19,0) .. controls (-9.12,-12) and (9.12,-12) .. (19,0);
\draw[single] (-19,0) .. controls (-2.94,17.84) and (-35.06,17.84) .. (-19,0);
\draw[single] (48,0) .. controls (64.06,17.84) and (31.94,17.84) .. (48,0);
\node[gv] at (-19,0) {0};
\node[gv] at (19,0) {0};
\node[gv] at (48,0) {0};
\end{tikzpicture}}} & \makebox[145pt][c]{\gcell{$P_{23}$}{%
\begin{tikzpicture}[x=1pt,y=1pt]
\path (-1,-21) rectangle (1,21);
\draw[single] (-19,16) .. controls (-34,9.6) and (-34,-9.6) .. (-19,-16);
\draw[single] (-19,16) .. controls (-4,9.6) and (-4,-9.6) .. (-19,-16);
\draw[bridge] (19,0) -- (48,0);
\draw[paired] (-19,16) .. controls (-9.12,23.84) and (9.12,16.16) .. (19,0);
\draw[paired] (-19,-16) .. controls (-9.12,-23.84) and (9.12,-16.16) .. (19,0);
\node[gv] at (-19,16) {0};
\node[gv] at (-19,-16) {0};
\node[gv] at (19,0) {0};
\node[gv] at (48,0) {1};
\end{tikzpicture}}} & \makebox[145pt][c]{\gcell{$P_{24}$}{%
\begin{tikzpicture}[x=1pt,y=1pt]
\path (-1,-21) rectangle (1,21);
\draw[single] (-19,16) .. controls (-34,9.6) and (-34,-9.6) .. (-19,-16);
\draw[single] (-19,16) .. controls (-4,9.6) and (-4,-9.6) .. (-19,-16);
\draw[bridge] (19,0) -- (48,0);
\draw[paired] (-19,16) .. controls (-9.12,23.84) and (9.12,16.16) .. (19,0);
\draw[paired] (-19,-16) .. controls (-9.12,-23.84) and (9.12,-16.16) .. (19,0);
\draw[single] (48,0) .. controls (64.06,17.84) and (31.94,17.84) .. (48,0);
\node[gv] at (-19,16) {0};
\node[gv] at (-19,-16) {0};
\node[gv] at (19,0) {0};
\node[gv] at (48,0) {0};
\end{tikzpicture}}}\\[7pt]
\makebox[145pt][c]{\gcell{$P_{33}$}{%
\begin{tikzpicture}[x=1pt,y=1pt]
\path (-1,-21) rectangle (1,21);
\draw[bridge] (-19,0) -- (-48,0);
\draw[bridge] (19,0) -- (48,0);
\draw[paired] (-19,0) .. controls (-9.12,12) and (9.12,12) .. (19,0);
\draw[paired] (-19,0) .. controls (-9.12,-12) and (9.12,-12) .. (19,0);
\node[gv] at (-19,0) {0};
\node[gv] at (-48,0) {1};
\node[gv] at (19,0) {0};
\node[gv] at (48,0) {1};
\end{tikzpicture}}} & \makebox[145pt][c]{\gcell{$P_{34}$}{%
\begin{tikzpicture}[x=1pt,y=1pt]
\path (-1,-21) rectangle (1,21);
\draw[bridge] (-19,0) -- (-48,0);
\draw[bridge] (19,0) -- (48,0);
\draw[paired] (-19,0) .. controls (-9.12,12) and (9.12,12) .. (19,0);
\draw[paired] (-19,0) .. controls (-9.12,-12) and (9.12,-12) .. (19,0);
\draw[single] (48,0) .. controls (64.06,17.84) and (31.94,17.84) .. (48,0);
\node[gv] at (-19,0) {0};
\node[gv] at (-48,0) {1};
\node[gv] at (19,0) {0};
\node[gv] at (48,0) {0};
\end{tikzpicture}}} & \makebox[145pt][c]{\gcell{$P_{44}$}{%
\begin{tikzpicture}[x=1pt,y=1pt]
\path (-1,-21) rectangle (1,21);
\draw[bridge] (-19,0) -- (-48,0);
\draw[bridge] (19,0) -- (48,0);
\draw[paired] (-19,0) .. controls (-9.12,12) and (9.12,12) .. (19,0);
\draw[paired] (-19,0) .. controls (-9.12,-12) and (9.12,-12) .. (19,0);
\draw[single] (-48,0) .. controls (-31.94,17.84) and (-64.06,17.84) .. (-48,0);
\draw[single] (48,0) .. controls (64.06,17.84) and (31.94,17.84) .. (48,0);
\node[gv] at (-19,0) {0};
\node[gv] at (-48,0) {0};
\node[gv] at (19,0) {0};
\node[gv] at (48,0) {0};
\end{tikzpicture}}}
\end{tabular*}
\caption{\small Dual graphs of stable fibers $P_{ij}$ with one $\xi_1$ pair.
Read each side from the middle outwards. Indices $0,1,2$ count
double roots on a quartic, with $2$ denoting a square. Indices
$3,4$ denote a smooth or nodal elliptic tail. Only the first six
graphs have no separating edge.}\label{fig:paired}
\end{figure}
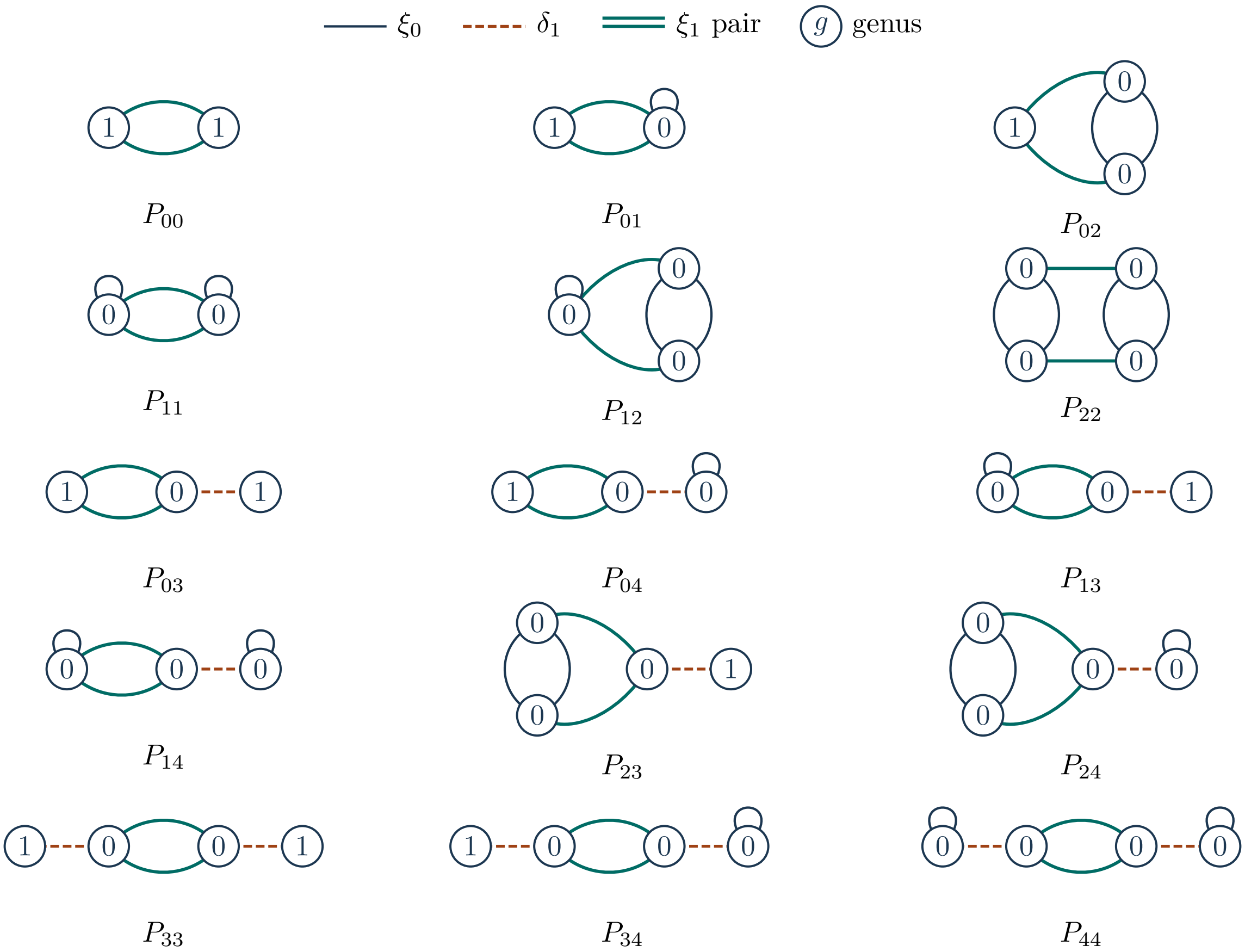

The stable rational quotient carries eight markings, one for each branch point of the hyperelliptic double cover.
Figures~\ref{fig:unpaired} and~\ref{fig:paired} expand the ten
weighted classes of \cite[Section~2.2, Figure~I]{Ash26}.
Our $\xi_0,\xi_1$ correspond to $\eta_0,\eta_1$ there.
Our subscripts follow the captions. For example, our
$B_{00}$ is Ashikaga's $B_{21}$, with normalization genera two and one.
Write $\xi_j=\sum_p\xi_j(F_p)$ for $j=0,1$, with the conventions of
\cite{CornalbaHarris,Liu2016}. A conjugate pair of nodes of type
$\xi_1$ counts once in $\xi_1$ and twice in $\delta_0$. On a stable
cover we write $\xi_j(z),\delta_1(z)$ for the corresponding counts
at $z\in\widetilde B$, with each node counted with its exponent in
$uv=s^m$. The relation of genus three hyperelliptic 
\cite[(5.2)]{LiuTan} gives
\begin{equation}\label{eq:hyp-relations}
\begin{aligned}
 \delta_0&=\xi_0+2\xi_1,\quad \delta=\delta_0+\delta_1,\\
 28\lambda&=3\xi_0+8\xi_1+8\delta_1,\\
 7\kappa&=2\xi_0+10\xi_1+17\delta_1.
\end{aligned}
\end{equation}
For an edge of the rational quotient with equation $uv=s^m$ over
$t=s^e$, the split of the eight markings determines its contribution.
\begin{equation}\label{eq:split-depth}
\begin{array}{c|ccc}
 &\xi_0(F_p)&\xi_1(F_p)&\delta_1(F_p)\\ \hline
 2+6&2m/e&0&0\\
 4+4&0&m/e&0\\
 3+5&0&0&m/(2e)
\end{array}
\end{equation}
Over a tail with two markings, contracting the rational bridge adds the two
exponents. A $4+4$ split gives two conjugate nodes, each with exponent
$m$. A $3+5$ split gives one ramified node with exponent $m/2$.

In Series E of \cite[Section~2.2 and Figure~VII, p.~67]{Ash26}, the
$\xi_1$ pair joins two of the five curves of arithmetic
genus one, each with two marked points. Figure~\ref{fig:paired} lists the unordered pairs.

In particular $\delta>0$. Indeed, otherwise $28\lambda=0$
by~\eqref{eq:hyp-relations}, contrary to non-isotriviality
\cite[p.~165, after Theorem~1.10]{Tan2010}.

\subsection{Invariants of binary octavics}

The branch divisor of a smooth hyperelliptic curve of genus three is
given by a binary form of degree eight. We write $(X,Z)=(x_1,x_2)$
and specify the normalization used to evaluate its invariants at
singular fibers.

For binary forms $U,V$ of degrees $m,n$, respectively, their $r$th transvectant is
\begin{equation}\label{eq:transvectant}
(U,V)_r=\frac{(m-r)!(n-r)!}{m!n!}
\sum_{j=0}^r(-1)^j\binom rj
\frac{\partial^rU}{\partial X^{r-j}\partial Z^j}
\frac{\partial^rV}{\partial X^j\partial Z^{r-j}}.
\end{equation}
For a binary octavic $F$, put
\[
\begin{gathered}
G=(F,F)_4,\quad K=(F,F)_6,\quad H=(K,K)_2,\\
M_4=(F,K)_4,\quad N_4=(F,H)_4,\quad P_4=(G,K)_4,\quad Q_4=(G,H)_4.
\end{gathered}
\]
The Shioda invariants in this convention are
\begin{align}\label{eq:shioda}
J_2&=(F,F)_8,&J_3&=(F,G)_8,&J_4&=(K,K)_4,\notag\\
J_5&=(K,M_4)_4,&J_6&=(K,H)_4,&J_7&=(M_4,H)_4,\\
J_8&=(H,P_4)_4,&J_9&=(H,N_4)_4,&J_{10}&=(H,Q_4)_4.\notag
\end{align}
Thus $J_i$ has type $(8,0,4i,i)$. The invariant ring is generated
by $J_2,\ldots,J_{10}$ \cite[Theorem~3]{Shioda} and is finite over
$\C[J_2,\ldots,J_7]$ \cite[Theorem~5]{Shaska}. Consequently
$J_2,\ldots,J_7$ vanish simultaneously precisely on the nullcone.
In particular $[J_2:\cdots:J_7]$ is defined for an octavic with simple roots
and determines its isomorphism class up to finitely many choices
\cite[Sections~1.4--1.5]{LR}.

\subsection{From an octavic to the Hodge determinant}\label{sec:oct-hodge}

In a local equation $y^2=F(x,1)$ put
\begin{equation}\label{eq:poly-frame}
\eta_j=x^j\frac{dx}{y}\quad(0\le j\le2),\quad
\Omega=\eta_0\wedge\eta_1\wedge\eta_2.
\end{equation}
For an octavic with values in $\mathcal L$ set $\mathcal A=(\det\mathcal E)^4
\otimes\mathcal L$. By~\eqref{eq:bundle-covariant}, $J_i(F)$ is
locally the coefficient of a section of $\mathcal A^i$.
To compare $\mathcal A$ with $L$, change the equation to
$\bar F(\bar X,\bar Z)=\ell F(\varphi\bar x)$, where
$\bar x=(\bar X,\bar Z)^{\mathsf T}$. Substitution in~\eqref{eq:poly-frame}
gives $\Omega^2=\ell^3(\det\varphi)^{12}\bar\Omega^2$.
Indeed the change of the three differentials is the symmetric square
of the change of variables times $\sqrt\ell\det\varphi$, in the
corresponding monomial basis. Hence $L^2$ has the transition factors
of $\mathcal A^3$. It follows that
\begin{equation}\label{eq:octavic-sections}
 S_i=J_i(F)^3\Omega^{2i}
\end{equation}
is independent of the local equation and gives a rational section of
$L^{2i}$. This comparison is local and requires no choice of a
global coordinate on the rational quotient.

We use the discriminant $D=\Disc(F)$ to compute the order
of $\Omega$ in $L$. Since $D$ has degree $14$, the same construction
gives $D^3\Omega^{28}$. Up to a nonzero constant this is the
discriminant section of Kausz. By \cite[Proposition~2.2 and
Theorem~3.1]{Kausz},
\begin{equation}\label{eq:kausz}
 3\ord_z D+28\ord_z\Omega
   =3\xi_0(z)+8\xi_1(z)+8\delta_1(z).
\end{equation}
Here $\ord_z D$ refers to the chosen equation. We may make a local
base change to split the rational quotient and order the branch
points, since both sides scale by the ramification index.

If the only nodes are of type $\xi_0$, the rational quotient is
smooth after contraction of the tails with two markings. Locally at a node
the involution exchanges the branches of $uv=s^m$ and the quotient
has coordinate $u+v$. Thus over the stable disc itself the cover is
given by an octavic $F_s$ with holomorphic coefficients and at most
double roots on the central fiber. The double cover formula for the
dualizing sheaf gives the basis~\eqref{eq:poly-frame} also at $s=0$,
since $\omega_{\PP^1}(4)=\OO_{\PP^1}(2)$. In particular
\begin{equation}\label{eq:cubing-order}
\ord_s S_i=3\ord_s J_i(F_s)\in 3\Z_{\ge0}
\end{equation}
for $S_i\ne0$, including on the stable cover of degree $e$. The same
holds at a smooth stable fiber.

For nonzero $J_i,J_j$ let
\begin{equation}\label{eq:Rij}
R_{ij}=\frac{J_i^{j/\gcd(i,j)}}{J_j^{i/\gcd(i,j)}}.
\end{equation}
These absolute invariants are rational functions on $B$. For
$a=j/\gcd(i,j)$ and $b=i/\gcd(i,j)$ one has
$\pi^*R_{ij}^3=S_i^a/S_j^b$. If $S_i,S_j$ are regular sections of
$M^{2i},M^{2j}$ with $\deg M=d\mu$, Lemma~\ref{lem:quotient} gives
\begin{equation}\label{eq:Rij-bound}
3\deg R_{ij}\le2\lcm(i,j)\mu.
\end{equation}
For a fixed nonzero $J_i$ with $2\le i\le7$, at least one such ratio with $2\le j\le7$ is nonconstant in a non-isotrivial family. Indeed, if all the ratios were constant, after normalizing $J_i$ in weighted coordinates the other coordinates would each have finitely many possible values. Finiteness over $\C[J_2,\ldots,J_7]$ would then make the moduli map constant. If all nodes are of type $\xi_0$, the $S_i$ are regular in $L^{2i}$ by \eqref{eq:cubing-order}, so
\begin{equation}\label{eq:anchor-bound}
J_i\not\equiv0\quad\Longrightarrow\quad
\lambda\ge\frac{3}{2\max_{2\le j\le7}\lcm(i,j)}.
\end{equation}
For $i=2,3$ the bounds are $3/28$ and $1/14$, respectively.

\subsection{Siegel modular forms on the locus of curves of compact type}

For a family of compact type the relative Jacobian is an abelian
scheme with Hodge bundle $\mathbb E$. A scalar Siegel modular form
$\Phi$ of weight $k$ therefore gives a regular section of $L^k$.
For even $k$, Igusa's homomorphism \cite[Theorem~4]{Igusa} gives
an octavic invariant $\rho(\Phi)$ of degree $q=3k/2$ and determinant
exponent $p=6k$. On the smooth hyperelliptic locus we have
$\Phi=\rho(\Phi)(F)\Omega^k$ with the normalization below.

Let $I_2,\ldots,I_{10}$ denote Tsuyumine's generators of the octavic
invariant ring \cite[\S5]{Tsuyumine}. We use the restriction formulas
of \cite[\S\S23--26]{Tsuyumine} in the normalization of
\cite[Proposition~3.2 and Theorem~3.4]{LG}.
\begin{equation}\label{eq:octavic-modular-forms}
\begin{array}{c|cccccccc}
\Phi&\alpha_4&\alpha_6&\alpha_{12}&\beta_{14}&\beta_{16}&\gamma_{20}&\gamma_{24}&\delta_{30}\\\hline
\rho(\Phi)&2^{-3}I_6&I_9&2^{-3}3^{-2}I_4D&I_7D&I_{10}D&I_2D^2&I_8D^2&I_3D^3
\end{array}
\end{equation}
The subscript of $\Phi$ is its weight, that of $I_i$ its degree.
For example $\delta_{30}=I_3D^3\Omega^{30}$, where $3+3\cdot14=45$.
Also $\rho(\chi_{28})=D^3$, so on this locus
$\chi_{28}$ agrees with the discriminant section in~\eqref{eq:kausz}
up to a nonzero constant.

\begin{lemma}\label{lem:separating-vanishing}
Suppose the stable fiber at $z\in \widetilde B$ consists of smooth components of
genera one and two meeting at a node with local equation $uv=s^m$. Then
$\ord_z\delta_{30}\ge 6m$. Moreover, each $S_i$ extends locally as a
section of $L(m[z])^{\otimes 2i}$.
\end{lemma}
\begin{proof}
After ordering the branch points and removing a scalar twist, take
a coordinate $u$ on the component with five markings. The quotient
node has exponent $2m$ by~\eqref{eq:split-depth}, so we may write
\begin{equation}\label{eq:sep-polynomial}
y^2=P_s(u)=\prod_{i=1}^5(u-b_i(s))
                \prod_{j=1}^3\left(1-\frac{s^{2m}u}{a_j(s)}\right),
\end{equation}
where the $b_i(0)$ are distinct and the $a_j(0)$ are distinct and
nonzero. In the reciprocal coordinate, three roots coalesce at depth
$2m$ and the others stay distinct from one another and from the
cluster. Thus $\ord_zD=2\binom32(2m)=12m$. By~\eqref{eq:kausz},
\[
 \ord_z\Omega=(8m-3\cdot12m)/28=-m .
\]
Since $I_3(P_s)$ and $J_i(P_s)$ are holomorphic,
$\ord_z\delta_{30}\ge3\cdot12m-30m=6m$ and
$\ord_z S_i\ge-2im$. Both inequalities descend under base change.
\end{proof}

\subsection{Periodic monodromy and the factor seven}

Write $\operatorname{den}(x)$ for the
positive denominator of a rational number in lowest terms.

\begin{lemma}\label{lem:seven-denominator}
If $7\mid\operatorname{den}(\lambda)$, there is a singular fiber $F_p$
whose monodromy is periodic of order $7$ or $14$. Its stable reduction is
\[
 W_7\colon y^2=x^7+1,\quad \beta_{14}(W_7)\ne0.
\]
\end{lemma}
\begin{proof}
Since $\chi_f$ is integral, \eqref{eq:local-chi} gives a point
$p$ with $7\mid\operatorname{den}(\chi_{F_p})$. Thus $7\mid e$
by~\eqref{eq:weights}.
If $Y$ were singular, an element of order seven would fix the
graph by \cite[Lemma~3.4]{AI02} and every branch since its
order is odd. On each normalization component it fixes a marked
point. This excludes order seven in genera one and two by
\cite[Lemma~1.4]{AI02}, and a rational component has at least
three fixed points. This contradicts faithfulness.

Thus $Y$ has graph \gref{fig:unpaired}{U_0}. Among the hyperelliptic
periodic classes of \cite[Lemma~1.3]{Ish07}, only powers of the
generator of order $14$ can have period divisible by seven
\cite[Theorem~5.1]{Ash26}. Hence $e=7$ or $14$.
The subgroup of order seven acts faithfully on the hyperelliptic
quotient. Its branch set is a fixed point and a free orbit, giving
$W_7$ after moving the fixed point to infinity and scaling.

For $F=X^7Z+Z^8$ the substitution $(X,Z)\mapsto(\zeta_7 X,Z)$
fixes $F$. By~\eqref{eq:covariant}, $I_i(F)=\zeta_7^{4i} I_i(F)$.
Only $I_7$ can be nonzero among the generators. Since $F$ has only simple roots, $I_7(F)\ne0$. Now $\rho(\beta_{14})=I_7D$ gives the claim.
\end{proof}

Table~\ref{tab:local} lists the twelve choices of periodic action
on $W_7$ in the column order of Figure~\ref{fig:periods}. The differentials
$x^{i-1}dx/y$ have weights $\{ia/7+(e-7)/14\}$ for $1\le i\le3$,
where braces denote fractional part and $a$ is the exponent in
Appendix~\ref{app:graphs}.

\section{Sharp bounds on the hyperelliptic locus}\label{sec:hyper-delta}

If all nodes are separating, then $\lambda=2\delta/7$ and
$\kappa=17\delta/7$ by~\eqref{eq:hyp-relations}. The boundary
bound therefore suffices in this case.

\subsection{The boundary degree}

If $\delta<1/12$, all nodes are separating by~\eqref{eq:general-local}.

\begin{lemma}\label{lem:thin-sep}
If $0<\delta_1(F_p)<1/12$, then $G_{\mathcal C}$ is graph (B)
of \cite[Lemma~3.6]{LiuTan} and the dual graph of $Y$ is
\gref{fig:unpaired}{B_{00}}. The unique cut curve $\gamma$ is
of type $1$ and is not amphidrome. Its two sides have genera one and two,
and the marked point on the side of genus two is a Weierstrass point.
The first eight rows of Table~\ref{tab:local} give the periodic maps
on the capped components and
$q=|c(\phi_{F_p},\gamma)|=\delta_1(F_p)$.
\end{lemma}

\begin{proof}
A cut curve $\gamma$ of type $1$ is not amphidrome. If $\lambda_i$ are
the rotation orders of its return map on the two sides, then
\cite[(2.5)]{LiuTan} gives
\[
 1/12>\delta_1(F_p)\ge m_\gamma|c(\phi_{F_p},\gamma)|
 \ge 1/\lcm(\lambda_1,\lambda_2),
\]
since the middle term is a positive sum of two rotation fractions
and an integer. On the side of genus one $\lambda_1$ divides $4$ or
$6$, and divides $2$ for a nodal rational curve. If the side of genus two
is singular, its marked component has genus at most one.
An elliptic component gives the same divisors, and a rational one
has at most five special points by stability and degree three of
the pointed dualizing sheaf. Fixing the mark gives order at most
four. The least common multiple would divide $12$.

The side of genus two is therefore smooth. By
\cite[Section~5.5, (5.21)]{Ash26} the attachment is Weierstrass
and $\lambda_2$ divides $8$ or $10$. Hence $\lambda_1>2$ and
the graph is \gref{fig:unpaired}{B_{00}}. Write $x_i$ for the
rotation fraction of $g$ at the marked point on the side of genus $i$.
The smoothing character gives $x_1+x_2=1+q$, since each nonzero
fraction is at least $1/10$. Enumerating the reduced fractions with
these orders gives the first eight pairs in Table~\ref{tab:local}.
The elliptic component has $j=1728$ for order four and $j=0$
otherwise. The component of genus two is $D_8\colon v^2=u^5+u$
for order eight and $D_{10}\colon v^2=u^5+1$ for order five or ten
\cite[Section~2.5, pp.~25--26]{Ash26}. The Weierstrass vanishing
sequence $0,2$ gives weights $x_2,\{3x_2\}$ on the summand
of genus two. Thus $\chi_{F_p}=x_1+x_2+\{3x_2\}$ by~\eqref{eq:weights}.
\end{proof}

\begin{table}[p]
\centering\small
\caption{Local Chern numbers $\chi_F$ and total valencies of the periodic maps
on the capped components.}\label{tab:local}
\begin{minipage}{\linewidth}\small
For a single cut put $q=|c(\phi_F,\gamma)|$ and for a periodic map put
$q=0$. We use the generator in~\eqref{eq:weights}. A rotation
$r/\lambda$ of a first return map gives the valency
$\sigma/\lambda$ with $r\sigma\equiv1\bmod\lambda$
\cite[Section~2]{LiuTan}. Each sum lists orbits, with repetitions.
On $B_{00}$ the two sums refer to the components of genera one and two,
respectively. The first two rows give $F_a,F_b$, the fifth gives
$f_D$ at infinity and the ninth gives $f_H$ at zero.
\end{minipage}\par\medskip
\setlength{\tabcolsep}{3pt}\renewcommand{\arraystretch}{1.02}
\begin{tabular*}{\linewidth}{@{\extracolsep{\fill}}ccccc@{}}
\toprule
$q$ & $(x_1,x_2)$ or data & Genus one or action & Total valency & $\chi_F$\\
\midrule\multicolumn{5}{@{}l}{\gref{fig:unpaired}{B_{00}}. Separating cut (Figures~\ref{fig:sep} and \ref{fig:example}). Marked valencies come first.}\\[2pt]
$1/30$&$(1/3,7/10)$&$1/3+1/3+1/3$&$3/10+1/5+1/2$&$17/15$\\
$1/30$&$(5/6,1/5)$&$5/6+2/3+1/2$&$1/5+2/5+2/5$&$49/30$\\
$1/15$&$(1/6,9/10)$&$1/6+1/3+1/2$&$9/10+3/5+1/2$&$53/30$\\
$1/15$&$(2/3,2/5)$&$2/3+2/3+2/3$&$3/5+1/5+1/5$&$19/15$\\
$1/24$&$(1/6,7/8)$&$1/6+1/3+1/2$&$7/8+5/8+1/2$&$5/3$\\
$1/24$&$(2/3,3/8)$&$2/3+2/3+2/3$&$3/8+1/8+1/2$&$7/6$\\
$1/20$&$(1/4,4/5)$&$1/4+1/4+1/2$&$4/5+3/5+3/5$&$29/20$\\
$1/20$&$(3/4,3/10)$&$3/4+3/4+1/2$&$7/10+4/5+1/2$&$39/20$\\
$1/12$&$(1/3,3/4)$&$1/3+1/3+1/3$&$3/4+1/4+1/2+1/2$&$4/3$\\
\midrule\multicolumn{5}{@{}l}{\gref{fig:unpaired}{U_1}. Nonseparating cut (Figure~\ref{fig:loop}). The sign records the action on $w=y/x$.}\\[2pt]
$1/3$&$(n,\varepsilon)=(3,+)$&$\alpha=\exp(2\pi i\cdot 2/3)$&$1/3+1/3+2/3+2/3$&$1$\\
$1/3$&$(n,\varepsilon)=(3,-)$&$\alpha=\exp(2\pi i\cdot 2/3)$&$1/3+2/3+1/2+1/2$&$3/2$\\
$1/3$&$(n,\varepsilon)=(6,+)$&$\alpha=\exp(2\pi i\cdot 1/6)$&$1/6+1/6+2/3$&$1/2$\\
$1/3$&$(n,\varepsilon)=(6,-)$&$\alpha=\exp(2\pi i\cdot 1/6)$&$5/6+5/6+1/3$&$2$\\
$1/5$&$(n,\varepsilon)=(5,+)$&$\alpha=\exp(2\pi i\cdot 3/5)$&$2/5+2/5+1/5$&$4/5$\\
$1/5$&$(n,\varepsilon)=(5,-)$&$\alpha=\exp(2\pi i\cdot 3/5)$&$3/10+1/5+1/2$&$13/10$\\
$2/5$&$(n,\varepsilon)=(5,+)$&$\alpha=\exp(2\pi i\cdot 1/5)$&$1/5+1/5+3/5$&$3/5$\\
$2/5$&$(n,\varepsilon)=(5,-)$&$\alpha=\exp(2\pi i\cdot 1/5)$&$9/10+3/5+1/2$&$21/10$\\
\midrule\multicolumn{5}{@{}l}{\gref{fig:unpaired}{U_0}. Smooth reduction $W_7$ (Figure~\ref{fig:periods}). Each row gives one generator.}\\[2pt]
$0$&$F_{(i_{26})}$&$e=7,\ a=1$&$1/7+1/7+5/7$&$6/7$\\
$0$&$F_{(i_{29})}$&$e=7,\ a=2$&$4/7+4/7+6/7$&$12/7$\\
$0$&$F_{(i_{31})}$&$e=7,\ a=3$&$5/7+5/7+4/7$&$11/7$\\
$0$&$F_{(i_{32})}$&$e=7,\ a=4$&$2/7+2/7+3/7$&$10/7$\\
$0$&$F_{(i_{30})}$&$e=7,\ a=5$&$3/7+3/7+1/7$&$9/7$\\
$0$&$F_{(i_{25})}$&$e=7,\ a=6$&$6/7+6/7+2/7$&$15/7$\\
$0$&$F_{(i_{3})}$&$e=14,\ a=1$&$1/2+4/7+13/14$&$33/14$\\
$0$&$F_{(i_{2})}$&$e=14,\ a=2$&$1/2+2/7+3/14$&$17/14$\\
$0$&$F_{(i_{5})}$&$e=14,\ a=3$&$1/2+6/7+9/14$&$29/14$\\
$0$&$F_{(i_{6})}$&$e=14,\ a=4$&$1/2+1/7+5/14$&$13/14$\\
$0$&$F_{(i_{1})}$&$e=14,\ a=5$&$1/2+5/7+11/14$&$25/14$\\
$0$&$F_{(i_{4})}$&$e=14,\ a=6$&$1/2+3/7+1/14$&$9/14$\\
\midrule\multicolumn{5}{@{}l}{\gref{fig:unpaired}{U_0}. Smooth reduction with elliptic quotient (Figure~\ref{fig:example}).}\\[2pt]
$0$&$f_H,\ t=\infty$&$f_D,\ r=1$&$1/2+1/2+1/2+1/2$&$1$\\
\bottomrule
\end{tabular*}\par\medskip
\begin{minipage}{\linewidth}\small
On $U_1$ the normalization has action $(x,w)\mapsto
(\alpha x,\varepsilon w)$ as in Lemma~\ref{lem:small-pure-local}.
For $q=1/5$ the two signs give (3-0-0b) and (3-0-0c), respectively.
The weights are the fractional parts of $j\arg(\alpha)/(2\pi)
+(1-\varepsilon)/4$, $j=0,1,2$. The valencies follow by taking
the return maps over zero, infinity and the simple branch points.
For $W_7$ the action is $(x,y)\mapsto(\zeta_7^a x,(-1)^{e+1}y)$.
The labels and local numbers agree with \cite[Figure~3]{LiuTan}.
Cases (3-1c) and (3-0-0a) occur in Table~\ref{tab:quartic}.
\end{minipage}
\end{table}

\begin{figure}[H]\centering
\pdfbookmark[2]{Separating cut, contribution 1/30}{graphsep}
\begin{tabular*}{\linewidth}{@{\extracolsep{\fill}}ccc@{}}
\makebox[145pt][c]{\gcell{(3-1a) \ $F_a$}{%
\begin{tikzpicture}[x=1pt,y=1pt]
\path (0,-25) rectangle (0,25);
\draw[selected] (0,0) -- (32,0);
\draw[linkedge] (0,0) -- (-24,17);
\draw[linkedge] (0,0) -- (-24,-17);
\draw[linkedge] (32,0) -- (56,17);
\draw[linkedge] (32,0) -- (56,-17);
\node[mainv] at (0,0) {10};
\node[mainv] at (32,0) {3};
\node[mv] at (-24,17) {5};
\node[mv] at (-24,-17) {2};
\node[mv] at (56,17) {1};
\node[mv] at (56,-17) {1};
\end{tikzpicture}}} & \makebox[145pt][c]{\gcell{(3-1b) \ $F_b$}{%
\begin{tikzpicture}[x=1pt,y=1pt]
\path (0,-25) rectangle (0,25);
\draw[selected] (0,0) -- (32,0);
\draw[linkedge] (0,0) -- (-20,17);
\draw[linkedge] (-20,17) -- (-40,17);
\draw[linkedge] (0,0) -- (-20,-17);
\draw[linkedge] (-20,-17) -- (-40,-17);
\draw[linkedge] (32,0) -- (52,17);
\draw[linkedge] (32,0) -- (52,-17);
\draw[linkedge] (52,-17) -- (72,-17);
\node[mainv] at (0,0) {5};
\node[mainv] at (32,0) {6};
\node[mv] at (-20,17) {2};
\node[mv] at (-40,17) {1};
\node[mv] at (-20,-17) {2};
\node[mv] at (-40,-17) {1};
\node[mv] at (52,17) {3};
\node[mv] at (52,-17) {4};
\node[mv] at (72,-17) {2};
\end{tikzpicture}}} & \makebox[145pt][c]{\gcell{(3-1c)}{%
\begin{tikzpicture}[x=1pt,y=1pt]
\path (0,-25) rectangle (0,25);
\draw[selected] (0,0) -- (32,0);
\draw[linkedge] (0,0) -- (-20,17);
\draw[linkedge] (0,0) -- (-20,-17);
\draw[linkedge] (-20,-17) -- (-40,-17);
\draw[linkedge] (32,0) -- (52,17);
\draw[linkedge] (32,0) -- (52,-17);
\draw[linkedge] (52,-17) -- (72,-17);
\node[mainv] at (0,0) {5};
\node[mainv] at (32,0) {6};
\node[mv] at (-20,17) {1};
\node[mv] at (-20,-17) {3};
\node[mv] at (-40,-17) {1};
\node[mv] at (52,17) {3};
\node[mv] at (52,-17) {4};
\node[mv] at (72,-17) {2};
\end{tikzpicture}}}
\end{tabular*}
\caption{\small The original fibers at $q=1/30$, redrawn from
\cite[Theorems~1.4 and~3.7]{LiuTan}. Here and in the remaining
figures the numbers are \emph{multiplicities}. Filled circles mark
the two principal components and the heavy edge represents the
cut. The first two reduce to \gref{fig:unpaired}{B_{00}}.
The third fails the Weierstrass condition.}\label{fig:sep}
\end{figure}
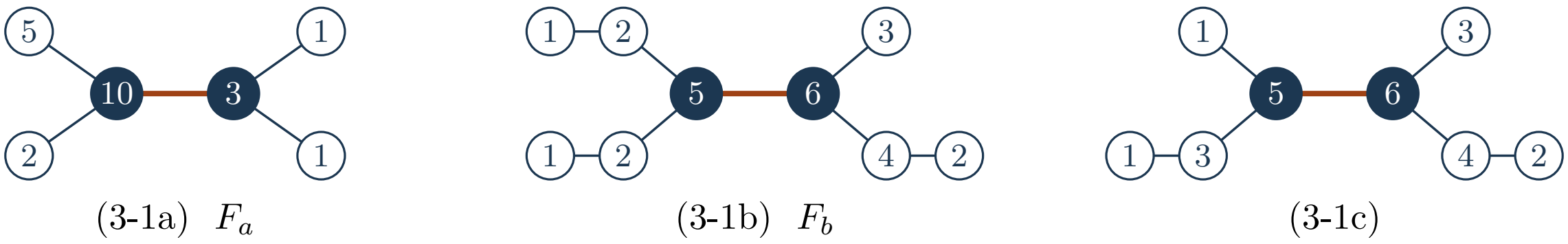

In Figure~\ref{fig:sep}, (3-1c) attaches at a point of valency
$1/5$ in $1/5+1/5+3/5$, which is not Weierstrass
\cite[Remark~5.12]{Ash26}. Thus $q=1/30$ leaves only $F_a,F_b$.
Their local numbers in Table~\ref{tab:local} agree with
\cite[proof of Theorem~1.5]{LiuTan}.

\begin{proposition}\label{thm:hyper-delta}
For a non-isotrivial hyperelliptic fibration of genus three, \(\delta\ge 1/12\).
\end{proposition}

\begin{proof}
Suppose $0<\delta<1/12$.
By~\eqref{eq:general-local}, all nodes are separating. The list in
Table~\ref{tab:local} allows at most two positive contributions and gives
\[
\delta\in\left\{\frac1{30},\frac1{24},\frac1{20},\frac1{15},\frac3{40}\right\},
\quad \lambda=\frac{2\delta}{7}.
\]
In particular every fiber of the stable family is of compact type, so the modular forms used
below give regular sections on a stable cover.

All the weights below are even. For each fixed $q$ in the first
eight rows of Table~\ref{tab:local}, the two values of $\chi_{F_p}$
differ by $1/2$ modulo $\Z$. They therefore give the same residue
in~\eqref{eq:character}.

\emph{Case 1. $\delta=1/30$ or $1/15$.}
Each cut curve of type $1$ has $q=1/30$ or $1/15$. In both cases
Table~\ref{tab:local} gives $v_p(\Phi)\equiv-4kq\pmod{\Z}$.
Summing the congruences over these fibers gives a lower bound
$\{-4k\delta\}$ for the total normalized vanishing. This works for either partition of $1/15$.
\[
\begin{array}{c|rrrrrr}
 \delta &\alpha_4&\alpha_6&\alpha_{12}&\beta_{16}&\gamma_{20}&\gamma_{24}\\\hline
 1/30&7/15&1/5&2/5&13/15&1/3&4/5\\
 1/15&14/15&2/5&4/5&11/15&2/3&3/5
\end{array}
\]
Each entry exceeds \(k\lambda\) for its weight \(k\), so all six forms vanish
identically by Lemma~\ref{lem:forced}. For \(\delta_{30}\), the character gives
integral normalized vanishing. Lemma~\ref{lem:separating-vanishing} makes this
vanishing positive, hence at least \(1>30\lambda\). Thus \(\delta_{30}\)
also vanishes identically. By \eqref{eq:octavic-modular-forms},
\begin{equation}\label{eq:rigid-zero-I}
I_2=I_3=I_4=I_6=I_8=I_9=I_{10}=0
\end{equation}
on every smooth fiber. The triangular formulas of \cite[Theorem~4.1]{LG}
give the same vanishings for the $J_i$ (the coefficient of $J_5^2$
in $I_{10}$ is zero). Since $D$ has degree $14$, it is now a multiple
of $J_7^2$, so $J_7\ne0$. Lemma~\ref{lem:octavic-obstruction} forces
$J_5=0$. Thus every smooth fiber is $W_7$ by \cite[Lemma~3.7]{LR},
contrary to non-isotriviality.

\emph{Case 2.} If \(\delta=1/24,1/20\), or \(3/40\), then the reduced
denominator of \(\lambda\) is divisible by \(7\). By
Lemma~\ref{lem:seven-denominator}, the section \(\beta_{14}\) is nonzero
at the smooth reduction $W_7$ of a fiber with periodic monodromy.
This fiber is distinct from every fiber with a cut curve of type $1$.
The normalized degree of $\beta_{14}$ is \(14\lambda=4\delta\).
The table gives lower bounds for the vanishing at the points with $\delta_1(F_p)>0$.
\[
\begin{array}{c|ccc}
\delta & 1/24 & 1/20 & 3/40\\\hline
\text{Values of }|c(\phi_{F_p},\gamma)|&1/24&1/20&1/30,\ 1/24\\
\text{Total zero order at least}&2/3&7/10&4/5\\
14\lambda&1/6&1/5&3/10
\end{array}
\]
The total in the third row is the sum of the fractional parts of $-14\chi_{F_p}$ over the
points with $\delta_1(F_p)>0$. Lemma~\ref{lem:forced} gives
\(\beta_{14}\equiv0\), contradicting its value at \(W_7\).
\end{proof}

\subsection{Fibers with nonseparating nodes}

Assume $\delta_1=0$. For fibers with only $\xi_0$ nodes we use
the divisibility in~\eqref{eq:cubing-order}. At a $\xi_1$ pair
we use~\eqref{eq:kausz} to control the poles of $S_i$.

\begin{lemma}\label{lem:small-pure-local}
Suppose the stable fiber at \(p\) has only \(\xi_0\) nodes and
\(0<\xi_0(F_p)<3/5\). Then it has one node, and its octavic has one of the
following forms.
\[
\begin{array}{c|cl}
n&\xi_0(F_p)&\text{Octavic of the stable fiber}\\\hline
3&1/3&F_3=X^2(X^6+AX^3Z^3+BZ^6)\\
5&1/5,\ 2/5&N_5=X^2Z(X^5+Z^5)\\
6&1/3&F_6=X^2(X^6+BZ^6).
\end{array}
\]
Here \(n\) is the order of the periodic map induced by $g$ on the rational quotient.
The stable graph is \gref{fig:unpaired}{U_1}, giving graph (A)
of \cite[Lemma~3.6]{LiuTan} with $(g(B_v),\rho(v))=(2,1)$.
For the unique cut curve $\gamma$ we have
$\xi_0(F_p)=|c(\phi_{F_p},\gamma)|$.
\end{lemma}

\begin{proof}
In \gref{fig:unpaired}{U_4}, graph (L), the four edges contribute
at least $4/6$ by \cite[Remark~3.12]{LiuTan}. Three loops contribute
at least $3/5$ by \cite[Lemma~3.9]{LiuTan}. When there are two loops,
the two double roots on the rational quotient are either fixed or
interchanged. In the latter case the quotient action has order
two, so its square acts upstairs by the identity or the involution,
giving integral orbit contribution. In the former case the two
smoothing characters are inverse, so the sum is again integral.

Thus the graph is \gref{fig:unpaired}{U_1}. Put the double root
at zero and write the quotient action as $x\mapsto\alpha x$ of
order $n$. The projection is unramified at the two points of the
normalization over zero. In their common coordinate $x$ the
smoothing multiplier is $\alpha^2$, even if the branches are
interchanged. This also shows that the two characters above are inverses of each other.
Since $\exp(2\pi i \xi_0(F_p))=\alpha^2$, we have $n>2$.
Of the six simple roots, either five or six lie in free orbits,
according as infinity is a root or not. Thus $n=5,3,6$.
Writing out the orbits gives the stated octavics and contributions.
The kernel on the quotient has order at most two, so $e=n$ or $2n$.

\begin{figure}[H]\centering
\pdfbookmark[2]{Loop, contribution 1/5}{graphloop}
\begin{tabular*}{\linewidth}{@{\extracolsep{\fill}}ccc@{}}
\makebox[145pt][c]{\gcell{(3-0-0a)}{%
\begin{tikzpicture}[x=1pt,y=1pt]
\path (0,-25) rectangle (0,25);
\draw[linkedge] (0,0) -- (23,0);
\draw[linkedge] (23,0) -- (46,0);
\draw[selected] (46,0) -- (73,17);
\draw[selected] (46,0) -- (73,-17);
\draw[selected] (73,17) -- (73,-17);
\node[mv] at (0,0) {1};
\node[mv] at (23,0) {3};
\node[mainv] at (46,0) {5};
\node[mv] at (73,17) {4};
\node[mv] at (73,-17) {3};
\end{tikzpicture}}} & \makebox[145pt][c]{\gcell{(3-0-0b)}{%
\begin{tikzpicture}[x=1pt,y=1pt]
\path (0,-25) rectangle (0,25);
\draw[linkedge] (0,0) -- (30,0);
\draw[selected] (30,0) .. controls (39.88,14) and (58.12,14) .. (68,0);
\draw[selected] (30,0) .. controls (39.88,-14) and (58.12,-14) .. (68,0);
\node[mv] at (0,0) {1};
\node[mainv] at (30,0) {5};
\node[mv] at (68,0) {2};
\end{tikzpicture}}} & \makebox[145pt][c]{\gcell{(3-0-0c)}{%
\begin{tikzpicture}[x=1pt,y=1pt]
\path (0,-25) rectangle (0,25);
\draw[selected] (0,0) -- (32,0);
\draw[linkedge] (0,0) -- (-21,17);
\draw[linkedge] (0,0) -- (-21,-17);
\draw[linkedge] (32,0) -- (53,17);
\draw[linkedge] (32,0) -- (53,-17);
\draw[linkedge] (53,-17) -- (74,-17);
\draw[linkedge] (74,-17) -- (95,-17);
\node[mainv] at (0,0) {2};
\node[mainv] at (32,0) {10};
\node[mv] at (-21,17) {1};
\node[mv] at (-21,-17) {1};
\node[mv] at (53,17) {5};
\node[mv] at (53,-17) {3};
\node[mv] at (74,-17) {2};
\node[mv] at (95,-17) {1};
\end{tikzpicture}}}
\end{tabular*}
\caption{\small The three original fibers of \cite[Lemma~3.9]{LiuTan}
at $|c(\phi_F,\gamma)|=1/5$. The heavy path represents the cut. Its two ends
lie on the same principal component in the first two graphs.
The fork in (3-0-0c) records the interchange of branches.
In (3-0-0a) the marked valencies $4/5,3/5$ in $4/5+3/5+3/5$ differ, excluding this graph.}\label{fig:loop}
\end{figure}
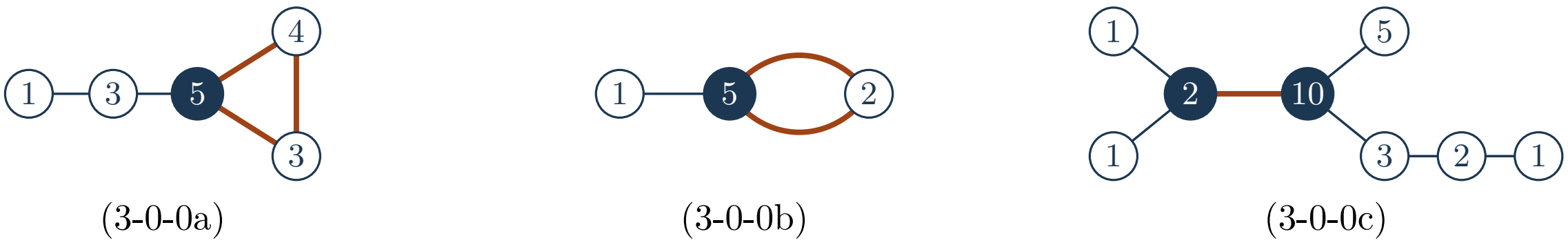

At $\xi_0(F_p)=1/5$ the amphidrome case is (3-0-0c) in
Figure~\ref{fig:loop}. Otherwise the two marked valencies of order
five coincide by \cite[(5.5)]{Ash26}, leaving only (3-0-0b).
\end{proof}

\begin{lemma}\label{lem:hyp-no-separating}
For a non-isotrivial hyperelliptic fibration of genus three with $\delta_1=0$,
we have $\lambda>1/42$ and $\kappa>19/120$.
\end{lemma}

\begin{proof}
\emph{Case 1. Only $\xi_0$ nodes occur.} Suppose that \(\xi_0<3/5\), so
\(\lambda=3\xi_0/28<1/14\). By~\eqref{eq:anchor-bound}, \(J_2=J_3=0\)
identically. Since $\delta=\xi_0>0$, some $\xi_0(F_p)>0$,
and Lemma~\ref{lem:small-pure-local} applies to every such point.

For \(F_3\) the transvectants in~\eqref{eq:shioda} give
\[
J_3(F_3)=\frac{9B(A^2+14B)}{5488},\quad
J_4(F_3)=J_5(F_3)=J_7(F_3)=0 .
\]
For order six we have \(A=0\) and \(B\ne0\), contrary to \(J_3=0\).
For order three, write $w=y/x$. The action on the normalization is
\((x,w)\mapsto(\alpha x,\varepsilon w)\), with \(\alpha^3=1\) and
\(\varepsilon=\pm1\). The dualizing basis \(x^{j-1}dx/w\), \(0\le j\le2\),
has determinant character \(\varepsilon\alpha^3=\varepsilon\).
Thus $2\chi_{F_p}\in\Z$ as in Table~\ref{tab:local}, so the normalized
orders of $S_4,S_5,S_7$ are integral whenever they are nonzero. Each vanishes at the point,
and a positive integral normalized zero order exceeds \(2i\lambda<1\)
for \(i=4,5,7\). Lemma~\ref{lem:forced} gives \(J_4=J_5=J_7=0\).
Only \(J_6\) can remain among \(J_2,\ldots,J_7\), which would make
the family isotrivial by the finiteness of the octavic coordinates.

It remains to consider $N_5$. On its normalization put $w=y/x$.
The basis $x^{j-1}dx/w$ for $0\le j\le2$ has determinant character
\(\varepsilon\alpha^3\), where \(\alpha^5=1\) and
\(\alpha^2=\exp(2\pi i \xi_0(F_p))\). Thus $2\chi_{F_p}\equiv 3\xi_0(F_p)\pmod{\Z}$
whether or not the curve is amphidrome. By~\eqref{eq:character}
and~\eqref{eq:cubing-order}, a nonzero \(S_i\) vanishes to order \(\nu_i\)
on the cover of degree $e$, with
\[
\nu_i/e\equiv-3i\xi_0(F_p)\pmod{\Z},\quad
3\mid\nu_i,\quad e\in\{5,10\}.
\]
Writing $\nu_i=3u_i$, we may divide the congruence by three
modulo $e$ since $3\nmid e$. Thus $u_i/e\equiv-i\xi_0(F_p)\pmod{\Z}$.
Multiplying the least nonnegative residues by three gives the following
lower bounds for $\nu_i/e$.
\[
\begin{array}{c|ccc|cc}
 \xi_0(F_p)&i=4&i=6&i=7&i=8&i=9\\ \hline
 1/5&3/5&12/5&9/5&6/5&3/5\\
 2/5&6/5&9/5&3/5&12/5&6/5
\end{array}
\]
In both cases the first two values exceed \(8\lambda,12\lambda\), respectively,
so \(J_4=J_6=0\). A point with \(\xi_0(F_p)=1/5\) would also give \(J_7=0\),
leaving only $J_5$ among the six coordinates. Hence every point with $\xi_0(F_p)>0$
has $\xi_0(F_p)=2/5$, and there is only one. Now $\lambda=3/70$.
For \(i=8,9\) at this point the least values are \(12/5,6/5\),
which exceed \(16\lambda,18\lambda\), so \(J_8=J_9=0\).

At \(N_5\), direct transvection gives
\begin{equation}\label{eq:N5-values}
J_5=\frac{25}{87808},\quad
J_{10}=\frac{1875}{246727835648},\quad
J_{10}/J_5^2=\frac3{32}.
\end{equation}
Since $J_5$ is nonzero at $N_5$, Lemma~\ref{lem:octavic-obstruction}
gives $J_7=0$ on the generic fiber. Only $J_5$ remains among
$J_2,\ldots,J_7$, contradicting non-isotriviality.
Therefore $\xi_0\ge3/5$. By \eqref{eq:hyp-relations}, we have
$\lambda\ge9/140>1/42$ and $\kappa\ge6/35>19/120$.

\emph{Case 2. At least one $\xi_1$ pair occurs.} Since $\delta_1=0$, the possible graphs are the first six in
Figure~\ref{fig:paired}. In particular the quartics on either
side of the pair have only simple and double roots.

At a \(\xi_1\) pair with equations \(uv=s^m\) at both nodes use the local model
\[
y^2=F_s(x)=\prod_{i=1}^{4}(x-s^m A_i(s))
                 \prod_{j=1}^{4}(x-B_j(s)),\quad B_j(0)\ne0,
\]
after a cover ordering the branch points if necessary.
The six differences within the first group each contribute $m$
before any further collisions on that side. A double root on either
side contributes twice the order of the corresponding difference
in the coordinate on that component, exactly its $\xi_0$ contribution
by~\eqref{eq:split-depth}. All cross differences are units. Hence
\[
 \ord_zD=2\binom42 m+\xi_0(z),\quad
 28\ord_z\Omega=3\xi_0(z)+8m-3\ord_zD=-28m
\]
by~\eqref{eq:kausz}. This also covers a square quartic on either side.
Thus $S_i$ is regular in $M^{2i}$ for
$M=L(\sum_z m_z[z])$, where the sum runs over the $\xi_1$ pairs
and $m_z$ is the exponent at either node. At the other points use
\eqref{eq:cubing-order}.
Write \(\mu=\deg M/d=\lambda+\xi_1\),
where \(d\) is the cover degree. At a point with such a pair the
outer octavic is \(X^4Q_4(X,Z)\) with \(q_0=Q_4(0,1)\ne0\).
Using~\eqref{eq:transvectant} gives
\[
J_2=\frac{q_0^2}{70},\quad
J_3=\frac{9q_0^3}{34300},\quad
J_3^2/J_2^3=\frac{81}{3430}.
\]
Suppose that \(\mu<3/14\). By Lemma~\ref{lem:quotient},
\(\deg(J_3^2/J_2^3)\le4\mu<1\), so \(J_3^2/J_2^3\)
is the nonzero constant \(q=81/3430\). Put \(A=J_3/J_2\)
and \(T=S_3/S_2=A^3\Omega^2\). As \(T^2=q^3 S_2\),
\(T\) is regular in \(M^2\). For each \(2\le j\le7\) with
\(J_j\not\equiv0\), the absolute invariant \(R_j=J_j/A^j\)
satisfies \(R_j^3=S_j/T^j\) on the stable cover.
Again by Lemma~\ref{lem:quotient}, \(\deg R_j\le2j\mu/3<1\).
Constancy of these coordinates makes the family isotrivial.
Hence \(\lambda+\xi_1\ge3/14\), which gives \(\xi_0+12\xi_1\ge2\).
Consequently $\lambda=(\xi_0+12\xi_1)/42+\xi_0/12\ge1/21$ and
$\kappa=5(\xi_0+12\xi_1)/42+\xi_0/6\ge5/21$.
\end{proof}

\subsection{The Hodge and canonical degrees}

\begin{proof}[Proof of the Hodge bound in Theorem~\ref{thm:main-hyp}]
By Lemma~\ref{lem:hyp-no-separating}, we may assume $\delta_1>0$. If $\xi_0=\xi_1=0$, then
\(\lambda=2\delta_1/7=2\delta/7\ge1/42\) by Proposition~\ref{thm:hyper-delta}.
If \(\delta_1>0\) and \(\xi_0+2\xi_1>0\), then~\eqref{eq:general-local} gives
\[
28\lambda\ge3(\xi_0+2\xi_1)+8\delta_1\ge\frac{3}{6}+\frac{8}{30}=\frac{23}{30},
\]
so \(\lambda>1/42\).
\end{proof}

For the canonical bound the only remaining mixed configuration
is excluded by comparing $J_{10}/J_5^2$ at two stable fibers.

\begin{proof}[Proof of the canonical bound in Theorem~\ref{thm:main-hyp}]
Suppose that $\kappa<19/120$. Lemma~\ref{lem:hyp-no-separating} gives $\delta_1>0$.
If \(\xi_0=\xi_1=0\), then \(\kappa=17\delta/7\ge17/84\). If \(\xi_1,\delta_1>0\),
the common node contribution of a $\xi_1$ pair is at least $1/12$
by \cite[Theorem~3.10]{LiuTan}. Hence $\xi_1\ge1/12$, and since $\delta_1\ge1/30$ we obtain
\(7\kappa\ge10/12+17/30=7/5\). Thus \(\xi_1=0\) and \(\xi_0,\delta_1>0\).
We have $\delta_1<133/(120\cdot17)<1/12$ and
$\xi_0<(133/120-17/30)/2=13/48<1/3$.
By Lemma~\ref{lem:thin-sep}, no fiber with a separating node
contributes to $\xi_0$. Thus Lemma~\ref{lem:small-pure-local} forces
a single $N_5$ fiber with $\xi_0=1/5$, and
$\delta_1<(133/120-2/5)/17=1/24$.
By Table~\ref{tab:local}, exactly one fiber has a
cut curve of type $1$, with $\delta_1=1/30$. The only fibers with nonperiodic monodromy are therefore
$F_a$ or $F_b$ in Figure~\ref{fig:sep} and (3-0-0b) or (3-0-0c)
in Figure~\ref{fig:loop}.

On a stable cover let $D_{\rm sep}=\sum_z m_z[z]$ record the
exponents in the local equations $uv=s^{m_z}$ at the separating nodes. Put
\[
 M=L(D_{\rm sep}),\quad \frac{\deg M}{d}=\lambda+\delta_1
 =\frac{13}{420}+\frac1{30}=\frac9{140}.
\]

The two stable graphs are \gref{fig:unpaired}{B_{00}} and
\gref{fig:unpaired}{U_1}. At the separating node Lemma~\ref{lem:separating-vanishing} gives
regularity of $S_i$ in $M^{2i}$. At all other stable fibers this follows
from the polynomial frame of Section~\ref{sec:invariants}.

Let \(R=J_{10}/J_5^2\). In the separating polynomial chart the component
\(D_{10}\) of genus two, with its Weierstrass attachment, gives
the central octavic \(T_5=Z^3(X^5+Z^5)\) after a coordinate change
placing the triple root at infinity. At \(T_5\), the transvectants give
\(J_5=25/614656\) and \(J_{10}=0\). By~\eqref{eq:N5-values}, \(R\)
has value \(3/32\) at \(N_5\) and value \(0\) at \(T_5\). However,
on the stable cover \(R^3=S_{10}/S_5^2\), and
Lemma~\ref{lem:quotient} gives
\[
1\le\deg R\le\frac{20}{3}\frac9{140}=\frac37.
\]
This contradiction proves the bound.
\end{proof}

\section{Dual graphs and the hyperelliptic divisor}\label{sec:local}
In this section and Section~\ref{sec:sections} the general fiber
is a smooth plane quartic. Its stable limits may be hyperelliptic.
Let $h$ be the modular degree of the reduced hyperelliptic divisor
$\HH_3$ on the stack $\M_3$. Its local contribution $h(F_p)$ is the
intersection multiplicity on a local stable cover divided by the
cover degree. The divisor class formula
\cite[Theorem~1.2 and (27)--(28)]{ChenLuTan} gives
\begin{equation}\label{eq:nonhyp-relations}
 9\lambda=\delta_0+3\delta_1+h,\quad
 3\kappa=\delta_0+9\delta_1+4h .
\end{equation}
Here $\delta_0$ counts nonseparating nodes and $\delta_1$ separating
nodes, with the normalization of~\eqref{eq:twist}.
A single separating node with $h=0$ would give
$\kappa=9\lambda=3\delta_1$. This explains the target $1/20$
in our construction.

If both types of cut occur anywhere in the family,
\eqref{eq:general-local} and~\eqref{eq:nonhyp-relations} already give
strict inequalities in~\eqref{eq:main}. Thus we consider trees and
graphs without bridges separately. We reuse the underlying graphs
of Figures~\ref{fig:unpaired} and~\ref{fig:paired}, ignoring the edge
colors. The graph alone does not determine hyperellipticity. For
instance, in $B_{00}$ the attaching point on the curve of genus two
distinguishes the two cases.
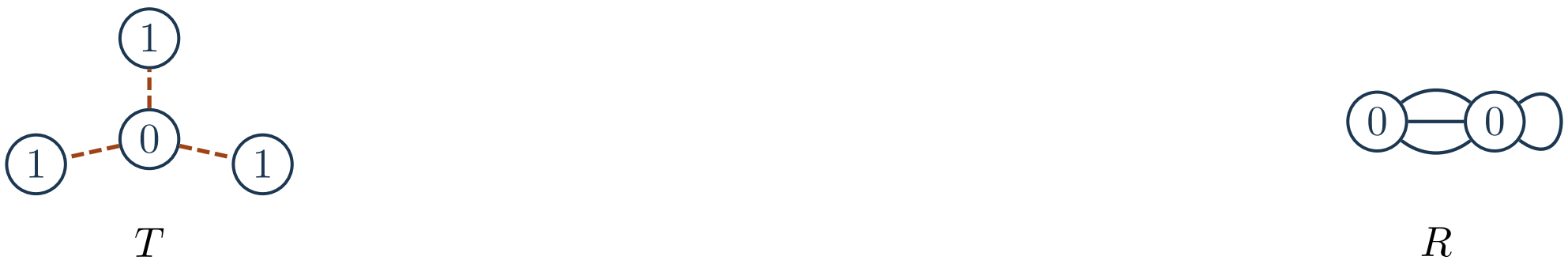
\begin{figure}[H]\centering
\begin{tabular*}{.84\linewidth}{@{\extracolsep{\fill}}cc@{}}
\gcell{$T$}{\begin{tikzpicture}[x=1pt,y=1pt]
\path (-41,-20) rectangle (41,27);
\node[gv] (n0) at (0,-4) {0};
\node[gv] (n1) at (-27,-10) {1};
\node[gv] (n2) at (27,-10) {1};
\node[gv] (n3) at (0,20) {1};
\draw[bridge] (n0) to[bend left=0] (n1);
\draw[bridge] (n0) to[bend left=0] (n2);
\draw[bridge] (n0) to[bend left=0] (n3);\end{tikzpicture}} & \gcell{$R$}{\begin{tikzpicture}[x=1pt,y=1pt]
\path (-41,-20) rectangle (41,27);
\node[gv] (n0) at (-14,0) {0};
\node[gv] (n1) at (14,0) {0};
\draw[single] (n0) to[bend left=38] (n1);
\draw[single] (n0) to[bend left=-38] (n1);
\draw[single] (n0) to[bend left=0] (n1);
\draw[single] (n1) to[out=37,in=-37,looseness=4.8] (n1);\end{tikzpicture}}
\end{tabular*}
\caption{Two further graphs. In $T$ a rational component carries
three elliptic tails. In $R$ a loop lies on one of the two rational
components meeting in three points.}\label{fig:types}
\end{figure}
\subsection{Separating cut curves}
Fix $F=F_p$ and use the local cover $t=s^e$ of Section~\ref{sec:local-twists}.
If $Y\in\HH_3$, then $eh(F)$ is a positive integer.
\begin{lemma}\label{lem:nh-separating}
Suppose all the nodes of the stable fiber of $F$ are separating.
If there are at least two nodes, then $\delta_1(F)\ge 1/12$.
If there is one node, it joins a curve of genus two to an elliptic curve and
\begin{equation}\label{eq:nh-sep-orders}
e\in\{1,2,3,4,5,6,8,10,12,15,20,24,30\}.
\end{equation}
For $e=24$ we have $h(F)\ge 1/8$. For $e=30$, if the attaching point on the component of genus two is a
Weierstrass point, then $h(F)\ge1/10$. Otherwise $h(F)=0$ and the
actions on the two components have orders $5$ and $6$.
\end{lemma}

\begin{proof}
The trees with at least two edges are \gref{fig:unpaired}{C_{000}} and
\gref{fig:types}{T} in Figures~\ref{fig:unpaired} and~\ref{fig:types}, respectively.
An action fixing the components
has order dividing $12$, the least common multiple of the possible
orders $1,2,3,4,6$ of an elliptic automorphism fixing a point. The
central rational component in the second graph has three marked
points, so a componentwise action there is trivial. An action permuting
the elliptic components by a transposition has order at most $24$.
If the generator permutes the three components cyclically, its cube restricts to conjugate pointed
elliptic automorphisms, so its order is at most $18$. Hence at least two
nodes give $\delta_1(F)\ge 2/24$.

For \gref{fig:unpaired}{B_{00}} the genera are two and one. The possible orders
on the side of genus two are \cite[Lemma~1.4]{AI02}
\begin{equation}\label{eq:genus-two-orders}
 \{1,2,3,4,5,6,8,10\}.
\end{equation}
Taking least common multiples with the elliptic orders gives
\eqref{eq:nh-sep-orders}.

The stable fiber lies on $\HH_3$ precisely when the attaching point on
the component of genus two is a Weierstrass point. In that case the
involution acts as the hyperelliptic involution on that component
and as the pointed elliptic involution on the other. On the deformations keeping the node, the involution acts by
$-1$ on the direction that moves this attaching point away from
the Weierstrass point. It acts trivially on the remaining directions,
since the involutions extend to the deformations of the underlying
curve of genus two and of the pointed elliptic curve. It also acts
trivially on the line parametrizing smoothings of the node, since both branch characters
are $-1$. The local fixed locus of this involution is the hyperelliptic
divisor. Indeed, the involution extends over its fixed locus and on
smooth deformations the quotient has genus zero. Conversely, the
hyperelliptic involution of a smooth deformation extends at the limit
and must restrict to these component involutions. Thus the divisor is
smooth on the local deformation space and its transverse equation
has the character of the tangent at the attaching point on the component of genus two. If
that character has order $d$, the positive order in $s$ of its
pullback is a multiple of $e/d$. Thus $h(F)\ge 1/d$.

At order $24$ the action on the component of genus two has order $8$. It is represented
on $y^2=x^5-x$ by $(x,y)\mapsto(ix,\zeta_8 y)$, up to replacing the
generator. Its only fixed points are the Weierstrass points over $0$
and $\infty$, and both tangent characters have order $8$. At order
$30$, the restriction to the component of genus two has order $5$ or $10$. A fixed
Weierstrass point has tangent character of order $5$ or $10$. A fixed point
that is not a Weierstrass point occurs only for the action of order five on
$y^2=x^5-1$ given by $x\mapsto\zeta_5x$, $y\mapsto y$. In that case,
the elliptic restriction must have order $6$.
\end{proof}

\subsection{Nonseparating cut curves}
\begin{lemma}\label{lem:nh-nonsep}
Suppose the stable fiber of $F$ is singular and $\delta_1(F)=0$.
If it has at least two nodes, then
\[
\frac{\delta_0(F)}3+\frac{4h(F)}3\ge\frac16.
\]
If it has one node, its normalization has genus two and $e\le10$.
If moreover $h(F)=0$ and $\delta_0(F)<1/2$, then $e=5$ and
$\delta_0(F)\in\{1/5,2/5\}$. The stable fiber is obtained from
$y^2=x^5+1$ by identifying the point at infinity with one of the
two points over $0$.
\end{lemma}

\begin{proof}
The dual graph has no bridges. First suppose that it has no loops.
The graph with two edges is \gref{fig:paired}{P_{00}}, graph (E) of \cite{LiuTan}.
On each component the involution $x\mapsto p+q-x$ interchanges
its two attachments $p,q$. Together they interchange the two nodes.
The quotient is a pair of rational curves meeting in one node, and
the node is unramified in the admissible double cover. Smoothing this
cover shows that the stable fiber lies on $\HH_3$. A cyclic action preserving
the components has order at most $12$, since an elliptic action
preserving a set of two points is either a translation of order at most
two or has order in $\{1,2,3,4,6\}$. If the generator exchanges the
components, its square fixes the attachments on either component
individually. Its order on that component is at most four, since an
elliptic automorphism of order six has only one fixed point. Thus $e\le12$
in either case. By \eqref{eq:general-local} and $h(F)\ge1/e$,
\[
\frac{\delta_0(F)}3+\frac{4h(F)}3\ge \frac{1}{18}+\frac{1}{9}=\frac16.
\]
Every other graph without loops has at least three edges. By the
local estimate in Section~\ref{sec:local-twists}, each contributes
at least $1/6$, so $\delta_0(F)\ge1/2$.

Suppose next that the graph has at least one loop and at least two
edges in total. The following table lists the possibilities allowed by
\eqref{eq:graph-genus} and the corresponding bounds on the pseudoperiod.
\[
\begin{array}{c|cccccc}
\Gamma&\gref{fig:unpaired}{U_2}&\gref{fig:unpaired}{U_3}&\gref{fig:paired}{P_{11}}&\gref{fig:paired}{P_{01}}&\gref{fig:types}{R}&\gref{fig:paired}{P_{12}}\\\hline
\#\mathcal C&2&3&4&3&4&5\\
\text{upper bound for }e&4&6&4&6&3&4
\end{array}
\]
To obtain the list, remove the loops from the graph. If the remaining
first Betti number is zero, the graph has one vertex. If it is one,
the remaining graph is a cycle. Every rational vertex on the cycle
must carry a loop, and there are at most two vertices. If the Betti
number is two, there is one loop and all components are rational.
For $v$ vertices there are $v+1$ edges apart from the loop. Counting
their ends gives $2(v+1)\ge 2+3(v-1)$, since the looped vertex has
at least two ends from these edges. Thus $v$ is two or three, and the
valences give the last two rows.

For \gref{fig:unpaired}{U_2} the action preserves four points partitioned into
two pairs. A translation has order dividing four. If an
action has finite order divisible by three, its subgroup of order three fixes
all four points, since the permutations preserving the partition have
order a power of two. An elliptic automorphism of order three has at most
three fixed points, by the formula of Riemann and Hurwitz. Thus the order is at most four.
For \gref{fig:unpaired}{U_3} the action preserves six points of a rational
component, so any nontrivial action has a free orbit of size at most
six. For \gref{fig:paired}{P_{11}} the action fixing the two components preserves
two distinguished pairs on each. Its order is at most two, since any
permutation of order four on four points has a single orbit. Exchanging
the components gives the bound four. For \gref{fig:paired}{P_{01}} the rational
action has order at most two for the same reason. The elliptic order
is in $\{1,2,3,4,6\}$, so the combined order is at most six. For \gref{fig:types}{R} the action on the
looped component preserves a pair and a triple and has order at most
three. The action on the other component is determined by its action
on the three shared attachments. For \gref{fig:paired}{P_{12}} the looped component
is fixed and its two pairs of marked points give order at most two.
The kernel of its action on that component fixes the other two
components and can at most exchange their two shared nodes. Thus
the whole cyclic action has order at most four. In each case, the
node count divided by the upper bound for $e$ is at least $1/2$.

Finally suppose there is a single loop, with preimages $p,q$ on the
normalization $D$ of genus two. The bound $e\le10$ follows from
\eqref{eq:genus-two-orders}. The stable fiber is
hyperelliptic if and only if $p,q$ are hyperelliptically conjugate.
Indeed, the conjugate pair can be joined by a rational bridge in an
admissible double cover, which contracts to the node. Conversely,
the hyperelliptic involution on the normalization must exchange
the two branches, since the quotient of the stable limit has arithmetic
genus zero.

Assume $p,q$ are not conjugate. If the action preserves each branch, the
smoothing character is the product of the two tangent characters.
If the generator exchanges the branches, this product is the tangent
character of its square at either point. Hence it suffices to
check the invariant pairs for the orders in \eqref{eq:genus-two-orders}.
\begin{itemize}
\item For orders one and two the smoothing character is trivial. In
order two the tangent characters are both $-1$ at individually
fixed points, and the square acts trivially when the points are
exchanged.
\item For order three, the model is $y^2=x^6+a x^3+1$ with a
rotation of $x$. A nonconjugate invariant pair has one point over
each of $0$ and $\infty$, with inverse tangent characters.
\item For order four, use $y^2=x(x^4+a x^2+1)$ and
$(x,y)\mapsto(-x,iy)$. The two fixed points have inverse tangent
characters. For an exchanged pair, the smoothing character has
order at most two. In order eight, the model from the proof of
Lemma~\ref{lem:nh-separating} has one invariant pair, consisting
of the fixed Weierstrass points with tangent characters
$\zeta_8,\zeta_8^3$. Their product is $-1$.
\item For order six, the reduced order is three or six. In the
former case the rotation of order three of the model above is combined
with the involution $y\mapsto-y$. In the latter case the model is
$y^2=x^6+1$. In both models all invariant pairs are fibers of the
hyperelliptic projection. In order ten, the model is $y^2=x^5+1$
with $(x,y)\mapsto(\zeta_5x,-y)$, and the only invariant pair is
the fiber over $0$.
\item For order five, the model $y^2=x^5+1$ with $(x,y)\mapsto
(\zeta_5x,y)$ has three fixed points. The pair must consist of the
point over $\infty$ and one point over $0$. The two choices give
isomorphic nodal curves, since the involution interchanges the
points over $0$.
\end{itemize}
For orders other than five that admit such a pair, the smoothing
character has order at most two, so $|c(\phi_F,\gamma)|\ge1/2$
by~\eqref{eq:twist}. At order five the only positive contributions
below $1/2$ are $1/5$ and $2/5$.
\end{proof}

\subsection{Smooth reduction and periodic monodromy}
\begin{lemma}\label{lem:nh-smooth-local}
Suppose the stable fiber is smooth and $h(F)>0$. Then $h(F)\ge1/14$.
If $h(F)<1/6$, the pair $(e,eh(F))$ is either $(7,1)$ or $(14,1)$.
In these two cases the Hodge determinant exponent for the generator
over $s\mapsto\zeta_e s$ is $3$ modulo $e$.
\end{lemma}

\begin{proof}
An action of reduced order $n>1$ preserves the eight branch points
on the rational quotient. Writing $8=an+b$ with $a\ge1$ and
$0\le b\le2$ gives $n\in\{2,3,4,6,7,8\}$. The lift in the equation
$y^2=x^\epsilon P(x^n)$ scales $y$ by a square root of
$\zeta_n^\epsilon$. This gives
\begin{equation}\label{eq:nh-smooth-orders}
e\in\{1,2,3,4,6,7,8,12,14\}.
\end{equation}
In particular, $h(F)\ge1/14$.

On a smooth hyperelliptic curve of genus three, the conormal line of
the hyperelliptic divisor is the $(-1)$ eigenspace of
$H^0(C,\omega_C^{\otimes2})$, spanned by $(dx)^2/y$. This follows
from the eigenspace decomposition of the cotangent space and the
identification of hyperelliptic deformations with the fixed locus
of the involution. For $e=8$ the model is $y^2=x^8-1$ and a
generator scales $x$ by a primitive eighth root and $y$ by $1$
or $-1$. The conormal character has order four. For $e=12$ the
model is $y^2=x(x^6-1)$, with a generator
$(x,y)\mapsto(\zeta_6 x,\zeta_{12}y)$ up to a primitive power. The
conormal character is $\zeta_{12}^3$, again of order four. These
orders give $h(F)\ge1/4$. At $e\le6$ the bound $1/e$ suffices.

At $e=7$ or $14$ the model is $y^2=x^7+1$. If the generator
scales $x,y$ by $\alpha,\beta$ with $\alpha^7=\beta^2=1$, then
the determinant character is $\chi=\alpha^6\beta^{-3}$. The
conormal character is $\alpha^2\beta^{-1}=\chi^{-9}$. For
$e=14$ the seventh power of this conormal character is $-1$.
The pullback of a transverse equation has odd order upstairs
in that case. Thus $h(F)<1/6$ implies order one upstairs for
both $e=7$ and $e=14$. Its conormal character is then $\zeta_e$,
since the pullback begins with a nonzero multiple of $s$.
The congruence $-9a\equiv1\pmod e$ gives $a=3$ modulo $e$.
\end{proof}

\subsection{Local data used in the degree comparisons}
Table~\ref{tab:quartic} uses the valency convention of
Table~\ref{tab:local}. Underlining singles out the branches of a
cut. For a separating cut the elliptic component comes first.
The exponents $j_i$ in~\eqref{eq:weights} include the contribution
of the residue differential when the graph has one loop.
\begin{table}[H]\centering
\caption{Local Chern numbers for the exceptional cases and the equality
example. The numerical entries in the third column give
$(\delta_0(F),\delta_1(F),h(F))$.}\label{tab:quartic}
\small\setlength{\tabcolsep}{3pt}
\renewcommand{\arraystretch}{1.32}
\begin{tabular*}{\linewidth}{@{\extracolsep{\fill}}ccccc c@{}}
\toprule
$\Gamma$&$e$&Local degrees&Total valency&$(j_1,j_2,j_3)$&$\chi_F$\\
\midrule
\gref{fig:unpaired}{U_0}&7&$(0,0,1/7)$&$2/7+2/7+3/7$&$(4,1,5)$&$10/7$\\
\gref{fig:unpaired}{U_0}&14&$(0,0,1/14)$&$1/2+2/7+3/14$&$(11,1,5)$&$17/14$\\
\midrule
\gref{fig:unpaired}{U_1}&5&$(1/5,0,0)$&$\underline{3/5}+\underline{4/5}+3/5$&$(2,4,0)$&$6/5$\\
\gref{fig:unpaired}{U_1}&5&$(2/5,0,0)$&$\underline{4/5}+\underline{2/5}+4/5$&$(4,3,0)$&$7/5$\\
\midrule
\gref{fig:unpaired}{B_{00}}&30&$(0,1/30,0)$&
$\begin{gathered}\underline{5/6}+2/3+1/2\\
\underline{1/5}+1/5+3/5\end{gathered}$&$(25,6,12)$&$43/30$\\[4pt]
\gref{fig:unpaired}{B_{00}}&20&$(0,1/20,0)$&
$\begin{gathered}\underline{1/4}+1/4+1/2\\
\underline{4/5}+4/5+2/5\end{gathered}$&$(5,16,12)$&$33/20$\\
\bottomrule
\end{tabular*}
\end{table}

For \gref{fig:unpaired}{U_0} the two maps on $y^2=x^7+1$ have multipliers
$(\zeta_7^4,1)$ and $(\zeta_7^2,-1)$ by
Lemma~\ref{lem:nh-smooth-local}. For \gref{fig:unpaired}{U_1} in this table, write
$(x,y)\mapsto(\zeta_5^a x,y)$ on $y^2=x^5+1$. The tangent exponents
at zero and infinity are $a$ and $2a$ modulo five. Their sum
$3a$ is $1$ or $2$, hence $a=2$ or $4$. The two holomorphic
differentials have exponents $a,2a$, and the residue is fixed.
For the last two rows the marked point on the side of genus two is
not a Weierstrass point. With $x$ scaled by $\zeta_5^a$, the two weights
on this side are $\{a/5\}$ and $\{2a/5\}$. Adding the elliptic
rotation to $a/5$ gives $1+1/e$, forcing the rotations
$(5/6,1/5)$ and $(1/4,4/5)$, respectively. Formula~\eqref{eq:weights}
now gives the last column. We realize the row for order $20$ in
Section~\ref{sec:nonhyp-example}.

\begin{figure}[H]\centering
\begin{tabular*}{.84\linewidth}{@{\extracolsep{\fill}}cc@{}}
\gcell{$U_1,\ \delta_0(F)=2/5$}{\begin{tikzpicture}[x=1pt,y=1pt]
\path (0,-24) rectangle (0,24);
\draw[linkedge] (0, 0) -- (-19, 0);
\draw[linkedge] (-19, 0) -- (-38, 0);
\draw[linkedge] (-38, 0) -- (-57, 0);
\draw[linkedge] (-57, 0) -- (-76, 0);
\draw[selected] (0, 0) -- (20, 15);
\draw[selected] (20, 15) -- (40, 0);
\draw[selected] (40, 0) -- (20, -15);
\draw[selected] (20, -15) -- (0, 0);
\node[mainv] at (0,0) {5};
\node[mv] at (-19,0) {4};
\node[mv] at (-38,0) {3};
\node[mv] at (-57,0) {2};
\node[mv] at (-76,0) {1};
\node[mv] at (20,15) {4};
\node[mv] at (40,0) {3};
\node[mv] at (20,-15) {2};\end{tikzpicture}} & \gcell{$B_{00},\ e=20$}{\begin{tikzpicture}[x=1pt,y=1pt]
\path (0,-24) rectangle (0,24);
\draw[linkedge] (0, 0) -- (-19, 14);
\draw[linkedge] (0, 0) -- (-19, -14);
\draw[linkedge] (28, 0) -- (47, 14);
\draw[linkedge] (47, 14) -- (66, 14);
\draw[linkedge] (66, 14) -- (85, 14);
\draw[linkedge] (85, 14) -- (104, 14);
\draw[linkedge] (28, 0) -- (47, -14);
\draw[linkedge] (47, -14) -- (66, -14);
\draw[selected] (0, 0) -- (28, 0);
\node[mainv] at (0,0) {4};
\node[mainv] at (28,0) {5};
\node[mv] at (-19,14) {1};
\node[mv] at (-19,-14) {2};
\node[mv] at (47,14) {4};
\node[mv] at (66,14) {3};
\node[mv] at (85,14) {2};
\node[mv] at (104,14) {1};
\node[mv] at (47,-14) {2};
\node[mv] at (66,-14) {1};\end{tikzpicture}}
\end{tabular*}
\caption{Two further multiplicity graphs. The heavy edges lie over
the node. The graph on the right occurs in the family $f_Q$.}\label{fig:multi}
\end{figure}
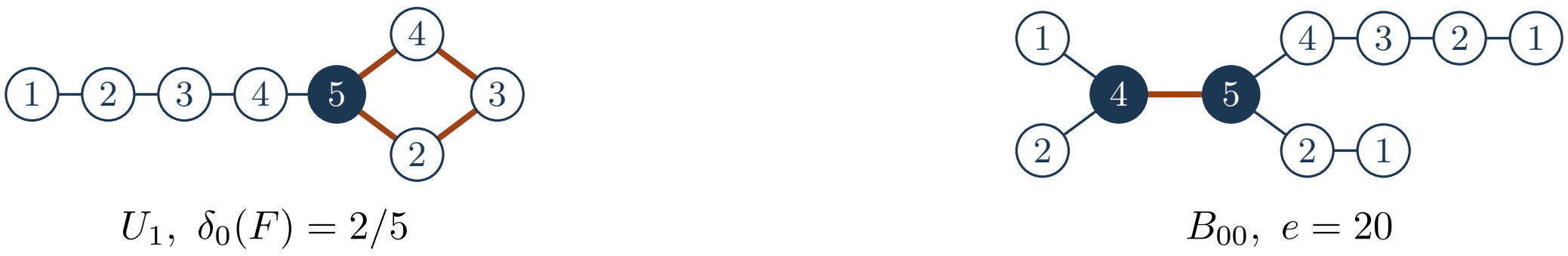
The two smooth reductions in Table~\ref{tab:quartic} correspond to
$F_{(i_{32})}$ and $F_{(i_2)}$ in Figure~\ref{fig:periods}.
For the contributions $1/5$ and $1/30$ see (3-0-0a) in
Figure~\ref{fig:loop} and (3-1c) in Figure~\ref{fig:sep},
respectively. These two configurations, excluded in the
hyperelliptic case, must now be considered.
To read Figure~\ref{fig:multi}, start at a principal component of
multiplicity $n$. An unmarked valency $\sigma/\lambda$ gives an arm
starting with $n\sigma/\lambda$. Continue by taking the least
nonnegative residue of the negative of the preceding multiplicity
modulo the current one, stopping before zero
\cite[Section~2.1]{AI02}. For \gref{fig:unpaired}{U_1} the marked ends give the
paths $5,4,3,5$ and $5,4,3,2,5$ with coincident endpoints.
For \gref{fig:unpaired}{B_{00}} the two component orders are coprime and the
equation upstairs is $uv=s$. The action splits into independent
rotations of the two coordinates, so their quotients meet directly.
\section{Plane quartics and the unrestricted bounds}\label{sec:sections}
\subsection{Invariants of the canonical quartic}

For ternary invariants, scalar substitution gives $3p=nq$.
The construction in~\eqref{eq:bundle-covariant} applies in rank three.

\begin{lemma}\label{lem:nh-do-regular}
Suppose each stable fiber is either smooth and not hyperelliptic or
an irreducible curve of genus three with a single node whose two preimages in the
normalization are not hyperelliptically conjugate. Then a ternary
quartic invariant of degree $3k$ gives a regular section of $L^k$ on
a stable cover.
\end{lemma}

\begin{proof}
At a node the two preimages would be conjugate if the curve were
hyperelliptic, by the admissible double cover description. Thus the
family avoids the hyperelliptic locus and each stable fiber has at most
one nonseparating node and no separating nodes. By
\cite[Proposition~9.2 and Corollaries~9.3--9.4]{CFG} the canonical
quartic determines a canonical section
\[
 F\in H^0(\widetilde B,S^4\mathbb E\otimes L^{-1}).
\]
An invariant $I$ of degree $q=3k$ has $p=4k$. Consequently
\[
 I(F)\in H^0\bigl(\widetilde B,(\det\mathbb E)^{4k}
                 \otimes L^{-3k}\bigr)=H^0(\widetilde B,L^k).
\]
For later use, if $F(Ax)=bF(x)$, adjunction gives the action
$(\det A/b)A$ on the column of canonical residue differentials.
Its determinant is
\begin{equation}\label{eq:quartic-det-character}
\chi_\Lambda(A)=\frac{(\det A)^4}{b^3}.
\end{equation}
\end{proof}

From here on $I_j,J_j$ in the plane quartic calculations denote
ternary quartic invariants. We use the generators of Dixmier and Ohno given in \cite[Theorem~4.1]{Ohno}
in the normalization of \cite{QuarticCode}, ordered as follows.
\begin{equation}\label{eq:nh-do-list}
I_3,I_6,I_9,J_9,I_{12},J_{12},I_{15},J_{15},I_{18},J_{18},I_{21},J_{21},I_{27}.
\end{equation}
The subscript is the degree $q$. The corresponding weights $k=q/3$ are
\begin{equation}\label{eq:nh-do-weights}
1,2,3,3,4,4,5,5,6,6,7,7,9.
\end{equation}
The invariant $I_{27}$ is a nonzero multiple of the discriminant.
For curves of compact type we use the generators from
\cite[Theorem~3.1]{LRSiegel}, in the notation of its relation file.
\begin{equation}\label{eq:nh-siegel-list}
\begin{gathered}
A_4,A_6,A_{10},A_{12},A'_{12},B_{14},A_{16},B_{16},C_{18},A_{18},\\
A_{20},G_{20},B_{22},B'_{22},A_{24},G_{24},G_{26},C_{28},A_{30}.
\end{gathered}
\end{equation}
Here the subscript is the weight. On Jacobians of smooth curves
of genus three the form $C_{18}=\chi_{18}$ vanishes exactly at the hyperelliptic
curves \cite[Theorem~1.3.2]{LRZ}. The seven forms
\begin{equation}\label{eq:nh-hsop}
A_4,A_{12},A'_{12},B_{14},C_{18},A_{20},A_{30}
\end{equation}
form a homogeneous system of parameters \cite[Theorem~3.3]{LRSiegel}.
Thus they have no common zero on the Satake compactification.
Appendix~\ref{app:certificates} gives the relations used below.

\subsection{The remaining configurations}

\begin{lemma}\label{lem:nh-order5}
There is no fibration with $h=\delta_1=0$ and $\delta_0=1/5$ or $2/5$
whose singular stable fibers are all irreducible, have one node,
and have individual contribution $1/5$ or $2/5$.
\end{lemma}

\begin{proof}
The two \gref{fig:unpaired}{U_1} rows of Table~\ref{tab:quartic} have
$\chi_F\equiv m/5\bmod\Z$, where $m=5\delta_0(F)$.
Thus a section of weight $k$ has order at least $[-mk]_5$ upstairs.
All the quartic invariant sections are regular by
Lemma~\ref{lem:nh-do-regular}. Since $\lambda=\delta_0/9\le2/45$,
we compare the residues divided by $5$ with $2k/45$.
\begin{center}
\begin{tabular}{@{}c|rrrrrrrr@{}}
$k$&1&2&3&4&5&6&7&9\\\hline
$[-k]_5$&4&3&2&1&0&4&3&1\\
$[-2k]_5$&3&1&4&2&0&3&1&2
\end{tabular}
\end{center}
In either row the residues at weights $1,2,3,4,6$ exceed the
corresponding degrees after division by $5$. By
Lemma~\ref{lem:forced}, those sections vanish identically. Put
$A=I_{15}$, $B=J_{15}$, $C=I_{21}$, $E=J_{21}$ and $D=I_{27}$.
The restricted relations of Dixmier and Ohno in Appendix~\ref{app:do} give
\begin{equation}\label{eq:nh-do-restricted}
E^3=0,\quad C^2=\frac{25}{1296}E^2,\quad
AD=-\frac{177147}{65536}E^2,\quad BD=-\frac{1594323}{32768}E^2.
\end{equation}
Thus $E=C=0$, and since the general quartic is smooth we have
$D\not\equiv0$ and $A=B=0$. At a nodal fiber all generators except $I_{15},J_{15}$ vanish
by the action of order five, since their weights are prime to five.
An irreducible plane quartic with only an ordinary node is stable
\cite[p.~631]{HyeonLee}, so its invariants cannot all vanish.
This contradicts regularity of the two identically zero sections
in the canonical frame.
\end{proof}

\begin{lemma}\label{lem:nh-order30}
There is no fibration with $\delta_0=h=0$ and $\delta_1=1/30$.
\end{lemma}

\begin{proof}
By \eqref{eq:general-local} and Lemma~\ref{lem:nh-separating}, there
is one singular stable fiber, with graph \gref{fig:unpaired}{B_{00}}.
Its local equation is $uv=s$ on the cover of degree $30$. The
row for order $30$ of Table~\ref{tab:quartic} gives
$\chi_F\equiv13/30\bmod\Z$.
The residues for the sections in \eqref{eq:nh-siegel-list}
are
\begin{center}
\begin{tabular}{@{}c|rrrrrrrrrrrrr@{}}
$k$&4&6&10&12&14&16&18&20&22&24&26&28&30\\\hline
$[17k]_{30}$&8&12&20&24&28&2&6&10&14&18&22&26&0
\end{tabular}
\end{center}
By \eqref{eq:nonhyp-relations}, $\lambda=1/90$. Lemma~\ref{lem:forced}
leaves only $A_{16},B_{16},C_{18},A_{18},A_{30}$. The restricted
relations in Appendix~\ref{app:siegel} give
\begin{alignat}{2}
C_{18}^2&=\frac{A_{18}^2}{945^2},&
\quad C_{18}A_{18}&=-\frac{A_{18}^2}{945},\label{eq:nh-30rel1}\\
C_{18}A_{30}&=-\frac{A_{18}A_{30}}{621},&
\quad B_{16}^3&=\frac{455625}{46}A_{18}A_{30},\label{eq:nh-30rel2}\\
A_{16}^2&=\mathrlap{\frac{152}{75}A_{16}B_{16}-\frac{377}{375}B_{16}^2.}
&&\label{eq:nh-30rel3}
\end{alignat}
Since $C_{18}\not\equiv0$, \eqref{eq:nh-30rel1} gives
$A_{18}=-945C_{18}$. It follows from \eqref{eq:nh-30rel2} that
$(1-945/621)C_{18}A_{30}=0$ and hence $A_{30}=B_{16}=0$.
Equation~\eqref{eq:nh-30rel3} gives $A_{16}=0$. Only the two
proportional sections of weight $18$ remain, so the map to the
Satake compactification is constant. By Torelli the general smooth
fibers are isomorphic, a contradiction.
\end{proof}

\pagebreak[2]
\begin{lemma}\label{lem:nh-smooth}
If every stable fiber is smooth, then $h\ge1/6$.
\end{lemma}

\begin{proof}
By \eqref{eq:nonhyp-relations}, $h=9\lambda>0$
\cite[p.~165, after Theorem~1.10]{Tan2010}.
Suppose $0<h<1/6$. By Lemma~\ref{lem:nh-smooth-local} the points
with $h(F)>0$ consist of one point with pseudoperiod $7$, or one
or two points with pseudoperiod $14$. At each such point the
divisor pulls back with order one and the determinant exponent is $3$. For the weights
in \eqref{eq:nh-siegel-list}, we obtain the residues
\begin{center}
\begin{tabular}{@{}c|rrrrrrrrrrrrr@{}}
$k$&4&6&10&12&14&16&18&20&22&24&26&28&30\\\hline
$[11k]_{14}$&2&10&12&6&0&8&2&10&4&12&6&0&8\\
$[4k]_7$&2&3&5&6&0&1&2&3&4&5&6&0&1
\end{tabular}
\end{center}
For $r$ points with pseudoperiod $14$, with $r=1$ or $2$, the total
lower bound for the vanishing is $r[11k]_{14}/14$ and
$k\lambda=rk/126$. By Lemma~\ref{lem:forced}, the only sections
that may be nonzero are $B_{14},C_{18},A_{18},C_{28}$. Since
$C_{18}$ vanishes at a hyperelliptic fiber of the stable model, the system of
parameters \eqref{eq:nh-hsop} gives $B_{14}\not\equiv0$. The
relations $\mathrm{Rel32a}$ and $\mathrm{Rel36a}$ in the ancillary file
of \cite[arXiv version~3]{LRSiegel} restrict to
\begin{equation}\label{eq:nh-14-rel}
B_{14}(A_{18}-1323C_{18})=0,\quad A_{18}^2=945^2 C_{18}^2.
\end{equation}
Since $C_{18}\not\equiv0$, these identities are incompatible.

If the single point has pseudoperiod $7$, then $\lambda=1/63$. The residues
$[4k]_7$ leave the following forms.
\[
B_{14},\quad A_{16},\quad B_{16},\quad C_{18},\quad A_{18},\quad C_{28},\quad A_{30}.
\]
Setting the remaining forms equal to zero and saturating the
relation ideal by $C_{18}$ gives the identities
\begin{equation}\label{eq:nh-7-rel}
\begin{gathered}
B_{14}^2=B_{16}^3=C_{28}=A_{30}=0,\\
A_{16}=\frac{457}{540}B_{16},\quad C_{18}=-\frac{A_{18}}{945}.
\end{gathered}
\end{equation}
Saturation is valid here because $C_{18}\ne0$ on the generic
fiber. Thus only the proportional forms $A_{18},C_{18}$ can
be nonzero. They have the same weight, so their proportional values
define a constant point of the Satake compactification. By Torelli
the family is isotrivial, a contradiction.
\end{proof}

\subsection{Proof of the bounds}

\begin{proof}[Proof of the inequalities in Theorem~\ref{thm:main-nh}]
For a hyperelliptic general fiber, Theorem~\ref{thm:main-hyp}
gives $\lambda\ge1/42>1/60$ and $\kappa\ge19/120>3/20$.
When the general fiber is a plane quartic we use~\eqref{eq:nonhyp-relations}.
If $\delta_0=\delta_1=0$, Lemma~\ref{lem:nh-smooth} gives
$\lambda=h/9\ge1/54$ and $\kappa=4h/3\ge2/9$.
If $\delta_0>0$, then $\lambda\ge\delta_0/9\ge 1/54$ by
\eqref{eq:general-local}. When also $\delta_1>0$, we have
\[
\kappa\ge\frac{1}{3}\cdot \frac{1}{6} + 3\cdot\frac1{30}
=\frac7{45}>\frac3{20}.
\]
It remains to treat the two cases with a single boundary type.

\noindent\emph{Case 1. $\delta_0=0$ and $\delta_1>0$.}
Here $\kappa\ge9\lambda=3\delta_1+h$, so it suffices to prove
$9\lambda\ge3/20$. Suppose $9\lambda<3/20$. Then
$\delta_1<1/20$. By \eqref{eq:general-local} and
Lemma~\ref{lem:nh-separating} the stable reduction has a single
node at one fiber. The only positive fractions $m/e<1/20$
from \eqref{eq:nh-sep-orders} are $1/24$ and $1/30$, each with
$m=1$. For $e=24$, $3\delta_1+h\ge1/8+1/8=1/4$.
For $e=30$ and a Weierstrass attachment, $3\delta_1+h\ge1/10+1/10=1/5$.
In the remaining case the singular stable fiber has zero hyperelliptic
contact. All other stable fibers are smooth, and if any contributes to
$h$, then $3\delta_1+h\ge1/10+1/14=6/35$ by
Lemma~\ref{lem:nh-smooth-local}. Each of these lower bounds exceeds
$3/20$. We conclude that $\delta_1=1/30$ and $h=0$, which
Lemma~\ref{lem:nh-order30} excludes.

\noindent\emph{Case 2. $\delta_1=0$ and $\delta_0>0$.}
Suppose $\kappa<3/20$. By Lemma~\ref{lem:nh-nonsep} every singular
stable fiber has a single node. If one of these stable fibers lies in
$\HH_3$, then its positive contact and node contributions are
both at least $1/e$ with $e\le10$. Thus $\kappa\ge5/(3e)\ge1/6$.
If a smooth stable fiber lies in $\HH_3$, then $h\ge1/14$ by
Lemma~\ref{lem:nh-smooth-local}. The bound for a loop in
Section~\ref{sec:local-twists} gives $\delta_0\ge1/5$. Therefore
$\kappa\ge1/15+2/21>3/20$. Consequently $h=0$ and
$\delta_0=3\kappa<9/20<1/2$. Lemma~\ref{lem:nh-nonsep} gives
individual contributions $1/5$ or $2/5$, leaving only total
$\delta_0=1/5$ or $2/5$. By Lemma~\ref{lem:nh-order5} these
configurations are impossible.
\end{proof}

\section{Examples attaining the bounds}\label{sec:sharpness}

For $f_H$ and $f_D$ we take double covers of $\PP^1\times\PP^1$
branched in bidegree $(8,4)$, project to the second factor and pass
to relatively minimal regular models. For $f_D$ we also take a finite
group quotient. The separating fiber of $f_Q$ has the same graph
$B_{00}$, but its attachment on the component of genus two is not
Weierstrass.

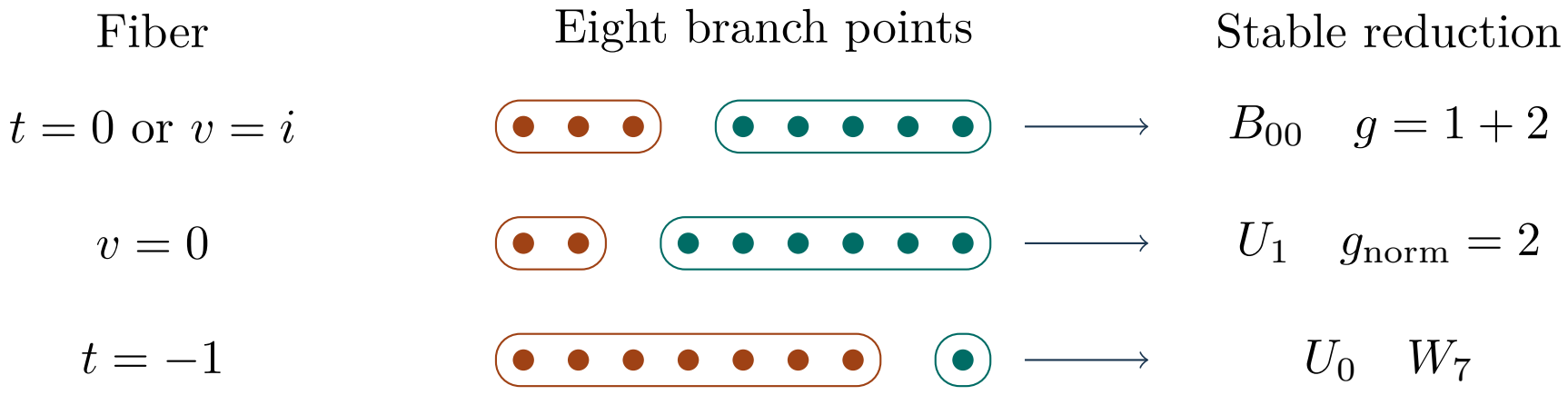
\begin{figure}[H]\centering
\begin{tikzpicture}[x=1cm,y=1cm,font=\small]
\node at (1.55,0) {Fiber};
\node at (6,0) {Eight branch points};
\node at (10.55,0) {Stable reduction};
\foreach \y/\n/\lab/\res in {
-0.7/3/{t=0\ \text{or}\ v=i}/{B_{00}\quad g=1+2},
-1.55/2/{v=0}/{U_1\quad g_{\rm norm}=2},
-2.4/7/{t=-1}/{U_0\quad W_7}}
{\node at (1.55,\y) {$\lab$};
\pgfmathtruncatemacro{\rest}{8-\n}
\pgfmathsetmacro{\cut}{4.25+.4*\n}
\draw[rounded corners=5pt,draw=sep] (4.05,\y-.19) rectangle (\cut-.20,\y+.19);
\draw[rounded corners=5pt,draw=pair] (\cut+.20,\y-.19) rectangle (7.65,\y+.19);
\foreach \k in {1,...,\n}{\fill[sep] (3.85+.4*\k,\y) circle (2.2pt);}
\foreach \k in {1,...,\rest}{\fill[pair] (\cut+.4*\k,\y) circle (2.2pt);}
\draw[->,ink] (7.9,\y)--(8.8,\y);
\node at (10.55,\y) {$\res$};}
\end{tikzpicture}
\caption{Splits $3+5$, $2+6$ and $7+1$ of the branch points. In the first
row the two components meet at a ramified node. In the second, the
side with two markings gives a rational bridge whose contraction creates a
loop. In the last, the seven marks and the attaching point give a
smooth double cover. See Figure~\ref{fig:unpaired} for the dual graphs.}
\label{fig:marks}
\end{figure}
\subsection{A double cover attaining the Hodge and boundary bounds}
\label{sec:hyper-examples}\label{subsec:H}

\begin{proposition}\label{prop:attain-H}
There is a non-isotrivial hyperelliptic fibration \(f_H\) of genus three over
\(\PP^1\) with
\begin{equation}\label{eq:H-values}
(\lambda,\delta,\kappa)(f_H)=\left(\frac1{42},\frac1{12},\frac{17}{84}\right).
\end{equation}
\end{proposition}

\begin{proof}
Consider the double cover $y^2=H(x,t)$, where
\begin{equation}\label{eq:H-family}
\begin{split}
H(x,t)={}&x^8+(28x^6+112x^5)t-(210x^4+224x^3)t^2\\
         &+(140x^2+48x)t^3-7t^4.
\end{split}
\end{equation}
The discriminant in $x$ is a nonzero constant times
$t^{22}(t+1)^6$. Thus only $0,-1,\infty$ need to be examined.

\emph{The separating cut at $t=0$.} Set $t=s^{12}$. The two
charts give the following equations after normalization at $s=0$.
\[
\begin{array}{c|c|c}
\text{Coordinates}&\text{Component}&\text{Genus}\\ \hline
 x=s^4z,\ y=s^{16}z^2W&W^2=z(z^3+112)&1\\
 x=s^6u,\ y=s^{21}V&V^2=112u^5-224u^3+48u&2
\end{array}
\]
The three nonzero roots in the first chart and the five roots in
the second are simple. Since $z(1/u)=s^2$, the ramified double
cover has local equation $ab=s$. This gives the graph
\gref{fig:unpaired}{B_{00}}. The parameters $W$ at zero and $u^2/V$
at infinity have exponents $-8,9$ modulo $12$ under
$s\mapsto\zeta_{12}s$. Thus \cite[(2.5)]{LiuTan} gives
\[
 \delta_1(F_0)=|c(\phi_{F_0},\gamma)|=1/3+3/4-1=1/12 .
\]

\emph{Smooth reduction at $-1$ and $\infty$.}
Since $H(x,-1)=(x+1)^7(x-7)$ and $H_t(-1,-1)=192$, put
$t=-1+s^{14}$, $x=-1+s^2z$, $y=s^7V$. The limit
$V^2=192-8z^7$ is $W_7$ after rescaling. The action
$(z,V)\mapsto(\zeta_7^{-1}z,-V)$ gives $F_{(i_4)}$ in
Figure~\ref{fig:periods}. At infinity put $t=s^{-2}$,
$x=z/s$, $y=Y/s^4$. The limit
\[
 Y^2=z^8+28z^6-210z^4+140z^2-7
\]
is smooth with involution $(z,Y)\mapsto(-z,Y)$.

The node over zero shows that $f_H$ is non-isotrivial. Thus
$(\xi_0,\xi_1,\delta_1)=(0,0,1/12)$, and~\eqref{eq:hyp-relations}
gives~\eqref{eq:H-values}. The multiplicities at zero and infinity
are shown in Figure~\ref{fig:example}. As a check, Table~\ref{tab:local}
gives $\chi_{f_H}=1/42+4/3+9/14+1=3$.
\end{proof}

\begin{proposition}\label{prop:unique-H}
Up to isomorphism of the base and quadratic twist, $f_H$ is the unique
hyperelliptic fibration of genus three attaining $\lambda=1/42$.
On $\PP^1_x\times\PP^1_t$, the branch divisors of the corresponding
double covers have the same horizontal part and differ only by vertical
fibers.
\end{proposition}

\begin{proof}
Let $f\colon S\to B$ be hyperelliptic with $\lambda(f)=1/42$.
The proof of the Hodge bound in Theorem~\ref{thm:main-hyp} gives
$\xi_0=\xi_1=0$ and $\delta=\delta_1=1/12$.
By Lemma~\ref{lem:seven-denominator}, the set $\mathcal W$ of points
with stable reduction $W_7$ is nonempty.

\emph{Stable reduction.}
If a stable fiber has at least two nodes, the proof of
Lemma~\ref{lem:nh-separating} gives $e\le24$. Each node contributes
at least $1/e$, so there are exactly two nodes and $e=24$.
The generator $\sigma$ interchanges the ends of the chain of three
elliptic curves, since a componentwise action has order dividing $12$.
The hyperelliptic involution fixes each component and both nodes
since its quotient has genus zero. On the middle component take one
attachment as origin. The involution acts by $-1$, so the other
attachment is a nonzero point of order two. The linear part $\alpha$
of $\sigma$ fixes this point since $\sigma$ interchanges the attachments.
This excludes orders three and six by $\alpha^2\pm\alpha+1=0$.
Thus $\sigma^2$ has order at most two on the middle component.
Its restrictions to the ends are conjugate and have order $k\in\{1,2,3,4,6\}$,
contrary to $12=\ord(\sigma^2)\le\lcm(2,k)\le6$.

\emph{Orders of the invariants.}
After a local base change $t=s^e$ take a branch octavic $F_s$ with
simple roots at every smooth stable fiber and use~\eqref{eq:sep-polynomial}
at a separating node. For a homogeneous invariant $P$ of degree $i$
nonzero on the generic fiber put $v_p(P)=\ord_s P(F_s)/e$.
By the proof of Lemma~\ref{lem:separating-vanishing},
$v_p(D)=12\delta_1(F_p)$. Since $P^{14}/D^i$ is an absolute invariant,
we have $14v_p(P)-iv_p(D)=\ord_p(P^{14}/D^i)$. Thus $v_p(P)$ is well defined.
For $Q$ of the same degree we have $\ord_p(P/Q)=v_p(P)-v_p(Q)$ if $Q\not\equiv0$.
Summing the first identity and bounding the poles in the second gives
\begin{equation}\label{eq:H-orders}
 \sum_p v_p(P)=\frac{i}{14},\quad \deg(P/Q)\le\frac{i}{14}.
\end{equation}

At $p\in\mathcal W$ the substitution $x\mapsto\zeta_7x$ in the proof of
Lemma~\ref{lem:seven-denominator} gives $J_i(F_0)=0$ for $i\ne7$,
while $J_7(x^7+1)=1/512$. Elsewhere some $J_j(F_0)\ne0$
with $j\ne7$, since $F_0$ has at most a triple root and the Shioda
invariants separate stable orbits by \cite[Theorem~3]{Shioda}
and \cite[Theorem~1.6]{LR}. Whenever $J_j(F_0)\ne0$,
$jv_p(P)=\ord_p(P^j/J_j^i)\in\Z$.
Thus for $b=\sum_{p\notin\mathcal W}v_p(P)$ the denominator of $b$
is prime to seven, while $i-14b\in2\Z$ by~\eqref{eq:H-orders}.
Hence $14b$ is a multiple of seven of the same parity as $i$ in
$[0,i]$. This is impossible for $i=3,5$, so $J_3=J_5=0$.
For even $i\le10$ it gives $b=0$. Thus each $J_i$ of even degree
that is not identically zero is nonzero at every separating node.

\emph{The separating fiber.}
At a separating node $F_0$ has one triple and five simple roots.
Moving the triple root to infinity and translating $x$, we obtain
by Appendix~\ref{app:H-relations} the form
\[
 T=x^5+28ax^3+28cx,\quad c\ne0,\quad j_i=J_i(T).
\]
Scale the octavic on the geometric generic fiber so that
$J_{2k}=j_{2k}$ for $1\le k\le5$. Indeed, if $a\ne0$, set
$J_2=j_2=-a$ and use the constancy of $J_{2k}/J_2^k$
by~\eqref{eq:H-orders}. If $a=0$, then $j_2=j_6=j_{10}=0$ and
$j_4\ne0$. Hence $J_2=J_6=J_{10}=0$. Now set $J_4=j_4$
and use the constancy of $J_8/J_4^2$.

Put $v=J_7$ and $w=J_9$ in this normalization. Then $v\ne0$ since $J_7$ is nonzero at $W_7$.
The relations of weights $16$ and $19$ in Lemma~\ref{lem:H-relations}
give successively
\[
 12w=av,\quad cv(3a^2-c)^2=0.
\]
Thus $c=3a^2$, $a\ne0$ and $J_9=-J_2J_7/12$ in any normalization.
Rescaling $x$ gives $T=x^5+x^3+3x/28$ up to a scalar.
Hence the constants $J_{2k}/J_2^k$ are the same for all equality cases.

\emph{The moduli map.}
The function $R_{7,2}=J_7^2/J_2^7$ of~\eqref{eq:Rij} has a pole at
each point of $\mathcal W$. By~\eqref{eq:H-orders},
\[
 1\le\deg R_{7,2}\le 7\sum_p v_p(J_2)=1.
\]
Thus $R_{7,2}$ identifies $B$ with $\PP^1$. For a general value of
$R_{7,2}$ normalize $J_2=1$. The even invariants are fixed, and
$J_7$ and $J_9=-J_7/12$ are determined up to a common sign, accounted
for by replacing the octavic by its negative. Thus $R_{7,2}$ determines
the geometric isomorphism class. Conversely it factors through $J_f$.
By Proposition~\ref{prop:attain-H} this applies also to $f_H$.
Thus $J_f$ and $J_{f_H}$ are birational onto the same curve.
Its normalization gives the unique isomorphism $\psi\colon B\to\PP^1$
such that $J_f=J_{f_H}\circ\psi$. We use $\psi$ to identify the bases.

\emph{Quadratic twists.}
The reduced automorphism group of the geometric generic fiber embeds
in that of $W_7$. Indeed, after a finite base change the eight branch
sections are disjoint near this smooth reduction. Three sections and
their images determine a projective transformation over the local ring,
so specialization preserves the permutation of all eight. For
$F_W=X^7Z+Z^8$ the covariant $(F_W,F_W)_6=XZ^3/2$ forces the reduced
group to fix $0$ and $\infty$. Thus it is cyclic of order seven.
An automorphism of order seven of the generic branch configuration
would fix one branch point and permute the other seven transitively.
After a change of coordinate this gives $W_7$, contradicting
non-isotriviality.

The isomorphism of the two generic quotients matching the branch points
is therefore unique, so it descends to $\C(t)$. In the coordinate $x$
of~\eqref{eq:H-family}, the squarefree polynomial defining the double
cover has the same eight roots as $H(x,t)$. Thus the generic fiber of
$f$ has equation $y^2=d(t)H(x,t)$ for some nonzero rational function
$d(t)$. The branch divisor changes precisely along the fibers where
$d(t)$ has a zero or pole of odd order.
Conversely, every such twist has the same moduli map as $f_H$, hence
the same invariants by~\eqref{eq:intro-definitions}.
\end{proof}

\subsection{A dihedral quotient attaining the canonical bound}\label{subsec:D}

This time we need two cuts, a loop of contribution $1/5$ and a
bridge of contribution $1/24$. We first construct them with
contributions $2/5$ and $1/6$, then divide by the stabilizer
orders two and four.

\begin{proposition}\label{prop:attain-D}
There is a non-isotrivial hyperelliptic fibration \(f_D\) of genus three over
\(\PP^1\) with
\begin{equation}\label{eq:D-values}
(\lambda,\delta,\kappa)(f_D)=\left(\frac1{30},\frac{29}{120},\frac{19}{120}\right).
\end{equation}
\end{proposition}

\begin{proof}
Take the double cover
\begin{equation}\label{eq:D-family}
\begin{aligned}
Y^2&=(v^2+1)G(z,v),\\
G(z,v)&=2(1+7z^2)+v\bigl(9(z+z^7)+7(z^3+z^5)\bigr)
               +2v^2z^6(7+z^2).
\end{aligned}
\end{equation}
The constant and quadratic coefficients in $v$ are reciprocal
octavics. At $v=0$ the degree drops to two, so six marks meet at
infinity. At $v=i$ three marks meet at $-i$.

\emph{The symmetry.} Let $h$ be the projective involution $[a:b]\mapsto[a+b:a-b]$. The maps
\begin{align*}
 \alpha(v,z,Y)&=(-v,-z,Y),\\
 \beta(v,z,Y)&=\left(h(v),h(z),\frac{8Y}{(v-1)^2(z-1)^4}\right)
\end{align*}
preserve the cover. For $\beta$ this follows from
\[
 (v-1)^2(z-1)^8G(h(z),h(v))=32G(z,v),\quad
 h(v)^2+1=2(v^2+1)/(v-1)^2 .
\]
The matrix for \(h\) on each projective factor squares to \(2I\),
and the matrix for the product with the sign change has fourth power
\(-4I\). Since the covering coordinate has bidegree \((4,2)\),
\(8^2=2^6\) and \(8^4=(-4)^6\) show that
\(\alpha^2=\beta^2=(\alpha\beta)^4=1\) on the cover.
The actions generate a dihedral group \(D\) of order eight,
faithful on the base. Take the relatively minimal regular model
of the quotient over $\PP^1_v/D\simeq\PP^1_r$. Over a general point
of the quotient the eight fibers are permuted simply transitively,
so the generic curve is recovered by base change to $\PP^1_v$.

Label the images of the orbits of $0,i,1+\sqrt2$ by $0,\infty,1$
respectively. Their stabilizers are generated by $\alpha$,
$\alpha\beta$ and $\beta$, of orders $2,4,2$. The three orbits
exhaust the ramification by the formula of Riemann and Hurwitz. The discriminant of
$G$ in $z$ is proportional to $v^6(v^2-1)^6(v^2+1)^2$.
Thus only the first two orbits can contribute nodes.

\emph{The loop at $v=0$.} Absorb the unit $1+v^2$ into the
square and write $y^2=G(z,v)$. With $v=s^5$, $x=sz$, $W=sy$ we get
\[
 W^2=x^2(9x^5+14)+s^2(7x^5+2)+O(s^4).
\]
The double root at zero gives a node. The two nearby branch points separate
on the scale $x=sz$, since at $s=0$ the original chart has
$y^2=2+14z^2$. The two roots therefore differ by a unit times $s$,
so completing the square in the local quadratic factor gives
$ab=s^2$ up to units. The other six marks are simple, including
infinity. Hence the graph is \gref{fig:unpaired}{U_1} and the
contribution is $2/5$.

\emph{The bridge at $v=i$.} We have
\[
G(z,i)=-(z-i)(z+i)^3Q_4(z),\quad
Q_4(z)=2z^4-13iz^3-12z^2+13iz+2 .
\]
On the cover \(v=i+s^6\), the twist factor \(v^2+1=s^6(2i+s^6)\)
can be removed as a square. Write $y^2=G(z,v)$. In the inner chart \(z=-i+s^2w,\ y=s^3U\)
the limiting equation is \(U^2=12i(7w^3-2)\).
On the outer chart, removing the square factor gives
\(W^2=-(z^2+1)Q_4(z)\). Both polynomials have only simple roots.
Their genera are one and two, respectively. The quotient
node has equation $(z+i)/w=s^2$ and the double cover ramifies there. By
\eqref{eq:split-depth}, the $3+5$ split gives a covering node with equation $uv=s$.
Thus \(\delta_1(F_p)=1/6\) at each of \(i,-i\).

The nodes show that the fibration is non-isotrivial. A base change of index $l$
replaces the local monodromy by its $l$th power and multiplies
absolute twist coefficients by $l$ \cite[Section~1]{LiuFDT}. Thus the contributions to the
quotient fibration are
\[
\begin{array}{c|c|c|c|c}
 \text{Orbit of }v&r&\Gamma&\text{Index}&\text{Contribution}\\ \hline
 \{0,\infty,1,-1\}&0&\gref{fig:unpaired}{U_1}&2&\xi_0(F_0)=(2/5)/2=1/5\\
 \{i,-i\}&\infty&\gref{fig:unpaired}{B_{00}}&4&\delta_1(F_\infty)=(1/6)/4=1/24\\
 D\cdot(1+\sqrt2)&1&\gref{fig:unpaired}{U_0}&2&0
\end{array}
\]

At $r=0$ a generator on the local cover of degree ten sends
$s$ to $\zeta_{10}s$ and lifts the transformation $\alpha$.
Since the unit square root of $1+v^2$ can be chosen even in $v$,
it acts on $(x,W)=(sz,sy)$ by
$(-\zeta_{10}x,\zeta_{10}W)$. Thus $W/x$ changes sign, interchanging
the two branches. The curve is amphidrome and its screw number is
$-2/5$ by \cite[(2.6)]{LiuTan}. This is precisely the fiber
(3-0-0c) in Figure~\ref{fig:loop}. At $r=\infty$ the curve is
not amphidrome and has $|c(\phi_F,\gamma)|=1/24$ and rotation
fractions $(1/6,7/8)$ (Figure~\ref{fig:example} and Table~\ref{tab:local}).
Every other fiber has smooth reduction, since it acquires smooth
reduction upstairs. Summing these contributions and using~\eqref{eq:hyp-relations}
gives~\eqref{eq:D-values}. The remaining branch value $r=1$
has the involution described in Appendix~\ref{app:graphs}.
Thus Table~\ref{tab:local} gives
$\chi_{f_D}=1/30+13/10+5/3+1=4$.
\end{proof}

\medskip\noindent
Propositions~\ref{prop:attain-H} and~\ref{prop:attain-D} establish
sharpness, completing the proof of Theorem~\ref{thm:main-hyp}.

\subsection{An elliptic tail of contribution \texorpdfstring{$1/20$}{1/20}}\label{sec:nonhyp-example}

Formula~\eqref{eq:nonhyp-relations} suggests that a single separating
cut with $h=0$ can realize both bounds for $\lambda$ and $\kappa$
in~\eqref{eq:main}. Start with the last
row of Table~\ref{tab:quartic}. The periodic maps have orders four
and five. Removing the elliptic tail leaves the pointed curve
$(C_2,P)$ with $C_2\colon y^2=x^5+1$ and $P=(0,1)$. Replacing
$P$ by an ordinary cusp allows us to work with plane quartics.
The two orders will reappear as successive local base changes.

\begin{figure}[H]\centering
\begin{tikzpicture}[x=1cm,y=1cm,font=\small]
\node (a) at (0,0) {$\begin{gathered}q=0\\ \text{quartic quotient}\end{gathered}$};
\node (b) at (4.25,0) {$\begin{gathered}y^2=x^3+\alpha x+\beta\\
 \ord_t\alpha=1,\ \ord_t\beta\ge2\end{gathered}$};
\node (c) at (9.15,0) {$\begin{gathered}E_{1728}\cup_P C_2\\
 \text{graph }\gref{fig:unpaired}{B_{00}},\quad rw=s\end{gathered}$};
\draw[->,ink,thick] (a.east)--node[above]{$q=t^5$}(b.west);
\draw[->,ink,thick] (b.east)--node[above]{$t=s^4$}(c.west);
\end{tikzpicture}
\caption{From the cusp to the separating cut. The arrows indicate
pullback. The graph on the right of Figure~\ref{fig:multi} gives the
corresponding multiplicities. The two local degrees multiply to $20$.}\label{fig:cusp}
\end{figure}
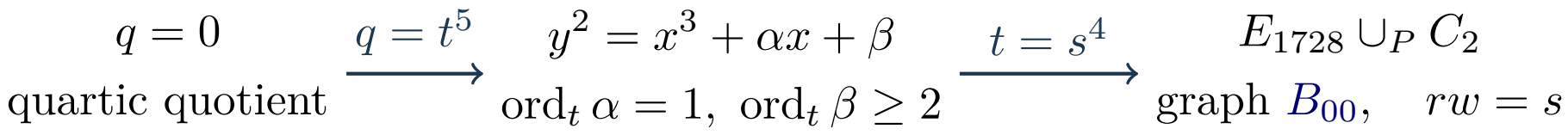
\begin{proposition}\label{prop:nonhyp-attainment}
There is a non-isotrivial fibration \(f_Q\colon S_Q\to\PP^1\) whose
general fiber is not hyperelliptic and whose invariants satisfy
\begin{equation}\label{eq:nonhyp-attainment}
(\lambda,\delta,\kappa)(f_Q)=\left(\frac1{60},\frac1{20},\frac3{20}\right).
\end{equation}
\end{proposition}

\begin{proof}
\par\smallskip\noindent\textbf{Step 1. From the pointed curve to a pencil of invariants.}

On $C_2\colon y^2=x^5+1$, the functions $1,x,(y+1)/x^2$
have poles bounded by $2P+2\infty$. They give the map
\[
 (x,y)\longmapsto [U:V:W]=[1:x:(y+1)/x^2].
\]
It is birational since $x=V/U$ and $y=x^2(W/U)-1$. At $P$ the
orders of $U/W,V/W$ are $2,3$. Eliminating $x,y$ gives
\begin{equation}\label{eq:F0}
 F_0(U,V,W)=UV^3-V^2W^2+2U^3W.
\end{equation}
The quartic \(F_0=0\) has a unique singular point at \([0:0:1]\).
In the chart \(W=1\), the quadratic term is \(-V^2\), and the cubic term
on its tangent line is \(2U^3\). Thus this point is an ordinary cusp and
the quartic is GIT stable by \cite[p.~631]{HyeonLee}.
Write \(\zeta=\exp(2\pi i/5)\). Under
\(A=\operatorname{diag}(1,\zeta,\zeta^{-2})\) we have
\(F_0(A\mathbf x)=\zeta^3F_0(\mathbf x)\).
For an invariant \(I\) of Hodge weight \(k\), the corresponding
weight under \(\mathrm{GL}_3\) is \(4k\), while the coefficient degree is \(3k\).
It follows that \(I(F_0)=0\) unless \(5\mid k\).
The only possible nonzero coordinates are consequently \(I_{15},J_{15}\).
The evaluation in Appendix~\ref{app:do} gives
\begin{equation}\label{eq:F0-DO}
I_{15}(F_0)=-\frac{125}{286654464},\quad
J_{15}(F_0)=-9I_{15}(F_0).
\end{equation}

Let $R$ be the ring of invariants of ternary quartics under $\mathrm{SL}_3$,
graded by Hodge weight. To deform the cusp, retain its
coordinates $(c,-9c)$ of weight five. We want the discriminant of weight nine to
vanish to order three on a local lift. We therefore try coordinates
$(a,ba)$ of weight three and $d$ of weight nine, with all others
zero. In the order of~\eqref{eq:nh-do-list} this gives
\[
 (0,0,a,ba,0,0,c,-9c,0,0,0,0,d).
\]
After division by $a^2c$, the second and third relations of
\cite{QuarticCode} have monic greatest common divisor $b-3$ in
$\Q[b]$. Taking $b=3$, the remaining relations give
$d=-186624a^3/5$ (Appendix~\ref{app:do}). Thus the assignment
\begin{equation}\label{eq:DO-map}
 (0,0,a,3a,0,0,c,-9c,0,0,0,0,-186624a^3/5)
\end{equation}
defines a graded surjection $R\to\C[a,c]$ by
\cite[Theorem~4.1]{Ohno}. Consequently
\begin{equation}\label{eq:weighted-curve}
 W_Q=\Proj\C[a,c]=\PP(3,5)\lhook\joinrel\longrightarrow\Proj R .
\end{equation}
The fifteenth Veronese is generated by $a^5,c^3$, so
$W_Q\cong\PP^1$ with coordinate $q=a^5/c^3$. At $q=0$ we recover
the cusp by~\eqref{eq:F0-DO}. For $a\ne0$ the discriminant is
nonzero, hence every other point represents a smooth plane quartic.

\medskip\noindent\textbf{Step 2. Descent and a local lift.}
An automorphism of the cuspidal quartic lifts to an automorphism of
\((C_2,P)\). The group \(\Aut(C_2,P)\) injects into the automorphism group
of the hyperelliptic quotient because the hyperelliptic involution sends
\(P\) to \((0,-1)\). Its image fixes \(0\) and is a finite cyclic subgroup
of \(\mathrm{PGL}_2\). It contains \(x\mapsto\zeta x\), so it also fixes
\(\infty\) and acts freely on the five finite branch points. Its order is
therefore five. Since the displayed projectivity \(A\) acts on \(F_0=0\)
and induces \(x\mapsto\zeta x\), the stabilizer in \(\mathrm{PGL}_3\)
is cyclic of order five.

By Luna's slice theorem \cite{Luna}, the stabilizers of quartics over
an \'{e}tale neighborhood of \([F_0]\) in the stable quotient are
subgroups of this cyclic group. A smooth curve of genus three has no
automorphism of order five. Indeed, if \(g_0\) is the quotient genus
and \(r\) the number of fixed points, the formula of Riemann and Hurwitz gives
\[
4=5(2g_0-2)+4r.
\]
The only nonnegative integral solution is \(g_0=1,\ r=1\).
In a cyclic cover the local monodromies around the branch points multiply
to the identity, since the commutators in the fundamental group
relation map to the identity. Hence a cyclic cover cannot have just one
branch point. The generic smooth quartic on \(W_Q\) therefore has trivial
automorphism group. The stack of smooth curves with trivial automorphism
group equals its coarse space, so the generic point of \(W_Q\) gives
a curve over \(\C(q)\). A projective surface model, followed by resolution
and relative minimization, gives a fibration
\(f_Q\colon S_Q\to\PP^1_q\). Its fibers are connected by Stein
factorization, since the generic curve is geometrically connected.
The inclusion \eqref{eq:weighted-curve} is its moduli map on a dense open
subset, so \(f_Q\) is non-isotrivial.

We next lift the moduli curve near \(q=0\). For a projectivity \(A'\)
satisfying \(F_0(A'\mathbf x)=bF_0(\mathbf x)\), adjunction gives the
Hodge determinant character \eqref{eq:quartic-det-character} on the
dualizing differentials of the cuspidal quartic.
A representative of the projectivity preserves the affine equation
and lies in $\mathrm{SL}_3$ precisely when $\chi_\Lambda(A')=1$. In that
case the scalar $r=\det A'/b$ gives $\det(rA')=1$ and $r^4b=1$.
The character of the generator $A$ is $\zeta^2$, so the affine
\(\mathrm{SL}_3\) stabilizer is trivial, including the scalar matrices
since a scalar cube root \(\omega\) acts on quartics by \(\omega^4=\omega\).
The orbit of \(F_0\) in the affine space of quartics is closed because
\([F_0]\) is projectively stable and \(F_0\) has a nonzero invariant.

Scale the representative of \([F_0]\) so that its \(I_{15}\) coordinate
is \(1\). By the affine slice theorem at this closed orbit with trivial
stabilizer, the quotient has a local section in the \'{e}tale topology.
Over a complex analytic disk this gives a family of quartics with affine
invariants \eqref{eq:DO-map} at \(c=1,\ a=t\). Thus
\begin{equation}\label{eq:local-five}
q=t^5,\quad \ord_t I_{27}=3 .
\end{equation}
On the generic fibers this lift agrees with the pullback of \(f_Q\),
since isomorphisms between smooth curves with trivial automorphism
group descend uniquely.

\medskip
\noindent\textbf{Step 3. Stable reduction and the boundary degree.}
The cusp on the lifted family has a local equation of the form
\begin{equation}\label{eq:A2-family}
y^2=x^3+\alpha(t)x+\beta(t),\quad \alpha(0)=\beta(0)=0.
\end{equation}
The discriminant of this deformation is \(4\alpha^3+27\beta^2\) up to a
unit. Its order along the disk equals \(\ord_t I_{27}\). To see this,
the coefficient directions \(W^4,UW^3\) in the space of plane quartics
give a basis \(1,U\) of the local deformation space of the cusp.
The reduced quartic discriminant thus agrees locally with the pullback
of the reduced discriminant of the versal cusp deformation. The rest
of the central quartic is smooth. By \eqref{eq:local-five} we get
\[
\ord_t\alpha=1,\quad \ord_t\beta\ge2,
\]
since \(\ord_t\beta=1\) gives order \(2\), whereas
\(\ord_t\alpha,\ord_t\beta\ge2\) give order at least \(4\).

Make the base change \(t=s^4\) and use the weighted blowup of the cusp
with weights \(2,3,1\) on \(x,y,s\). In the chart \(x=s^2X,\ y=s^3Y\),
the exceptional curve is \(Y^2=X^3+\alpha_1 X\), with
\(\alpha_1\ne0\) the coefficient of \(t\) in \(\alpha(t)\).
Its completion is a smooth elliptic curve. The other component is
the normalization \(C_2\), to which this elliptic curve is attached
at \(P\). In the chart \(x=r^2,\ y=r^3v,\ s=rw\), the proper transform
has equation
\[
v^2=1+\sum_{j\ge1}\alpha_j r^{4j-4}w^{4j}
       +\sum_{j\ge2}\beta_j r^{4j-6}w^{4j},
\]
where \(\alpha_j,\beta_j\) are the coefficients in the power series expansions of
\(\alpha,\beta\). The two points \(r=w=0,\ v=\pm1\) are exchanged by
the chart involution \((r,v,w)\mapsto(-r,-v,-w)\). Near either point
\(r,w\) are regular coordinates and \(s=rw\). There is a single node with
local equation $rw=s$. These two charts cover the exceptional curve, since
its weighted projective equation has no point with both \(x\) and \(s\)
zero. Both components are smooth of positive genus, so the resulting
fiber is stable.

By \eqref{eq:local-five} the combined base change is \(q=s^{20}\).
The separating node contributes $1/20$. In particular the
pseudoperiod is exactly $20$, since it divides the cover degree
and is a multiple of the reduced denominator in~\eqref{eq:twist}. By the description of $\HH_3$
in the proof of Lemma~\ref{lem:nh-separating}, the attachment to $C_2$ at
$P$ places the stable fiber outside $\HH_3$ because $P$ is not a Weierstrass point.
At every other point of $W_Q$, choose a representative
smooth quartic. An \'etale chart for the projective quotient there is the
quotient of a slice by the finite projective stabilizer. Pulling back
the slice and normalizing a component gives a finite local cover of
the moduli arc. The quartic family on the slice then has smooth
special fiber. Its generic curve agrees with the corresponding
pullback of $f_Q$ by uniqueness of the generic isomorphism, so it
gives the stable reduction there.
We conclude that
\[
(\delta_0,\delta_1,h)(f_Q)=\left(0,\frac1{20},0\right).
\]
Equation~\eqref{eq:nonhyp-relations} now gives \eqref{eq:nonhyp-attainment}.
\end{proof}

\medskip\noindent
Proposition~\ref{prop:nonhyp-attainment} gives equality in the bounds
for $\lambda$ and $\kappa$. Zaal's smooth fibrations
\cite[Corollary~1.2 and Proposition~3.1]{Zaal} attain $\delta=0$.
This completes the proof of Theorem~\ref{thm:main-nh}.

\appendix

\section{The vanishing of octavic invariants}\label{app:algebra}

\begin{lemma}\label{lem:octavic-obstruction}
With the notation of~\eqref{eq:shioda}, for a binary octavic over $\C$,
\[
 J_2=J_3=J_4=J_6=J_8=J_9=0\quad\Longrightarrow\quad J_5J_7=0.
\]
\end{lemma}
\begin{proof}
Put $K=(F,F)_6$ and $H=(K,K)_2$. If $K=0$ or $K$ is a fourth
power, then $H=0$ and $J_7=0$. Otherwise choose a root of $K$
and move it to $[1:0]$. Write
\[
 K=4bX^3Z+6cX^2Z^2+4dXZ^3+eZ^4.
\]
By~\eqref{eq:transvectant}, the equations $J_4=J_6=0$ become
$6c^2-8bd=0$ and $-6b^2e+12bcd-6c^3=0$. If $b=0$, then $c=0$
and $K$ has a triple root. If $b\ne0$, a substitution $X\mapsto
X+uZ$ makes $c=0$, whence $d=e=0$. In both cases a change of
coordinates gives $K$ proportional to $X^3Z$.

For a binary form $U$ of degree $d$ write
$U=\sum_{j=0}^d\binom dj u_j X^{d-j}Z^j$. Denote the coefficients
in this convention for $F,G,K$ by $a_j,g_j,k_j$. If $K=\nu X^3Z$,
then $H=-\nu^2X^4/8$. Formula~\eqref{eq:shioda} gives
\[
 J_5=\nu^2a_6,\quad J_7=\nu^3a_7/8,\quad
 J_8=\nu^3g_7/8,\quad J_9=\nu^4a_8/64.
\]
Hence $a_8=g_7=0$.

Suppose $a_6a_7\ne0$. By diagonal substitution and scaling $F$ we
may take $a_6=a_7=1$. Put $t=a_5$. In~\eqref{eq:transvectant},
$g_7=0$ gives $3a_4=2t$. Solving $k_4=k_3=k_2=0$ successively gives
\[
 a_3=\tfrac53t(1-t),\quad
 a_2=\tfrac13t(9-11t),\quad
 a_1=-\tfrac19t(255t^2-337t+108).
\]
Substitution now gives
\[
 J_2=40t(4t-3)^2,\quad
 k_1-\tfrac12k_0=-\tfrac{20}{9}t(4t-3)^3 .
\]
Since $J_2=k_0=0$, this forces $k_1=0$, contrary to $K$ being a
nonzero multiple of $X^3Z$.
\end{proof}

\section{Calculations with invariant relations}\label{app:certificates}

We record the substitutions and ideal reductions used in the
construction of the plane quartic and in the proof of the bounds outside the hyperelliptic locus.
All polynomial calculations in this appendix are over \(\Q\).

\subsection{Invariants of Dixmier and Ohno}\label{app:do}

For the relations of \cite[Theorem~4.1]{Ohno} we use the normalization
and ordering of \texttt{DOrelations.m} in \cite{QuarticCode}.
To check \eqref{eq:DO-map}, we substitute
\[
(0,0,a,3a,0,0,c,-9c,0,0,0,0,d)
\]
in the order \eqref{eq:nh-do-list} and keep \(d\) as an indeterminate.
Up to nonzero rational scalars, the results are
\[
\begin{array}{c|l}
\text{Relation numbers}&\text{Restricted polynomial}\\ \hline
1\text{--}3,\ 7\text{--}9,\ 14\text{--}15 &0\\
4\text{--}6 &a(186624a^3+5d)\\
10\text{--}13 &c(186624a^3+5d).
\end{array}
\]
Setting \(d=-186624a^3/5\) gives the required vanishing.

For \eqref{eq:nh-do-restricted}, keep the variables
\[
(A,B,C,E,D)=(I_{15},J_{15},I_{21},J_{21},I_{27})
\]
and set the other eight to zero in the same fifteen relations.
With graded reverse lexicographic order \(C>E>A>B>D\), reduction
by a Gr\"obner basis gives zero remainder for
\[
E^3,\quad C^2-\frac{25}{1296}E^2,\quad
AD+\frac{177147}{65536}E^2,\quad
BD+\frac{1594323}{32768}E^2.
\]

Evaluating the two covariants of \cite{QuarticCode} at
$F_0$ in~\eqref{eq:F0} gives
\[
 \tau=-\frac5{288}UV+\frac5{864}W^2,\quad
 \xi=-\frac5{96}UV-\frac5{864}W^2.
\]
Their symmetric matrices have determinants $I_{15}$ and $J_{15}$.
In particular $I_{15}=-125/(576^2\cdot864)$, giving~\eqref{eq:F0-DO}.

\subsection{Siegel modular forms}\label{app:siegel}

We use the \(55\) polynomial relations in \texttt{SiegelMFRelations.txt}
from the ancillary files of \cite[arXiv version~3]{LRSiegel}, with the generator
names used there. In each row of the table we set all generators outside
the indicated list to zero.
\[
\begin{array}{r|l|c}
\text{Pseudoperiod}&\text{Retained generators}
    &\text{Nonzero relations}\\ \hline
30 & A_{16},B_{16},C_{18},A_{18},A_{30} &24\\
14 & B_{14},C_{18},A_{18},C_{28} &18\\
7  & B_{14},A_{16},B_{16},C_{18},A_{18},C_{28},A_{30} &40
\end{array}
\]
For the first two rows we compute a Gr\"obner basis with the
lexicographic order of the displayed generators, highest first.
All polynomials in \eqref{eq:nh-30rel1}--\eqref{eq:nh-30rel3} and
\eqref{eq:nh-14-rel} reduce to zero after moving their terms to one side.
For order \(7\) we adjoin \(1-zC_{18}\) and take \(z\) to be the highest
variable in lexicographic order. Eliminating \(z\) gives a Gr\"obner basis
of the saturation by \(C_{18}\). The polynomials in \eqref{eq:nh-7-rel}
have zero remainder on division by this basis. The ordinary
ideal reductions prove the identities wherever the restricted
coordinates arise. The saturated identities apply where \(C_{18}\ne0\),
as required in the argument for order seven.


\subsection{Octavic relations of weights 16 and 19}\label{app:H-relations}

For Proposition~\ref{prop:unique-H} we homogenize to degree eight
and use~\eqref{eq:transvectant} and~\eqref{eq:shioda}.
For $F=x^5+Ax^3+bx^2+Cx+r$ one obtains
\[
 J_3(F)=\frac{9b}{5488},\quad J_5(F)=\frac{350r-193Ab}{8605184}.
\]
Thus if $J_3=J_5=0$ and the five finite roots are simple, we have
\[
 T=x^5+28ax^3+28cx,\quad c\ne0,\quad j_i=J_i(T).
\]
All odd $j_i$ vanish since $T(-x)=-T(x)$. We have $j_2=-a$.
For $a=0$, $T(\mathrm ix)=\mathrm iT(x)$ gives $j_2=j_6=j_{10}=0$,
and direct substitution gives $j_4=45c/4704$.

Let $\mathcal R_d$ be the space of polynomial relations over $\Q$
among the $J_i$ of weight $d$, giving $J_i$ weight $i$.
For indeterminates $a,c,v,w$ let $\rho$ be the substitution
\[
 J_{2k}\mapsto j_{2k}\ (1\le k\le5),\quad
 J_3,J_5\mapsto0,\quad J_7\mapsto v,\quad J_9\mapsto w.
\]
\begin{lemma}\label{lem:H-relations}
For $U=v(3a^2-c)^2$ we have
\[
 \rho(\mathcal R_{16})=\Q\,v(12w-av),\quad
 \left.\rho(\mathcal R_{19})\right|_{w=av/12}
 =U\langle a^2,c\rangle_{\Q}.
\]
\end{lemma}

\begin{proof}
Move two simple roots to $0,\infty$ and scale $x$ and the octavic to get
\[
 F=x^7+u_6x^6+u_5x^5+u_4x^4+u_3x^3+u_2x^2+x.
\]
Testing on this family suffices by homogeneity and density of
octavics with simple roots. Order the monomials $M=J_{i_1}\cdots J_{i_r}$
of weight $d$ lexicographically by $(i_1,\ldots,i_r)$ with
$i_1\le\cdots\le i_r$. Then $\mathcal R_d$ is the kernel of the matrix
$A_d=([u^\nu]M(J(F)))_{\nu,M}$ with zero rows omitted.
Expansion by~\eqref{eq:transvectant} and row reduction give
\[
\begin{array}{c@{\quad}r@{\quad}r@{\quad}r@{\quad}l}
\toprule
d&\text{Rows}&\text{Columns}&\text{Rank}&\text{Free columns}\\
\midrule
16&2137&48&47&J_8^2\\
19&4370&83&80&J_2J_8J_9,\ J_3J_8^2,\ J_9J_{10}\\
\bottomrule
\end{array}
\]
Taking the standard basis in the free coordinates gives
$v(av-12w)/30$ under $\rho$ in weight $16$. In weight $19$ the
images at $w=av/12$ are, in order,
\[
 \frac{15a^2U}{68841472},\quad 0,\quad
 -\frac{5(1612a^2+45c)U}{123363917824}.
\]
These give the stated spans. We selected independent rows modulo
$1009$, solved on those rows over $\Q$ and checked each kernel vector
against all rows. This certifies both rank bounds.
\end{proof}

\section{Periodic reductions and multiplicity graphs}\label{app:graphs}

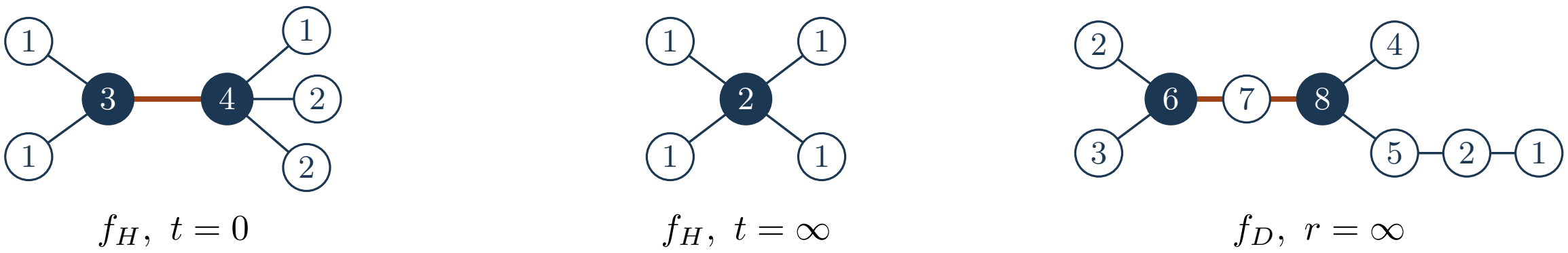
\begin{figure}[H]\centering
\pdfbookmark[1]{Fibers of the two examples}{graphexample}
\begin{tabular*}{\linewidth}{@{\extracolsep{\fill}}ccc@{}}
\makebox[145pt][c]{\gcell{$f_H,\ t=0$}{%
\begin{tikzpicture}[x=1pt,y=1pt]
\path (0,-27) rectangle (0,27);
\draw[selected] (0,0) -- (33,0);
\draw[linkedge] (0,0) -- (-22,16);
\draw[linkedge] (0,0) -- (-22,-16);
\draw[linkedge] (33,0) -- (55,19);
\draw[linkedge] (33,0) -- (58,0);
\draw[linkedge] (33,0) -- (55,-19);
\node[mainv] at (0,0) {3};
\node[mainv] at (33,0) {4};
\node[mv] at (-22,16) {1};
\node[mv] at (-22,-16) {1};
\node[mv] at (55,19) {1};
\node[mv] at (58,0) {2};
\node[mv] at (55,-19) {2};
\end{tikzpicture}}} & \makebox[145pt][c]{\gcell{$f_H,\ t=\infty$}{%
\begin{tikzpicture}[x=1pt,y=1pt]
\path (0,-27) rectangle (0,27);
\draw[linkedge] (0,0) -- (-21,16);
\draw[linkedge] (0,0) -- (-21,-16);
\draw[linkedge] (0,0) -- (21,16);
\draw[linkedge] (0,0) -- (21,-16);
\node[mainv] at (0,0) {2};
\node[mv] at (-21,16) {1};
\node[mv] at (-21,-16) {1};
\node[mv] at (21,16) {1};
\node[mv] at (21,-16) {1};
\end{tikzpicture}}} & \makebox[145pt][c]{\gcell{$f_D,\ r=\infty$}{%
\begin{tikzpicture}[x=1pt,y=1pt]
\path (0,-27) rectangle (0,27);
\draw[selected] (0,0) -- (21,0);
\draw[selected] (21,0) -- (42,0);
\draw[linkedge] (0,0) -- (-20,15);
\draw[linkedge] (0,0) -- (-20,-15);
\draw[linkedge] (42,0) -- (62,15);
\draw[linkedge] (42,0) -- (62,-15);
\draw[linkedge] (62,-15) -- (82,-15);
\draw[linkedge] (82,-15) -- (102,-15);
\node[mainv] at (0,0) {6};
\node[mv] at (21,0) {7};
\node[mainv] at (42,0) {8};
\node[mv] at (-20,15) {2};
\node[mv] at (-20,-15) {3};
\node[mv] at (62,15) {4};
\node[mv] at (62,-15) {5};
\node[mv] at (82,-15) {2};
\node[mv] at (102,-15) {1};
\end{tikzpicture}}}
\end{tabular*}
\caption{\small Resolved quotient fibers of the examples.
The first and third have stable graph \gref{fig:unpaired}{B_{00}}.
The middle has stable graph \gref{fig:unpaired}{U_0}, and its
component of multiplicity two is elliptic. It also occurs at $r=1$ on $f_D$. Heavy edges lie over the
separating node.}\label{fig:example}
\end{figure}

The graphs below show normal crossing models before further contractions.
Filled vertices represent quotients of stable components.
For the examples in Figure~\ref{fig:example} we use the chain rules of
\cite[Section~2.1, pp.~200--201]{AI02}. All components in this figure
are rational except the elliptic component in the middle graph.

At $t=0$ the rotations $1/3,3/4$ give coprime principal
multiplicities $3,4$ and the arms shown, by \cite[Lemma~1.4]{AI02}.
At $t=\infty$ the involution fixes four points, giving case (46)
of \cite[p.~203]{AI02}. The same holds at $r=1$: over
$v=1+\sqrt2$ the lift $\beta$ has multiplier one on $Y$ at both
fixed points $z=1\pm\sqrt2$, neither of which is branched.

At $r=\infty$ the derivatives of $-h$ at $v=i,z=-i$ are $i,-i$.
Lifting $\alpha\beta$ with leading term $\zeta_{24}s$ gives
multipliers $\zeta_{24}^{-8},-1$ on $w,U$ since
$Y=s^6\sqrt{2i+s^6}\,U$. Thus $dw/U$ has weight $1/6$, selecting
$(1/6,7/8)$ in Table~\ref{tab:local}. The node weights $(4,21)$
modulo $24$ leave a simultaneous sign change after quotienting
by the two coordinate subgroups. Resolution inserts multiplicity
$(6+8)/2=7$ between the principal components.
The remaining valencies $1/2,1/3$ and $1/2,5/8$ give the four arms.

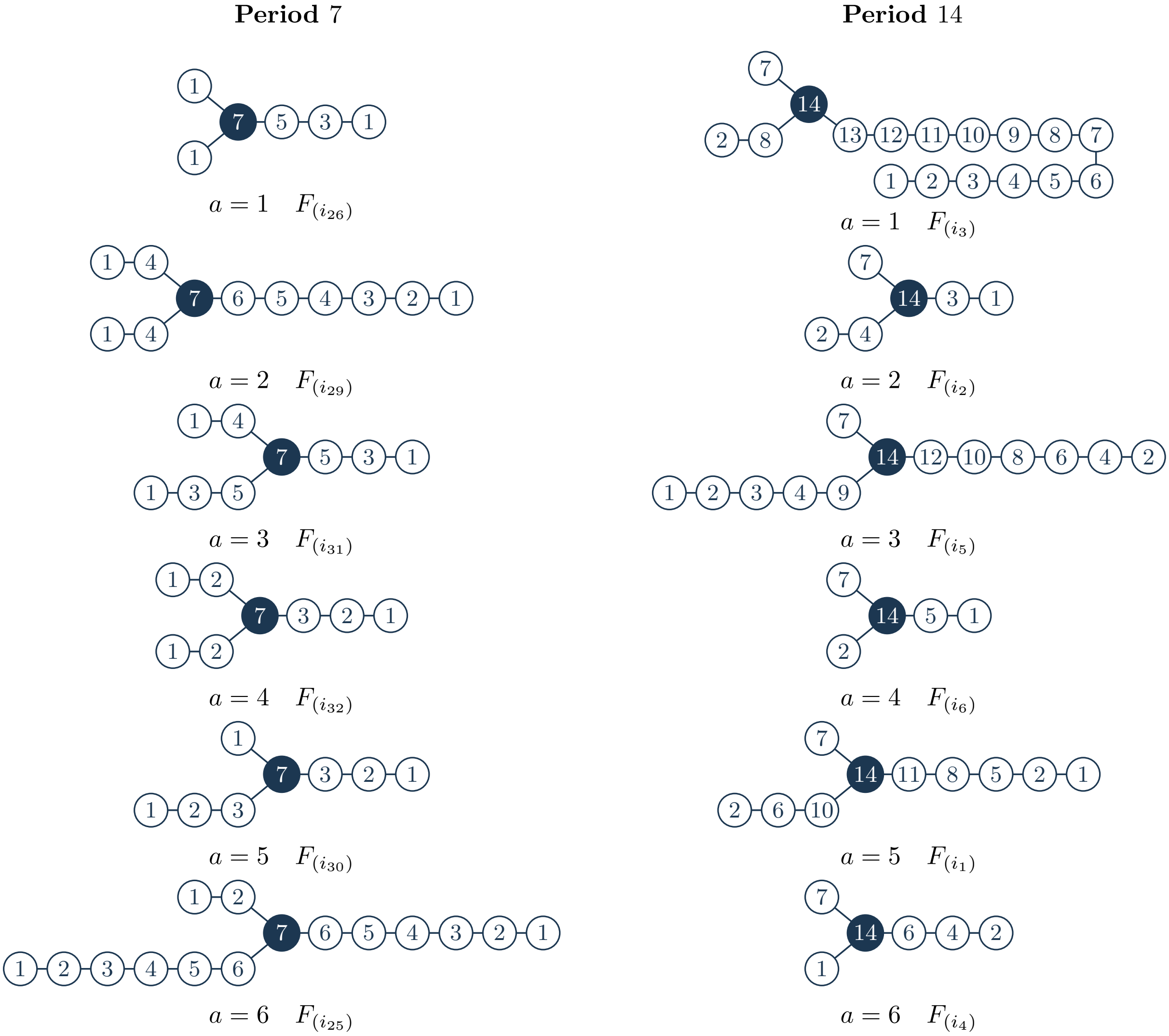
\begin{figure}[H]\centering
\pdfbookmark[1]{Period seven and fourteen}{graphperiods}
\begin{tabular*}{\linewidth}{@{\extracolsep{\fill}}cc@{}}
\multicolumn{1}{p{.46\linewidth}}{\centering\small\bfseries Period $7$}&
\multicolumn{1}{p{.46\linewidth}}{\centering\small\bfseries Period $14$}\\[5pt]
\gcell{$a=1\quad F_{(i_{26})}$}{%
\begin{tikzpicture}[x=1pt,y=1pt]
\path (0,-23) rectangle (0,23);
\draw[linkedge] (0,0) -- (-17,14);
\draw[linkedge] (0,0) -- (-17,-14);
\draw[linkedge] (0,0) -- (17,0);
\draw[linkedge] (17,0) -- (34,0);
\draw[linkedge] (34,0) -- (51,0);
\node[mainv] at (0,0) {7};
\node[mv] at (-17,14) {1};
\node[mv] at (-17,-14) {1};
\node[mv] at (17,0) {5};
\node[mv] at (34,0) {3};
\node[mv] at (51,0) {1};
\end{tikzpicture}} & \gcell{$a=1\quad F_{(i_{3})}$}{%
\begin{tikzpicture}[x=1pt,y=1pt]
\path (0,-23) rectangle (0,23);
\draw[linkedge] (0,0) -- (-17,14);
\draw[linkedge] (0,0) -- (-17,-14);
\draw[linkedge] (-17,-14) -- (-34,-14);
\draw[linkedge] (0,0) -- (16,-12);
\draw[linkedge] (16,-12) -- (32,-12);
\draw[linkedge] (32,-12) -- (48,-12);
\draw[linkedge] (48,-12) -- (64,-12);
\draw[linkedge] (64,-12) -- (80,-12);
\draw[linkedge] (80,-12) -- (96,-12);
\draw[linkedge] (96,-12) -- (112,-12);
\draw[linkedge] (112,-12) -- (112,-30);
\draw[linkedge] (112,-30) -- (96,-30);
\draw[linkedge] (96,-30) -- (80,-30);
\draw[linkedge] (80,-30) -- (64,-30);
\draw[linkedge] (64,-30) -- (48,-30);
\draw[linkedge] (48,-30) -- (32,-30);
\node[mainv] at (0,0) {14};
\node[mv] at (-17,14) {7};
\node[mv] at (-17,-14) {8};
\node[mv] at (-34,-14) {2};
\node[mv] at (16,-12) {13};
\node[mv] at (32,-12) {12};
\node[mv] at (48,-12) {11};
\node[mv] at (64,-12) {10};
\node[mv] at (80,-12) {9};
\node[mv] at (96,-12) {8};
\node[mv] at (112,-12) {7};
\node[mv] at (112,-30) {6};
\node[mv] at (96,-30) {5};
\node[mv] at (80,-30) {4};
\node[mv] at (64,-30) {3};
\node[mv] at (48,-30) {2};
\node[mv] at (32,-30) {1};
\end{tikzpicture}}\\[7pt]
\gcell{$a=2\quad F_{(i_{29})}$}{%
\begin{tikzpicture}[x=1pt,y=1pt]
\path (0,-23) rectangle (0,23);
\draw[linkedge] (0,0) -- (-17,14);
\draw[linkedge] (-17,14) -- (-34,14);
\draw[linkedge] (0,0) -- (-17,-14);
\draw[linkedge] (-17,-14) -- (-34,-14);
\draw[linkedge] (0,0) -- (17,0);
\draw[linkedge] (17,0) -- (34,0);
\draw[linkedge] (34,0) -- (51,0);
\draw[linkedge] (51,0) -- (68,0);
\draw[linkedge] (68,0) -- (85,0);
\draw[linkedge] (85,0) -- (102,0);
\node[mainv] at (0,0) {7};
\node[mv] at (-17,14) {4};
\node[mv] at (-34,14) {1};
\node[mv] at (-17,-14) {4};
\node[mv] at (-34,-14) {1};
\node[mv] at (17,0) {6};
\node[mv] at (34,0) {5};
\node[mv] at (51,0) {4};
\node[mv] at (68,0) {3};
\node[mv] at (85,0) {2};
\node[mv] at (102,0) {1};
\end{tikzpicture}} & \gcell{$a=2\quad F_{(i_{2})}$}{%
\begin{tikzpicture}[x=1pt,y=1pt]
\path (0,-23) rectangle (0,23);
\draw[linkedge] (0,0) -- (-17,14);
\draw[linkedge] (0,0) -- (-17,-14);
\draw[linkedge] (-17,-14) -- (-34,-14);
\draw[linkedge] (0,0) -- (17,0);
\draw[linkedge] (17,0) -- (34,0);
\node[mainv] at (0,0) {14};
\node[mv] at (-17,14) {7};
\node[mv] at (-17,-14) {4};
\node[mv] at (-34,-14) {2};
\node[mv] at (17,0) {3};
\node[mv] at (34,0) {1};
\end{tikzpicture}}\\[7pt]
\gcell{$a=3\quad F_{(i_{31})}$}{%
\begin{tikzpicture}[x=1pt,y=1pt]
\path (0,-23) rectangle (0,23);
\draw[linkedge] (0,0) -- (-17,14);
\draw[linkedge] (-17,14) -- (-34,14);
\draw[linkedge] (0,0) -- (-17,-14);
\draw[linkedge] (-17,-14) -- (-34,-14);
\draw[linkedge] (-34,-14) -- (-51,-14);
\draw[linkedge] (0,0) -- (17,0);
\draw[linkedge] (17,0) -- (34,0);
\draw[linkedge] (34,0) -- (51,0);
\node[mainv] at (0,0) {7};
\node[mv] at (-17,14) {4};
\node[mv] at (-34,14) {1};
\node[mv] at (-17,-14) {5};
\node[mv] at (-34,-14) {3};
\node[mv] at (-51,-14) {1};
\node[mv] at (17,0) {5};
\node[mv] at (34,0) {3};
\node[mv] at (51,0) {1};
\end{tikzpicture}} & \gcell{$a=3\quad F_{(i_{5})}$}{%
\begin{tikzpicture}[x=1pt,y=1pt]
\path (0,-23) rectangle (0,23);
\draw[linkedge] (0,0) -- (-17,14);
\draw[linkedge] (0,0) -- (-17,-14);
\draw[linkedge] (-17,-14) -- (-34,-14);
\draw[linkedge] (-34,-14) -- (-51,-14);
\draw[linkedge] (-51,-14) -- (-68,-14);
\draw[linkedge] (-68,-14) -- (-85,-14);
\draw[linkedge] (0,0) -- (17,0);
\draw[linkedge] (17,0) -- (34,0);
\draw[linkedge] (34,0) -- (51,0);
\draw[linkedge] (51,0) -- (68,0);
\draw[linkedge] (68,0) -- (85,0);
\draw[linkedge] (85,0) -- (102,0);
\node[mainv] at (0,0) {14};
\node[mv] at (-17,14) {7};
\node[mv] at (-17,-14) {9};
\node[mv] at (-34,-14) {4};
\node[mv] at (-51,-14) {3};
\node[mv] at (-68,-14) {2};
\node[mv] at (-85,-14) {1};
\node[mv] at (17,0) {12};
\node[mv] at (34,0) {10};
\node[mv] at (51,0) {8};
\node[mv] at (68,0) {6};
\node[mv] at (85,0) {4};
\node[mv] at (102,0) {2};
\end{tikzpicture}}\\[7pt]
\gcell{$a=4\quad F_{(i_{32})}$}{%
\begin{tikzpicture}[x=1pt,y=1pt]
\path (0,-23) rectangle (0,23);
\draw[linkedge] (0,0) -- (-17,14);
\draw[linkedge] (-17,14) -- (-34,14);
\draw[linkedge] (0,0) -- (-17,-14);
\draw[linkedge] (-17,-14) -- (-34,-14);
\draw[linkedge] (0,0) -- (17,0);
\draw[linkedge] (17,0) -- (34,0);
\draw[linkedge] (34,0) -- (51,0);
\node[mainv] at (0,0) {7};
\node[mv] at (-17,14) {2};
\node[mv] at (-34,14) {1};
\node[mv] at (-17,-14) {2};
\node[mv] at (-34,-14) {1};
\node[mv] at (17,0) {3};
\node[mv] at (34,0) {2};
\node[mv] at (51,0) {1};
\end{tikzpicture}} & \gcell{$a=4\quad F_{(i_{6})}$}{%
\begin{tikzpicture}[x=1pt,y=1pt]
\path (0,-23) rectangle (0,23);
\draw[linkedge] (0,0) -- (-17,14);
\draw[linkedge] (0,0) -- (-17,-14);
\draw[linkedge] (0,0) -- (17,0);
\draw[linkedge] (17,0) -- (34,0);
\node[mainv] at (0,0) {14};
\node[mv] at (-17,14) {7};
\node[mv] at (-17,-14) {2};
\node[mv] at (17,0) {5};
\node[mv] at (34,0) {1};
\end{tikzpicture}}\\[7pt]
\gcell{$a=5\quad F_{(i_{30})}$}{%
\begin{tikzpicture}[x=1pt,y=1pt]
\path (0,-23) rectangle (0,23);
\draw[linkedge] (0,0) -- (-17,14);
\draw[linkedge] (0,0) -- (-17,-14);
\draw[linkedge] (-17,-14) -- (-34,-14);
\draw[linkedge] (-34,-14) -- (-51,-14);
\draw[linkedge] (0,0) -- (17,0);
\draw[linkedge] (17,0) -- (34,0);
\draw[linkedge] (34,0) -- (51,0);
\node[mainv] at (0,0) {7};
\node[mv] at (-17,14) {1};
\node[mv] at (-17,-14) {3};
\node[mv] at (-34,-14) {2};
\node[mv] at (-51,-14) {1};
\node[mv] at (17,0) {3};
\node[mv] at (34,0) {2};
\node[mv] at (51,0) {1};
\end{tikzpicture}} & \gcell{$a=5\quad F_{(i_{1})}$}{%
\begin{tikzpicture}[x=1pt,y=1pt]
\path (0,-23) rectangle (0,23);
\draw[linkedge] (0,0) -- (-17,14);
\draw[linkedge] (0,0) -- (-17,-14);
\draw[linkedge] (-17,-14) -- (-34,-14);
\draw[linkedge] (-34,-14) -- (-51,-14);
\draw[linkedge] (0,0) -- (17,0);
\draw[linkedge] (17,0) -- (34,0);
\draw[linkedge] (34,0) -- (51,0);
\draw[linkedge] (51,0) -- (68,0);
\draw[linkedge] (68,0) -- (85,0);
\node[mainv] at (0,0) {14};
\node[mv] at (-17,14) {7};
\node[mv] at (-17,-14) {10};
\node[mv] at (-34,-14) {6};
\node[mv] at (-51,-14) {2};
\node[mv] at (17,0) {11};
\node[mv] at (34,0) {8};
\node[mv] at (51,0) {5};
\node[mv] at (68,0) {2};
\node[mv] at (85,0) {1};
\end{tikzpicture}}\\[7pt]
\gcell{$a=6\quad F_{(i_{25})}$}{%
\begin{tikzpicture}[x=1pt,y=1pt]
\path (0,-23) rectangle (0,23);
\draw[linkedge] (0,0) -- (-17,14);
\draw[linkedge] (-17,14) -- (-34,14);
\draw[linkedge] (0,0) -- (-17,-14);
\draw[linkedge] (-17,-14) -- (-34,-14);
\draw[linkedge] (-34,-14) -- (-51,-14);
\draw[linkedge] (-51,-14) -- (-68,-14);
\draw[linkedge] (-68,-14) -- (-85,-14);
\draw[linkedge] (-85,-14) -- (-102,-14);
\draw[linkedge] (0,0) -- (17,0);
\draw[linkedge] (17,0) -- (34,0);
\draw[linkedge] (34,0) -- (51,0);
\draw[linkedge] (51,0) -- (68,0);
\draw[linkedge] (68,0) -- (85,0);
\draw[linkedge] (85,0) -- (102,0);
\node[mainv] at (0,0) {7};
\node[mv] at (-17,14) {2};
\node[mv] at (-34,14) {1};
\node[mv] at (-17,-14) {6};
\node[mv] at (-34,-14) {5};
\node[mv] at (-51,-14) {4};
\node[mv] at (-68,-14) {3};
\node[mv] at (-85,-14) {2};
\node[mv] at (-102,-14) {1};
\node[mv] at (17,0) {6};
\node[mv] at (34,0) {5};
\node[mv] at (51,0) {4};
\node[mv] at (68,0) {3};
\node[mv] at (85,0) {2};
\node[mv] at (102,0) {1};
\end{tikzpicture}} & \gcell{$a=6\quad F_{(i_{4})}$}{%
\begin{tikzpicture}[x=1pt,y=1pt]
\path (0,-23) rectangle (0,23);
\draw[linkedge] (0,0) -- (-17,14);
\draw[linkedge] (0,0) -- (-17,-14);
\draw[linkedge] (0,0) -- (17,0);
\draw[linkedge] (17,0) -- (34,0);
\draw[linkedge] (34,0) -- (51,0);
\node[mainv] at (0,0) {14};
\node[mv] at (-17,14) {7};
\node[mv] at (-17,-14) {1};
\node[mv] at (17,0) {6};
\node[mv] at (34,0) {4};
\node[mv] at (51,0) {2};
\end{tikzpicture}}
\end{tabular*}
\caption{\small Twelve quotient fibers with stable graph
\gref{fig:unpaired}{U_0} and stable curve $W_7$. Each row fixes the
generator exponent $a$. The long arm at the upper right folds back
after multiplicity $7$ on that arm.}\label{fig:periods}
\end{figure}

The arms in Figure~\ref{fig:periods} are given in
\cite[Section~2.2(i), p.~202, cases (1)--(6), (25)--(26), (29)--(32)]{AI02}.
For $(x,y)\mapsto(\zeta_7^a x,(-1)^{e+1}y)$, the label follows
from \cite[Figure~3]{LiuTan} since~\eqref{eq:character} gives
$\chi_F\equiv6a/7+(e-7)/14\bmod\Z$.

\medskip
\noindent\begin{minipage}{\linewidth}
\noindent\textsc{Xiao-Lei Liu}\par
\noindent School of Mathematical Sciences, Dalian University of Technology,\\
Dalian, Liaoning Province, P. R. of China.\par
\noindent\emph{E-mail address:} \href{mailto:xlliu1124@dlut.edu.cn}{\nolinkurl{xlliu1124@dlut.edu.cn}}\par
\medskip
\noindent\textsc{Jia-Yao Wang}\par
\noindent School of Mathematical Sciences, Dalian University of Technology,\\
Dalian, Liaoning Province, P. R. of China.\par
\noindent\emph{E-mail address:} \href{mailto:wangjy0622@mail.dlut.edu.cn}{\nolinkurl{wangjy0622@mail.dlut.edu.cn}}\par
\end{minipage}
\end{document}